\pdfoutput=1
\documentclass[11pt]{article}
\usepackage[a4paper,margin=27mm]{geometry}
\usepackage[T1]{fontenc}
\usepackage{lmodern}
\usepackage{microtype,amsmath,amssymb,amsthm,mathtools,mathrsfs}
\usepackage{graphicx,booktabs,array,enumitem,xcolor,fancyhdr,placeins,needspace}
\usepackage[numbers,sort&compress]{natbib}
\setcitestyle{citesep={,}}
\usepackage[colorlinks=true,linkcolor=blue!45!black,citecolor=blue!45!black,urlcolor=blue!45!black]{hyperref}
\setlist{nosep,leftmargin=*}
\numberwithin{equation}{section}
\newtheorem{theorem}{Theorem}[section]
\newtheorem{proposition}[theorem]{Proposition}
\newtheorem{lemma}[theorem]{Lemma}
\newtheorem{corollary}[theorem]{Corollary}
\theoremstyle{definition}
\newtheorem{assumption}[theorem]{Assumption}

\newtheorem{remark}[theorem]{Remark}
\newcommand{\E}{\mathbb E}
\newcommand{\R}{\mathbb R}
\newcommand{\I}{\mathcal I}
\newcommand{\C}{\mathcal C}
\newcommand{\Sset}{\mathcal S}
\newcommand{\D}{\mathcal D}
\newcommand{\Lop}{\mathcal L}
\newcommand{\Pcal}{\mathcal P}
\newcommand{\M}{\mathcal M}
\newcommand{\1}{\mathbf 1}
\newcommand{\dd}{\,\mathrm d}
\newcommand{\eps}{\varepsilon}

\title{\LARGE \bfseries Corners of Free Boundaries in Pairs Trading\\ with Asymmetric Fees}
\author{Gugyum Ha\thanks{Department of Mathematics, Sogang University, Seoul 04107, Republic of Korea. Email: \href{mailto:ggha@sogang.ac.kr}{ggha@sogang.ac.kr}.}
\and Junkee Jeon\thanks{Department of Applied Mathematics, Kyung Hee University, Yongin-si 17104, Republic of Korea. Email: \href{mailto:junkeejeon@khu.ac.kr}{junkeejeon@khu.ac.kr}.}}
\date{}
\hypersetup{pdftitle={Corners of Free Boundaries in Pairs Trading with Asymmetric Fees},pdfauthor={Gugyum Ha and Junkee Jeon}}
\begin{document}
\maketitle
\begin{abstract}
We study the free boundaries of a finite horizon pairs trading problem in which opening and closing long and short positions carry four independently specified fixed fees and any open position is liquidated at maturity. The spread follows a positive mean reverting diffusion with state dependent volatility, which includes proportional volatility. For arbitrary positive fees, we prove that the value functions have locally Lipschitz continuous spatial derivatives, that smooth fit holds at every contact, and that the contact sets are bounded by four thresholds. Every finite interior threshold is locally Lipschitz, the entry boundaries are infinitely differentiable, and so are the exit boundaries away from the points where they meet an entry boundary. At such a junction, a closing trade is followed at once by the opposite entry, and the source of the exit equation jumps. We show that a boundary coordinate weighted by this source has a H\"older continuous derivative, which determines both one-sided exit velocities. Thus a junction is either tangent or a transverse crossing at which the exit boundary has a corner. Using explicit barriers and differentiation with respect to the closing fee, we prove that transverse junctions occur for almost every fee in an explicit interval. A balance condition that still allows four distinct fees excludes junctions and yields four smooth boundaries that are monotone in the horizon. Numerical experiments illustrate a junction and quantify the effects of fee levels and payment timing.
\end{abstract}


\section{Introduction}\label{sec:intro}
In this paper, we study how transaction fees shape the geometry of optimal trading boundaries. We consider an agent who trades a positive mean reverting spread over a finite horizon and switches among a short, a flat, and a long position. Each of the four elementary transactions, namely opening and closing a long position and opening and closing a short position, carries its own fixed fee, and any position held at maturity is liquidated at its closing fee. We assume no equality or ordering among the four fees. Our main finding is that fee asymmetry affects the smoothness of the boundaries and not only their location. An exit boundary can meet an entry boundary, and at a transverse meeting point the exit boundary has a corner.

The mechanism is an immediate reversal. When closing a long position is followed at once by opening a short position, the exit boundary of the long position reaches the entry boundary of the short position. Across the entry boundary, the obstacle problem for the exit gap changes its source from the gain of the closing trade to the gain of the completed reversal. We prove that this jump does not destroy the regularity of a suitably weighted boundary coordinate. The derivative of this coordinate is H\"older continuous and transmits the exit velocity across the junction through an explicit law. Thus a junction is either tangent, with a common velocity, or a transverse crossing at which the two one-sided velocities of the exit boundary, measured relative to the entry boundary, differ by the ratio of the two values of the source.

The closest free boundary analysis is that of \citet{GPX}, who study finite horizon switching among three stock positions under an unobservable regime with a common proportional transaction rate. They prove that the four switching boundaries are separated, monotone, and smooth. Our results show that this smooth geometry does not survive fixed and asymmetric fees in general. We also identify when it does survive. If the long and short round trips have the same total cost and a transformed inventory penalty is nonnegative, then the boundaries remain strictly separated and smooth, although the four fees may still be distinct. Table~\ref{tab:GPX} summarizes the comparison. The two models have different state processes and cost structures, and neither is a special case of the other.

\begin{table}[htbp]
\centering\small
\caption{Comparison with \citet{GPX}. Boundary assertions refer to active interior portions.}\label{tab:GPX}
\vspace{4pt}
\begin{tabular}{@{}p{.17\textwidth}p{.37\textwidth}p{.38\textwidth}@{}}
\toprule
Aspect & \citet{GPX} & Present paper\\
\midrule
Trading problem & Finite horizon with short, flat, and long positions & Finite horizon with short, flat, and long positions\\[3pt]
State and fees & Filtered probability of a hidden regime, one proportional transaction rate & Positive mean reverting spread, four independent fixed fees\\[3pt]
Geometry & Four separated and ordered boundaries, monotone in the horizon & Four spatial thresholds, entry and exit boundaries can meet, separation and monotonicity under fee balance\\[3pt]
Regularity & All four boundaries are infinitely differentiable & All four are locally Lipschitz, entry boundaries and exit boundaries away from junctions are smooth, transverse junctions produce corners\\[3pt]
Main method & Approximation and structural monotonicity & Convexity and comparison of derivatives, a transmission argument with a fixed interface, fee sensitivity for transverse junctions\\
\bottomrule
\end{tabular}
\end{table}

Our main contributions are threefold. First, for arbitrary positive fees, we prove that the value functions have locally Lipschitz continuous spatial derivatives, that smooth fit holds at every contact, and that the contact sets are described by four thresholds. Every finite interior threshold is locally Lipschitz, the entry boundaries are infinitely differentiable, and so are the exit boundaries away from junctions (Theorem~\ref{thm:actualthresholds}). Second, at every junction we integrate the exit source up to the exit location and obtain a boundary coordinate whose derivative is H\"older continuous of every order below one half. This derivative determines both one-sided exit velocities and distinguishes tangency from transverse crossing (Theorem~\ref{thm:transmission}). By differentiating the exit problem with respect to the closing fee, we prove that transverse junctions, and hence corners, occur for almost every closing fee in an explicit interval (Theorem~\ref{thm:transverseexistence} and Corollary~\ref{cor:explicittransverse}). Third, under the balance condition described above, all four boundaries are smooth, strictly separated, and monotone in the remaining horizon (Theorem~\ref{thm:balanced}).

\begin{figure}[htbp]
\centering\includegraphics[width=\textwidth]{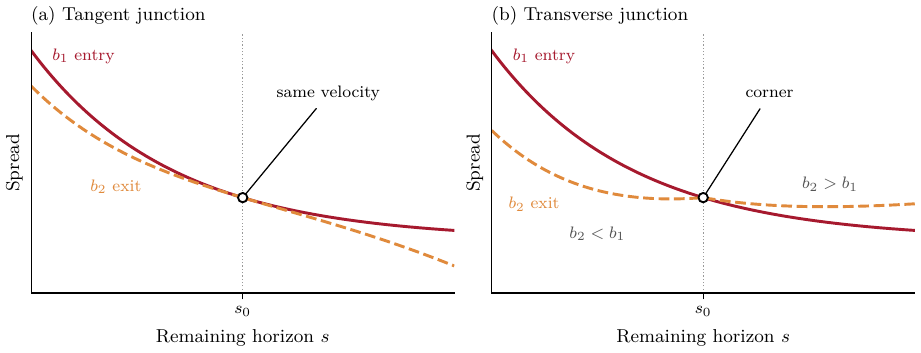}
\caption{Schematic junctions of the short entry boundary $b_1$ (solid) and the long exit boundary $b_2$ (dashed) against the remaining horizon $s$. (a) At a tangent junction, the two boundaries have the same velocity at $s_0$. (b) At a transverse junction, the velocity of $b_2$ relative to $b_1$ is larger by the factor $g_+(s_0,0)/g_-(s_0,0)>1$ on the side where $b_2<b_1$ (Theorem~\ref{thm:transmission} and Remark~\ref{rem:transmissionmeaning}), so $b_2$ has a corner at $s_0$. The curves are illustrative and are not computed from the model.}\label{fig:junction}
\end{figure}

Figure~\ref{fig:junction} illustrates the two kinds of junction allowed by Theorem~\ref{thm:transmission}. At a tangent junction, the exit boundary touches the entry boundary with the same velocity. At a transverse junction, it crosses the entry boundary, and its velocity relative to the entry boundary changes by the ratio of the two source values. This change of velocity is the corner.

Our analysis also yields three messages for trading with fixed fees.
\begin{enumerate}[label=(\roman*),leftmargin=2.2em]
\item The split of a round trip fee between entry and exit matters, and not only its total. The normalized switching costs depend only on the round trip totals, but the closing fees enter the running rewards and the terminal liquidation. Moving part of a fee from entry to exit postpones its payment and raises the value of a flat position, but by no more than the gain from postponing the largest amount moved until maturity (Proposition~\ref{prop:feeshift}).
\item The relevant gain at a junction is that of the completed reversal. A long position can be closed where the gain of the closing trade alone is negative, because the agent opens a short position at the same time (Proposition~\ref{prop:strict} and Remark~\ref{rem:exitfees}). Our numerical example displays such contacts and a long exit boundary that turns after the junction.
\item Simplified fee schedules can be costly. In our baseline experiment, a policy designed with one common fee loses about $0.27\%$ of the optimal value of a flat position, whereas a policy that keeps the correct round trip totals loses an amount of order $10^{-6}$.
\end{enumerate}

Our approach consists of three steps. First, following \citet{HJnote}, we subtract the liquidation value from each value function. The normalized problem has zero terminal data, affine running rewards, and nonnegative switching costs. We then prove that the diffusion semigroup preserves convexity for nonlinear volatility, in the spirit of \citet{JT}. Convexity, a time Lipschitz estimate, and the inequality obtained by waiting exclude singular spatial curvature. This yields the regularity of the value functions and smooth fit for the coupled system, which complements the one dimensional result of \citet{Pham07}. A Monge property of the cost matrix makes the adjacent value differences nonincreasing in the spread and yields the four thresholds. Second, we pass from the regularity of the values to that of the boundaries through local scalar obstacle problems. Local barriers give persistence of contact, and a direct comparison of time and space difference quotients yields Lipschitz boundaries, as in the continuity and Lipschitz results of \citet{DA} and \citet{DS}. Boundary estimates of \citet{Kuk} and \citet{Lieberman} and a velocity identity then give smoothness wherever the source is smooth. Third, at a junction we straighten the entry boundary. Then the jump of the source stays at a fixed spatial position, and the time derivative of the source remains bounded. A boundary estimate for the time derivative of the exit gap provides a continuous normal trace, and the transmission law follows. To prove that transverse junctions occur, we choose a fee family in which short entry does not depend on the long closing fee, use explicit barriers to force the order of the two boundaries to change, and differentiate with respect to that fee. The fee derivative has a strictly positive normal trace. Thus the junction fee is a continuously differentiable function of time, and its critical values form a null set.

Pairs trading has a large empirical and modeling literature. \citet{GGR} document the returns of a distance rule, \citet{EHM} propose a mean reverting model for the spread, and \citet{AL} study statistical arbitrage with factor models. \citet{DF} examine the effect of trading costs, \citet{LT13} study optimal convergence trades, and \citet{Krauss} surveys the main approaches. Optimal timing under mean reversion is studied by \citet{ZZ08}, \citet{SZ}, \citet{ZJA13}, \citet{LL}, and \citet{ZL}, while \citet{TY} and \citet{LX} consider dynamic positions and costly arbitrage. \citet{LLW} treat repeated transactions under exponential Ornstein--Uhlenbeck dynamics, and \citet{Suz16} studies switching of a mean reverting asset over several regimes. Our formulation with three positions is closest to the infinite horizon switching model of \citet{NP}. For finite horizons, \citet{KL17} derive integral equations for spread trading, \citet{KL18} allow separate deadlines for entry and exit, and \citet{KL26} study an unbounded number of trades under Ornstein--Uhlenbeck dynamics. In our model, the spread dynamics are given, and the question is when to trade under those dynamics and the specified fees. Our numerical results therefore describe values and policies of the model and are not empirical returns.

Our problem also belongs to the literature on trading with transaction costs. Proportional costs lead to regions of no trade bounded by free boundaries \citep{DN90,SS94}, and \citet{LL02} and \citet{DY09} study the finite horizon case, the latter through a parabolic double obstacle problem. Fixed costs lead to impulse control \citep{EH88,MP95,Korn98,OS02,AMS15}. Since positions are discrete in our model, fixed fees turn the problem into one of optimal switching, which goes back to \citet{BrS85}, \citet{Dixit89}, and \citet{BO}. Explicit and structural results for one dimensional switching are obtained by \citet{HJ07}, \citet{LVP07}, \citet{PLVZ09}, and \citet{BE10}. We use the finite horizon framework of \citet{DHP} and \citet{EAH}, with terminal compatibility and positive cycle costs verified for our fee matrix. The related formulation by reflected backward stochastic differential equations follows \citet{EKPPQ}, \citet{HT}, and \citet{HZ}, and \citet{Pham09} and \citet{PS} provide general background. Trading rules under regime switching and their free boundaries are studied by \citet{DZZ10} and \citet{DYZZ16}, and \citet{GPX} analyze the regularity of the boundaries in such a model.

On the side of free boundary regularity, classical and variable coefficient results appear in \citet{Friedman}, \citet{BDM}, \citet{LM}, and \citet{PSU12}. For optimal stopping, \citet{DA} and \citet{DS} establish the continuity and the Lipschitz continuity of free boundaries, \citet{DAP20} prove global $C^1$ regularity of value functions, and \citet{CC07} analyze the exercise boundary of the American put. These results concern a single boundary with a smooth source. Our analysis of junctions treats a source that jumps across a moving interface, which is itself another free boundary.

The numerical study uses an implicit monotone diffusion step and exact maximization over switching routes, based on established approximations for switching problems \citep{GKP,CEK,ACLP} and monotone schemes \citep{BS,KD}. The experiments examine individual fees, payment timing, volatility, inventory penalties, and policies designed under simplified fee schedules. An example with a large closing fee displays a junction and nonmonotone dependence on the horizon. The grids locate the crossing but do not resolve the predicted ratio of one-sided velocities.

The paper is organized as follows. Section~\ref{sec:model} introduces the model and proves the regularity of the value functions. Section~\ref{sec:premium} constructs optimal policies and establishes the threshold structure. Section~\ref{sec:freeboundary} proves the regularity of the boundaries, the transmission law at junctions, the separation theorem under fee balance, and the existence of transverse junctions. Section~\ref{sec:numerics} reports numerical illustrations, and Section~\ref{sec:conclusion} concludes.

\section{Model and regularity of the value functions}\label{sec:model}
In this section, we introduce the trading problem, normalize it by the liquidation value, and establish the regularity of the value functions on which the free boundary analysis rests.

\subsection{Positions, fees, and terminal liquidation}
As in \citet{NP}, the state is a spread process satisfying
\begin{equation}\label{eq:sde}
 \dd X_s=\mu(L-X_s)\dd s+\sigma(X_s)\dd W_s,
 \qquad X_t=x>0,
 \qquad \mu>0,\quad L\ge0.
\end{equation}
We write $\E_{t,x}$ for the expectation given $X_t=x$ and $\E_x$ for the expectation when $X_0=x$.
The regimes are $\I=\{-1,0,1\}$, which represent a short position in the spread, a flat position, and a long position in the spread, respectively. Note that the continuous state $X$ and the discrete position $i$ are different objects, and the model has a single diffusion factor.

Fix a horizon $T<\infty$, a discount rate $\rho>0$, and a holding penalty $\lambda\ge0$. We assign independent positive constant fees to the four primitive transitions,
\begin{equation}\label{eq:fees}
 p_+=e_{0,1},\qquad q_+=e_{1,0},\qquad
 p_-=e_{0,-1},\qquad q_-=e_{-1,0},\qquad
 p_+,q_+,p_-,q_->0.
\end{equation}
Here $p_\pm$ are entry fees and $q_\pm$ are closing fees. We assume no equality, ordering, or balance condition among these four constants in the general model and in Theorems~\ref{thm:actualthresholds} and~\ref{thm:transmission}. The balance conditions of Theorem~\ref{thm:balanced} are stated separately. For a primitive transition $0\leftrightarrow1$ or $0\leftrightarrow-1$, the cash reward is
\begin{equation}\label{eq:gain}
 g_{ij}(x)=(i-j)x-e_{ij},\qquad |i-j|=1.
\end{equation}
A change between $1$ and $-1$ is implemented by two transactions through $0$. Finite instantaneous routes are allowed, just as nondecreasing switching times are allowed in the original model. In the order $(0,1,-1)$, let
\begin{equation}\label{eq:Cmatrix}
 C=\begin{pmatrix}
 0&p_+&p_-\\
 q_+&0&q_++p_-\\
 q_-&q_-+p_+&0
 \end{pmatrix}.
\end{equation}
Thus a reversal from long to short costs $q_++p_-$, and a reversal from short to long costs $q_-+p_+$. The reward of a closed route is
\[
 g^{\rm cl}_{ij}(x)=(i-j)x-C_{ij}.
\]
The two primitive transactions are charged even when they occur at the same time.

A finite horizon requires a convention for the terminal inventory. We impose compulsory liquidation at $T$ with the same fee as an ordinary closing trade,
\begin{equation}\label{eq:terminalH}
 \eta_0=0,\quad \eta_1=q_+,\quad \eta_{-1}=q_-,
 \qquad H_i(x)=ix-\eta_i,\qquad V_i(T,x)=H_i(x).
\end{equation}
Voluntary trades occur strictly before $T$, and the terminal term charges the last liquidation exactly once. For a piecewise constant adapted regime process
$I=(I_s)_{s\in[t,T)}$
taking values in $\I=\{-1,0,1\}$
with initial regime $I_{t-}=i$, we define
\begin{equation}\label{eq:objective}
 \begin{aligned}
 V_i(t,x)=\sup_I\E_{t,x}\bigg[&
 \sum_{t\le\tau_n<T}e^{-\rho(\tau_n-t)}
       g^{\rm cl}_{I_{\tau_n-},I_{\tau_n}}(X_{\tau_n})
 -\lambda\int_t^T e^{-\rho(s-t)}|I_s|\dd s\\
 &+e^{-\rho(T-t)}H_{I_{T-}}(X_T)\bigg].
 \end{aligned}
\end{equation}
Admissible policies have an integrable number of primitive transactions. Policies with finitely many switches suffice for the value, and the optimal policy constructed in Section~\ref{sec:premium} belongs to this class. Note that the state dynamics do not depend on the position.

\subsection{Volatility}
We impose the following sufficient conditions on the volatility.
\begin{assumption}\label{ass:sigma}
The function $\sigma$ belongs to $C^2([0,\infty))\cap C^\infty((0,\infty))$, satisfies $\sigma(0)=0$ and $\sigma(x)>0$ for $x>0$, and for some finite constant $K$,
\begin{equation}\label{eq:sigmacond}
 \sup_{x\ge0}|\sigma'(x)|\le K,
 \qquad
 \sup_{x>0}|\sigma(x)\sigma''(x)|\le K.
\end{equation}
\end{assumption}
In particular, $0<\sigma(x)\le Kx$ for $x>0$. On each compact interval $[a,b]\subset(0,\infty)$, the diffusion coefficient has a strictly positive minimum. No positive lower bound on $\sigma$ on the whole half-line is required.

The first derivative bound ensures well-posedness, moment estimates, and linear growth. The second bound makes
\[
 A(x):=\tfrac12\sigma(x)^2,
 \qquad A''(x)=\sigma'(x)^2+\sigma(x)\sigma''(x)
\]
bounded, which we use in Lemma~\ref{lem:convexsemigroup} to show that the diffusion semigroup preserves convexity. Interior smoothness of $\sigma$ is used in the bootstrap for the regularity of the boundaries, and the value estimates rely on the first two derivative bounds.

\begin{proposition}\label{prop:examples}
Assumption~\ref{ass:sigma} includes
\begin{equation}\label{eq:examples}
 \sigma(x)=\nu x,\quad \nu>0,
 \qquad\text{and}\qquad
 \sigma(x)=x\left(\nu_0+\nu_1\frac{x}{1+x}\right),
 \quad \nu_0>0,\quad\nu_1\ge0.
\end{equation}
Under Assumption~\ref{ass:sigma}, and in particular for both examples,
the solution of \eqref{eq:sde} stays strictly positive and is nonexplosive.
Moreover, for every finite $T>t$,
\[
 \E_{t,x}\left[\sup_{t\le s\le T}X_s^2\right]
 \le C_T(1+x^2).
\]
Its mean is given by
\begin{equation}\label{eq:mean}
 \E_{t,x}X_{t+s}=m_s(x):=L+(x-L)e^{-\mu s}.
\end{equation}
\end{proposition}

\begin{proof}
For the second volatility function in \eqref{eq:examples},
\[
 \sigma'(x)=\nu_0+\nu_1\left(1-\frac1{(1+x)^2}\right),
 \qquad \sigma''(x)=\frac{2\nu_1}{(1+x)^3}.
\]
Note that $0<\sigma(x)\le(\nu_0+\nu_1)x$, and direct computation gives
\[
 |\sigma'(x)|\le\nu_0+\nu_1,
 \qquad
 |\sigma(x)\sigma''(x)|
 \le 2\nu_1(\nu_0+\nu_1)\frac{x}{(1+x)^3}
 \le 2\nu_1(\nu_0+\nu_1).
\]
For $\sigma(x)=\nu x$, we have $\sigma'(x)=\nu$
and $\sigma''(x)=0$. Thus both functions in
\eqref{eq:examples} satisfy the conditions in Assumption~\ref{ass:sigma}.

Since $\sigma$ is Lipschitz continuous on $(0,\infty)$ with $\sigma(0)=0$ by Assumption~\ref{ass:sigma}, extending $\sigma$ by zero
on $(-\infty,0)$ gives a globally Lipschitz coefficient
with linear growth.
The global Lipschitz and linear growth conditions imply
the existence of a unique nonexplosive strong solution.
The standard moment estimates for stochastic differential equations
\cite[Sections 2.3--2.4]{Mao} yield
\[
 \E_{t,x}\left[\sup_{t\le s\le T}X_s^2\right]
 \le C_T(1+x^2).
\]

To prove strict positivity, suppose that $X$ reaches
zero at some finite time.
Before its first hitting time of zero, It\^o's formula gives
\[
 \dd\log X_s=
 \left(\frac{\mu L}{X_s}-\mu-\frac{\sigma(X_s)^2}{2X_s^2}\right)\dd s
 +\frac{\sigma(X_s)}{X_s}\dd W_s.
\]
Since $\mu L/X_s\ge0$ and $\sigma(X_s)/X_s\le K$,
the drift is bounded below and the martingale has bounded
quadratic variation on finite intervals.
The boundedness of $\sigma(X_s)/X_s$ also ensures
that the stochastic integral, stopped at the first hitting
time of zero, has a continuous extension to that time.
Hence $\log X_s$ is bounded below as the
hitting time is approached, which contradicts
$\log X_s\to-\infty$.
We can conclude that $X_s>0$ for all $s\ge t$ almost surely.

Finally, applying It\^o's formula to
$e^{\mu(s-t)}(X_s-L)$ and using \eqref{eq:sde},
we obtain
\[
 e^{\mu s}(X_{t+s}-L)
 =x-L+\int_t^{t+s}e^{\mu(u-t)}
 \sigma(X_u)\dd W_u.
\]
The estimate of the second moment ensures that the stochastic
integral has zero expectation. Taking expectations
yields \eqref{eq:mean}.
\end{proof}

\begin{remark}
The arguments for the regularity of the values and the local boundary arguments also apply on $\R$ when $\sigma\in C^\infty(\R)$ is positive, has linear growth, and has bounded $\sigma'$ and $\sigma\sigma''$. The growth estimates then use $1+|x|$. This includes Ornstein--Uhlenbeck dynamics with constant volatility. The localization to positive states and the explicit existence construction in Section~\ref{sec:occurrence} concern $(0,\infty)$.
\end{remark}

\subsection{Normalization by the liquidation value}
The terminal payoff $H_i(x)=ix-\eta_i$ defined in
\eqref{eq:terminalH} depends on the current position $i$.
To obtain a switching problem with zero terminal data,
we subtract this payoff from each value function.
This measures the value of future trading relative to
immediate liquidation and leaves the optimal switching
strategies unchanged.

Put $c=\rho+\mu$ and let
$F(x):=\mu(L-x)-\rho x=\mu L-cx$
denote the drift of the spread adjusted for discounting. We define
\begin{equation}\label{eq:normalization}
 Q_i(t,x):=V_i(t,x)-H_i(x)=V_i(t,x)-ix+\eta_i.
\end{equation}
Integration by parts for $e^{-\rho(s-t)}I_sX_s$ gives the exact normalized problem
\begin{equation}\label{eq:Qvalue}
 Q_i(t,x)=\sup_I\E_{t,x}\left[
 \int_t^T e^{-\rho(s-t)}f_{I_s}(X_s)\dd s
 -\sum_{t\le\tau_n<T}e^{-\rho(\tau_n-t)}K_{I_{\tau_n-},I_{\tau_n}}
 \right],
\end{equation}
where
\begin{equation}\label{eq:fk}
 f_i(x)=iF(x)-\lambda|i|+\rho\eta_i,
 \qquad K_{ij}=C_{ij}-\eta_i+\eta_j,
 \qquad Q_i(T,x)=0.
\end{equation}
Here $C_{ij}$ denotes the original switching costs
defined in \eqref{eq:Cmatrix}.
Put $\kappa_+=p_++q_+$ and $\kappa_-=p_-+q_-$.
In the order $(0,1,-1)$,
\begin{equation}\label{eq:Kmatrix}
 K=\begin{pmatrix}
 0&\kappa_+&\kappa_-\\
 0&0&\kappa_-\\
 0&\kappa_+&0
 \end{pmatrix}.
\end{equation}
It follows from \eqref{eq:fk}, \eqref{eq:Cmatrix}, and \eqref{eq:terminalH} that
$K_{10}=q_+-\eta_1+\eta_0=0$, while
$K_{01}=p_+-\eta_0+\eta_1=p_++q_+=\kappa_+$.
Similarly, $K_{-1,0}=0$ and $K_{0,-1}=\kappa_-$.
Thus the closing fees are absorbed into the
normalization, while the normalized entry costs
equal the corresponding round trip costs.
Every nontrivial directed cycle has strictly positive
total cost. The triangle inequalities hold,
with equality for the routes through $0$ connecting
the two nonzero positions, since
$K_{1,-1}=K_{10}+K_{0,-1}$ and
$K_{-1,1}=K_{-1,0}+K_{01}$.
The matrix $K$ depends only on the two round trip totals,
while the running rewards $f_i$ and the terminal cash
values $H_i$ retain the separate closing fees.
Both the totals and their allocation between entry and exit
therefore affect the problem.

The normalized problem has the structure used by
\citet{HJnote}, namely a common one dimensional
diffusion, affine running rewards, constant switching
costs, and zero terminal data.
In the rest of this section, we develop the value
estimates directly and use the convexity of the diffusion semigroup
to allow nonlinear volatility.

\subsection{Dynamic programming and elementary estimates}\label{sec:regularity}
Set
\[
 \Lop=A(x)\partial_{xx}+\mu(L-x)\partial_x,
 \quad \Pcal=-\partial_t-\Lop+\rho,
 \quad \M_iQ=\max_{j\ne i}(Q_j-K_{ij}).
\]
The normalized switching system of quasi-variational inequalities (QVI) is
\begin{equation}\label{eq:QVI}
 \min\{\Pcal Q_i-f_i,\ Q_i-\M_iQ\}=0,
 \qquad Q_i(T,x)=0,\qquad i\in\I.
\end{equation}
The obstacles of direct routes are redundant in the original formulation with adjacent modes, but they are convenient for selecting a continuing destination. In the original variables, the adjacent equations are
\begin{align}
 \min\{\Pcal V_0,\ V_0-\max(V_1-x-p_+,V_{-1}+x-p_-)\}&=0,\label{eq:original0}\\
 \min\{\Pcal V_1+\lambda,\ V_1-V_0-x+q_+\}&=0,\label{eq:original1}\\
 \min\{\Pcal V_{-1}+\lambda,\ V_{-1}-V_0+x+q_-\}&=0.\label{eq:originalminus}
\end{align}
The terminal values are given by \eqref{eq:terminalH}.

\begin{lemma}\label{lem:bounds}
For $\tau=T-t$, with a constant depending only on the fixed parameters and $T$,
\begin{align}
 0\le Q_i(t,x)&\le C\tau(1+x),\label{eq:bound}\\
 |Q_i(t,x)-Q_i(t,y)|&\le(1-e^{-c\tau})|x-y|,\label{eq:spacelip}\\
 |Q_i(t+\delta,x)-Q_i(t,x)|&\le C(1+x)\delta
 \quad(0\le\delta\le T-t).\label{eq:timelip}
\end{align}
\end{lemma}

\begin{proof}
For an admissible policy $I$ starting in regime $i$, define
\[
 J_\tau(x;I):=\E_x\left[
 \int_0^\tau e^{-\rho s}f_{I_s}(X_s)\dd s
 -\sum_{s_n<\tau}e^{-\rho s_n}
 K_{I_{s_n-},I_{s_n}}
 \right],
\]
where $s_n$ are the switching times measured from time $0$.
Since the state dynamics, running rewards, and switching costs
are time homogeneous, it follows from \eqref{eq:Qvalue} that
\[
 Q_i(t,x)=\sup_I J_\tau(x;I),\qquad
 Q_i(t+\delta,x)=\sup_I J_{\tau-\delta}(x;I).
\]

To prove the lower bound in \eqref{eq:bound},
consider the policy that immediately closes any initial position
and then remains in regime $0$. By \eqref{eq:fk},
\eqref{eq:terminalH}, and \eqref{eq:Kmatrix},
we have $f_0=0$ and $K_{i0}=0$.
Thus this policy gives $J_\tau(x;I)=0$,
and we deduce that $Q_i(t,x)\ge0$.
Moreover, since $K_{ij}\ge0$ and
$|f_i(x)|\le C(1+x)$ by \eqref{eq:fk}, we have
\[
\begin{aligned}
 J_\tau(x;I)
 &\le \E_x\int_0^\tau e^{-\rho s}
       |f_{I_s}(X_s)|\dd s\\
 &\le C\int_0^\tau(1+\E_xX_s)\dd s\\
 &\le C\tau(1+x),
\end{aligned}
\]
where the last inequality follows from \eqref{eq:mean},
since $\E_xX_s=xe^{-\mu s}+L(1-e^{-\mu s})
\le x+L$.
Taking the supremum over $I$ proves \eqref{eq:bound}.

For $x>y$, let $X^x$ and $X^y$ be the solutions starting from $x$ and $y$, respectively, driven by the same Brownian motion.
By the one dimensional comparison principle for stochastic differential equations, we deduce that $X_s^x\ge X_s^y$,
and their expected difference is $(x-y)e^{-\mu s}$.
Fix any policy $I$ adapted to the Brownian filtration and apply it to both
state processes. Since the switching costs do not depend on
the state, they cancel when we take the difference of the
corresponding payoffs. Note that $|f_i'|\le c$ for each
$i$. It follows that
\[
 |J_\tau(x;I)-J_\tau(y;I)|\le
 c\int_0^\tau e^{-\rho s}\E|X_s^x-X_s^y|\dd s
 =(1-e^{-c\tau})|x-y|.
\]
Here $\E|X_s^x-X_s^y|=(x-y)e^{-\mu s}$
by the comparison principle and \eqref{eq:mean}.
Since the estimate holds for every policy $I$,
taking the supremum, we obtain
\[
 Q_i(t,x)-Q_i(t,y)
 \le (1-e^{-c\tau})|x-y|.
\]
Interchanging $x$ and $y$ proves \eqref{eq:spacelip}.

To establish the upper bound for $Q_i(t,x)-Q_i(t+\delta,x)$,
consider an arbitrary admissible policy $I$ over the horizon
$\tau$. Let $I^-$ denote the policy obtained by deleting all
switches at or after $\tau-\delta$. Since the two policies
coincide before $\tau-\delta$ and are evaluated along the same
state process, the difference between their payoffs is given by
\[
\begin{aligned}
 J_\tau(x;I)-J_{\tau-\delta}(x;I^-)
 &=\E_x\int_{\tau-\delta}^\tau
 e^{-\rho s}f_{I_s}(X_s)\dd s\\
 &\quad-\E_x\sum_{\tau-\delta\le s_n<\tau}
 e^{-\rho s_n}K_{I_{s_n-},I_{s_n}}.
\end{aligned}
\]
Since $K_{ij}\ge0$ by \eqref{eq:Kmatrix}, it follows from the preceding identity,
\eqref{eq:fk}, and \eqref{eq:mean} that
\[
\begin{aligned}
J_\tau(x;I)-J_{\tau-\delta}(x;I^-)
&\le \E_x\int_{\tau-\delta}^\tau
e^{-\rho s}f_{I_s}(X_s)\dd s\\
&\le C\int_{\tau-\delta}^\tau
(1+\E_xX_s)\dd s\\
&\le C(1+x)\delta.
\end{aligned}
\]
Since $I^-$ is admissible for the shorter horizon,
we obtain
\[
J_\tau(x;I)
\le J_{\tau-\delta}(x;I^-)+C(1+x)\delta
\le Q_i(t+\delta,x)+C(1+x)\delta.
\]
Taking the supremum over all admissible policies $I$,
we have
\[
Q_i(t,x)-Q_i(t+\delta,x)\le C(1+x)\delta.
\]
Conversely, consider any admissible policy on
$[0,\tau-\delta]$ and extend it to $[0,\tau]$
by making no switches on $[\tau-\delta,\tau]$.
The same estimate of the running reward then implies that
\[
Q_i(t+\delta,x)-Q_i(t,x)\le C(1+x)\delta.
\]
Combining the two inequalities proves \eqref{eq:timelip}.
The same estimate holds uniformly in the maximum number of admissible switches.
\end{proof}

\subsection{Approximation on time grids}
To establish the convexity of $Q_i(t,\cdot)$, we
approximate the continuous time switching problem
by restricting switching to finite time grids.
An admissible strategy $I$ may switch several times
within a single grid interval, while the approximating
problem allows switching only at grid times.
As the intervals become shorter, distinct switching
times of $I$ eventually lie in separate intervals,
and the approximating strategy captures each
switch at a grid time approaching the original one. Therefore the optimal values
of the approximating problems converge to $Q_i$. Since the value functions on each grid
are convex in $x$, this convergence yields the
convexity of $Q_i(t,\cdot)$ on $(0,\infty)$.

Fix $t\in[0,T)$ and $M\in\mathbb N$. To approximate
$Q_i(t,x)$, we divide $[t,T]$ into $M$ equal
intervals by setting $h=(T-t)/M$ and
$t_m=t+mh$ for $m=0,\ldots,M$.
Let $\bar Q_i^m(x)$ denote the optimal value starting
at $(t_m,x,i)$ when switching is allowed only at
$t_m,\ldots,t_{M-1}$.
To approximate the original value function $Q_i$,
we impose the same terminal condition at $t_M=T$,
namely $\bar Q_i^M(x)=Q_i(T,x)=0$.

At each $t_m$, the chosen regime $j$ is maintained
until $t_{m+1}$. We compute the running reward over
$[t_m,t_{m+1}]$ and use $\bar Q_j^{m+1}$ for the
optimal value over the remaining period $[t_{m+1},T]$.
Thus, measuring time from $t_m$ and starting from
$\bar Q_i^M(x)=0$, we have, for $m=M-1,\ldots,0$,
\begin{equation}\label{eq:grid}
\bar Q_i^m(x)
=\max_{j\in\I}
\left\{
\E_x\left[
\int_0^h e^{-\rho s}f_j(X_s)\dd s
+e^{-\rho h}\bar Q_j^{m+1}(X_h)
\right]-K_{ij}
\right\}.
\end{equation}
For later use, we write
\begin{equation}\label{eq:gridwaiting}
B_j^m(x)
:=\E_x\left[
\int_0^h e^{-\rho s}f_j(X_s)\dd s
+e^{-\rho h}\bar Q_j^{m+1}(X_h)
\right].
\end{equation}
Note that, unlike \eqref{eq:Qvalue}, only the switching
cost $K_{ij}$ at $t_m$ is deducted when regime $i$ is
changed to $j$, while $K_{ii}=0$ if it is maintained.
All subsequent switching costs are already accounted
for in $\bar Q_j^{m+1}$.
With these definitions, we can prove the following proposition.

\begin{proposition}\label{prop:grid}
For each $t\in[0,T)$ and $i\in\I$,
$\bar Q_i^0$ converges to $Q_i(t,\cdot)$
locally uniformly on $(0,\infty)$ as $M\to\infty$.
\end{proposition}

\begin{proof}
Since the original problem allows switching at arbitrary
times, it includes all strategies that switch only at
$t_0,\ldots,t_{M-1}$. This implies that
\begin{equation}\label{Q,0}
   \bar Q_i^0(x)\le Q_i(t,x).
\end{equation}
Conversely, fix any admissible strategy
$I=(I_s)_{s\in[t,T)}$
for \eqref{eq:Qvalue}, with $I_{t-}=i$,
and define its grid approximation $I^M$ by
\[
I_s^M=I_{t_m},\qquad
s\in[t_m,t_{m+1}),\quad m=0,\ldots,M-1.
\]
By construction, $I^M$ is adapted and switches only
at the grid times, and hence it is admissible.

Since the number of switches of $I$ is integrable,
$I$ has finitely many switching times almost surely.
Thus, as $h\to0$, $I_s^M=I_{t_m}\to I_s$
for almost every $s\in[t,T]$, almost surely.
By \eqref{eq:fk}, $|f_i(x)|\le C(1+x)$, while
\eqref{eq:mean} yields
$\E_{t,x}\int_t^T(1+X_s)\dd s<\infty$.
Using the explicit form of $f_i$ in \eqref{eq:fk}, we obtain by the dominated convergence theorem that
\[
\lim_{M\to\infty}
\E_{t,x}\int_t^T e^{-\rho(s-t)}
f_{I_s^M}(X_s)\dd s
=
\E_{t,x}\int_t^T e^{-\rho(s-t)}
f_{I_s}(X_s)\dd s.
\]
By \eqref{eq:Kmatrix}, intermediate switches can only
add entry costs. Hence replacing the switches within
each grid interval by at most one transition at its
right endpoint, while omitting those in the last
interval, cannot increase the total discounted
switching cost. Since $\bar Q_i^0(x)$ is the maximum
payoff in the problem restricted to the grid, the convergence
of the expected running rewards yields
\[
\begin{aligned}
\liminf_{M\to\infty}\bar Q_i^0(x)
\ge \E_{t,x}\bigg[
&\int_t^T e^{-\rho(s-t)}f_{I_s}(X_s)\dd s\\
&-\sum_{t\le\tau_n<T}e^{-\rho(\tau_n-t)}
K_{I_{\tau_n-},I_{\tau_n}}
\bigg].
\end{aligned}
\]
Since $I$ is arbitrary, taking the supremum over
all admissible strategies and using \eqref{Q,0}, we have
\[
Q_i(t,x)
\le\liminf_{M\to\infty}\bar Q_i^0(x)
\le\limsup_{M\to\infty}\bar Q_i^0(x)
\le Q_i(t,x).
\]

Finally, the spatial Lipschitz estimate
\eqref{eq:spacelip} holds for the values restricted to the grid
uniformly in $M$, which yields equicontinuity.
Together with pointwise convergence, this implies
locally uniform convergence on $(0,\infty)$.
\end{proof}

\subsection{Convexity under nonlinear volatility}

\begin{lemma}\label{lem:convexsemigroup}
Under Assumption~\ref{ass:sigma}, the function
$x\mapsto\E_x[\phi(X_s)]$ is convex for every
convex function $\phi$ of at most linear growth
and every $s\ge0$.
Consequently, $Q_i(t,\cdot)$ is convex for every
$t$ and $i$.
\end{lemma}

\begin{proof}
We first consider a smooth convex function $\phi$
with bounded first and second derivatives and set
$u(s,x)=\E_x[\phi(X_s)]$. Writing $b(x)=\mu(L-x)$ and
differentiating $u_s=\Lop u$ twice in $x$, we obtain,
for $z=u_{xx}$,
\begin{equation}\label{eq:convexPDE}
 z_s=Az_{xx}+(b+2A')z_x+(A''-2\mu)z.
\end{equation}
Under Assumption~\ref{ass:sigma}, the drift $b+2A'$
has bounded derivative and linear growth, with
$(b+2A')(0)=\mu L\ge0$. Thus the auxiliary diffusion
$\widehat X$ with this drift and volatility $\sigma$
is positive and nonexplosive by the argument of
Proposition~\ref{prop:examples}. Since $A''-2\mu$
is bounded, applying the Feynman--Kac formula
on bounded subintervals of $(0,\infty)$ and
passing to the limit, we have
\[
 z(s,x)=\E_x\left[
 \exp\left\{\int_0^s(A''(\widehat X_r)-2\mu)\dd r\right\}
 \phi''(\widehat X_s)\right]\ge0.
\]
Hence $u(s,\cdot)$ is convex. For a general convex
function $\phi$ of at most linear growth, choose
smooth convex approximations $\phi_n$ satisfying
$|\phi_n(x)|\le C(1+x)$ uniformly in $n$.
Since $\E_x(1+X_s)<\infty$ by \eqref{eq:mean},
dominated convergence gives
$\E_x[\phi_n(X_s)]\to\E_x[\phi(X_s)]$,
and convexity passes to the limit.

Applying this result to \eqref{eq:gridwaiting},
we obtain the convexity of $B_j^m$ whenever
$\bar Q_j^{m+1}$ is convex, since the expected
running reward is affine in $x$ by
\eqref{eq:fk} and \eqref{eq:mean}, while
the remaining expectation preserves convexity.
As the maximum in \eqref{eq:grid} also preserves
convexity, backward induction from
$\bar Q_i^M=0$ shows that every grid value
is convex. The convergence in
Proposition~\ref{prop:grid} then yields
the convexity of $Q_i(t,\cdot)$.
\end{proof}
\begin{remark}
Note that the convexity result in
Lemma~\ref{lem:convexsemigroup} holds without
assuming that either $\sigma$ or $\sigma^2$
is convex or concave.
The reason is that the affine mean reverting drift
eliminates the term $b''u_x$ when we derive
\eqref{eq:convexPDE}.
For the special case $\sigma(x)=\nu x$, an alternative proof is available from the affine stochastic flow
\[
 X_s^x=Z_s\left(x+\mu L\int_0^sZ_r^{-1}\dd r\right),
 \qquad Z_s=\exp\{(-\mu-\nu^2/2)s+\nu W_s\}.
\]
In that case, each normalized payoff of a fixed policy is affine in $x$, as in \citet{HJnote}.
\end{remark}

\subsection{Spatial regularity and smooth fit}
\begin{theorem}\label{thm:value}
The functions $Q_i$, $i\in\I$, form the unique continuous
viscosity solution of the system \eqref{eq:QVI}
in the class of functions with linear growth.
They satisfy, locally on $[0,T)\times(0,\infty)$,
\begin{equation}\label{eq:valueRegular}
 Q_i\in W^{1,2}_\infty,\qquad
 0\le (Q_i)_{xx}\le
 C_T\frac{1+x}{\sigma(x)^2}\quad\text{a.e.}
\end{equation}
Each spatial slice is $C^{1,1}_{\rm loc}$, and
$(Q_i)_x$ is jointly continuous, locally Lipschitz
in $x$, and locally $1/2$-H\"older in $t$.
In its continuation region, $Q_i$ is $C^\infty$.
\end{theorem}

\begin{proof}
The spatial and temporal Lipschitz estimates in
Lemma~\ref{lem:bounds} imply the continuity of
the value functions $Q_i$. By the dynamic programming
principle and the standard theory of viscosity solutions
for finite horizon optimal switching problems
\citep{DHP,EAH}, these functions solve
\eqref{eq:QVI} in the viscosity sense.

To establish the uniqueness of $Q_i$, we introduce the reversed time $\tau=T-t$ and set
$U_i(\tau,x)=Q_i(T-\tau,x)-\eta_i$ for $i\in\I$.
By \eqref{eq:fk}, the switching terms become
$U_i-U_j+C_{ij}$, and the transformed system is governed by
$\Pcal_\tau:=\partial_\tau-\Lop+\rho$, with initial conditions
$U_i(0,x)=-\eta_i$.
Since $\I$ is finite and $C_{ij}>0$ for $i\ne j$, the switching costs satisfy
$C_{ij}\ge\alpha:=\min_{k\ne\ell}C_{k\ell}>0$.
For each $R>1$, we consider the bounded cylinder
$[0,T]\times[1/R,R]$, where the coefficients of $\Pcal_\tau$
are bounded and Lipschitz continuous.
The comparison argument on bounded domains of
\cite[Theorem~3.3]{PRR} extends to this constant cost matrix.
To see this, consider a positive maximum of the difference
between the subsolution and the supersolution. If the obstacle of the
subsolution is active there, the obstacle inequality of the supersolution
propagates the same maximum to the destination component.
This process reaches a component where the subsolution
lies strictly above its switching obstacle, since a cycle would
contradict the strictly positive total cost. The scalar parabolic
argument by doubling of variables then applies to that component.
To establish the required inequalities at the artificial boundaries
$x=1/R$ and $x=R$, we use the linear growth bounds and introduce the barrier
\[
\Psi(\tau,x)=e^{M\tau}(1+x^2+x^{-1}).
\]
Since $\sigma(x)\le Kx$ and $b(x)=\mu(L-x)$,
we have
\[
\begin{aligned}
\Lop(1+x^2+x^{-1})
&=\sigma(x)^2(1+x^{-3})
  +b(x)(2x-x^{-2})\\
&\le (K^2+\mu L+\mu)(1+x^2+x^{-1}).
\end{aligned}
\]
It follows that
\[
\Pcal_\tau\Psi
\ge (M+\rho-K^2-\mu L-\mu)\Psi>0
\]
for sufficiently large $M$.

Let $\underline U_i$ and $\overline U_i$ be a viscosity subsolution
and a viscosity supersolution, respectively, of the transformed system,
with at most linear growth and initial conditions
$\underline U_i(0,x)=\overline U_i(0,x)=-\eta_i$.
For each fixed $\varepsilon>0$, since $\Psi$ is smooth and
satisfies $\Pcal_\tau\Psi>0$, the viscosity supersolution property yields
\[
\Pcal_\tau(\overline U_i+\varepsilon\Psi)-iF+\lambda|i|
\ge\varepsilon\Pcal_\tau\Psi>0
\]
in the viscosity sense.
Similarly, wherever
$\underline U_i>\max_{j\ne i}(\underline U_j-C_{ij})$,
the viscosity subsolution property implies that
\[
\Pcal_\tau(\underline U_i-\varepsilon\Psi)-iF+\lambda|i|
\le-\varepsilon\Pcal_\tau\Psi<0
\]
in the viscosity sense.
Since $\varepsilon\Psi$ is added to each $\overline U_i$
and subtracted from each $\underline U_i$, the switching terms
remain unchanged.
It follows that $\underline U_i-\varepsilon\Psi$ and
$\overline U_i+\varepsilon\Psi$ are a viscosity subsolution
and a viscosity supersolution, respectively, of the transformed system.
The common initial condition and $\Psi>0$ also imply
\[
\underline U_i(0,x)-\varepsilon\Psi(0,x)
\le-\eta_i
\le\overline U_i(0,x)+\varepsilon\Psi(0,x).
\]
By the linear growth bounds, there exists $C>0$
such that
$\underline U_i(\tau,x)-\overline U_i(\tau,x)
\le C(1+x)$ for all $i\in\I$.
For each $\varepsilon>0$, we can choose
$R>1$ sufficiently large such that
\[
\begin{aligned}
\varepsilon\Psi(\tau,1/R)
&\ge\varepsilon R
\ge C(1+1/R),\\
\varepsilon\Psi(\tau,R)
&\ge\varepsilon R^2
\ge C(1+R).
\end{aligned}
\]
Thus $\underline U_i-\varepsilon\Psi
\le\overline U_i+\varepsilon\Psi$
at $x=1/R$ and $x=R$, and the same inequality
holds at $\tau=0$.
Applying the viscosity comparison principle on
$[0,T]\times[1/R,R]$, we obtain
\[
\underline U_i(\tau,x)-\varepsilon\Psi(\tau,x)
\le\overline U_i(\tau,x)+\varepsilon\Psi(\tau,x),
\qquad (\tau,x)\in[0,T]\times[1/R,R].
\]
Letting $R\to\infty$, we have
$\underline U_i\le\overline U_i+2\varepsilon\Psi$
on $[0,T]\times(0,\infty)$.
Finally, letting $\varepsilon\downarrow0$,
we can conclude that $\underline U_i\le\overline U_i$.
This proves the uniqueness of the viscosity solution
$U_i$, $i\in\I$, in the class of functions with linear growth.
Since $Q_i(t,x)=U_i(T-t,x)+\eta_i$,
the uniqueness of $Q_i$ follows.

We next establish \eqref{eq:valueRegular}. For any $(t,x)\in[0,T)\times(0,\infty)$ and small $h>0$, consider a switching strategy $I$ such that $I_s=i$ for $s\in[t,t+h)$. Since $Q_i(t,x)$ is the supremum over all switching strategies, it follows that
\begin{equation}\label{eq:wait}
Q_i(t,x)\ge\E_{t,x}\left[
\int_t^{t+h}e^{-\rho(s-t)}f_i(X_s)\dd s+
e^{-\rho h}Q_i(t+h,X_{t+h})\right].
\end{equation}
For any nonnegative function $\varphi\in C_c^\infty((0,T)\times(0,\infty))$, we multiply \eqref{eq:wait} by $\varphi(t,x)$, integrate over $(t,x)$, and divide the difference between the two sides by $h$. Passing to the limit as $h\downarrow0$ and using the diffusion generator with integration by parts, we obtain
\[
\iint Q_i\big[\partial_t\varphi-\partial_{xx}(A\varphi)+\partial_x(b\varphi)+\rho\varphi\big]\,\dd t\,\dd x
\ge\iint f_i\varphi\,\dd t\,\dd x,
\]
where $A(x)=\sigma(x)^2/2$ and $b(x)=\mu(L-x)$. Since this inequality holds for every nonnegative $\varphi\in C_c^\infty((0,T)\times(0,\infty))$, we deduce that $\Pcal Q_i-f_i\ge0$ in the distributional sense.

By Lemma~\ref{lem:convexsemigroup}, $Q_i(t,\cdot)$ is convex for every $t$. Thus, for every nonnegative $\varphi\in C_c^\infty((0,T)\times(0,\infty))$, we have $\iint Q_i\partial_{xx}\varphi\,\dd t\,\dd x\ge0$. This shows that the second distributional derivative $\partial_{xx}Q_i$ is represented by a nonnegative Radon measure $\mu_i$ on $(0,T)\times(0,\infty)$. Moreover, \eqref{eq:spacelip} and \eqref{eq:timelip} imply that the weak derivatives $(Q_i)_x$ and $(Q_i)_t$ belong to $L^\infty_{\mathrm{loc}}$. The distributional inequality $\Pcal Q_i-f_i\ge0$ then implies the following inequality between measures,
\begin{equation}\label{eq:measurebound}
0\le A(x)\,\dd\mu_i
\le\big[-(Q_i)_t-b(x)(Q_i)_x+\rho Q_i-f_i\big]\dd t\,\dd x,
\end{equation}
in the distributional sense.
By \eqref{eq:bound}--\eqref{eq:timelip} and \eqref{eq:fk}, the density on the right-hand side of \eqref{eq:measurebound} is bounded above by $C_T(1+x)$ almost everywhere. Hence
\[
0\le A(x)\,\dd\mu_i\le C_T(1+x)\,\dd t\,\dd x.
\]
Since $A(x)=\sigma(x)^2/2>0$ for $x>0$, the preceding measure inequality implies that $\mu_i$ is absolutely continuous with respect to Lebesgue measure. By the Radon--Nikodym theorem, we have
\[
\mu_i(E)=\iint_E (Q_i)_{xx}(t,x)\,\dd t\,\dd x
\]
for every Borel set $E$, where $(Q_i)_{xx}$ denotes the second weak derivative of $Q_i$. We can conclude that
\[
0\le (Q_i)_{xx}(t,x)\le\frac{2C_T(1+x)}{\sigma(x)^2}
\quad\text{a.e.}
\]
Since $\sigma(x)>0$ for $x>0$, this implies that $(Q_i)_{xx}\in L^\infty_{\mathrm{loc}}$. Combining this with the bounds on $(Q_i)_t$ and $(Q_i)_x$, we obtain $Q_i\in W^{1,2}_{\infty,\mathrm{loc}}$, which establishes \eqref{eq:valueRegular}.

The resulting bound on the spatial second derivative gives uniformly bounded second differences for almost every time, and the continuity of $Q_i$ extends these bounds to every time slice. It follows that $Q_i(t,\cdot)\in C^{1,1}_{\rm loc}$. Combining this spatial regularity with \eqref{eq:timelip}, an estimate of difference quotients gives
\[
|(Q_i)_x(t,x)-(Q_i)_x(s,x)|
\le C\left(h+\frac{|t-s|}{h}\right)
\]
for sufficiently small $h>0$. Choosing $h=|t-s|^{1/2}$ yields the local $1/2$-H\"older continuity of $(Q_i)_x$ in time. Together with its local Lipschitz continuity in $x$, this proves the joint continuity of $(Q_i)_x$.

Finally, for each $i\in\I$, $Q_i$ satisfies $\Pcal Q_i=f_i$ in the corresponding continuation set. Since the coefficients of $\Pcal$ are smooth, interior parabolic regularity yields $Q_i\in C^\infty$ in this set.
\end{proof}

\begin{corollary}\label{cor:fit}
At every contact $Q_i=Q_j-K_{ij}$,
\begin{equation}\label{eq:fit}
 (Q_i)_x=(Q_j)_x,
 \qquad (V_i)_x=(V_j)_x+i-j.
\end{equation}
These identities remain valid when several switching constraints are active simultaneously, while the second spatial derivatives need not agree across the switching boundary.
\end{corollary}
\begin{proof}
Since $Q_i\ge Q_j-K_{ij}$, the function $Q_i(t,\cdot)-Q_j(t,\cdot)+K_{ij}$ is nonnegative and attains its minimum zero at every contact point. Thus the differentiability of $Q_i$ and $Q_j$ with respect to $x$ implies that $(Q_i)_x=(Q_j)_x$. The second identity follows from $V_i=Q_i+ix-\eta_i$.
\end{proof}

Theorem~\ref{thm:value} and Corollary~\ref{cor:fit} hold for arbitrary positive fees. Note that the regularity of the values does not depend on any balance among the fees. Fee asymmetry enters only through the location and the shape of the contact sets, which we study next.

\section{Optimal policies and threshold structure}\label{sec:premium}
In this section, we construct an optimal policy and describe the contact sets. We show that a switch occurs only where a strict local gain is available, represent the values through switching premia, and prove that the contact sets consist of four half-lines for arbitrary positive fees.

\subsection{Continuing destinations and verification}
Define
\begin{equation}\label{Def:Regions}
  \C_i=\{Q_i>\M_iQ\},\quad
 \Sset_i=\C_i^c,\quad
 \Sset_{ij}=\{Q_i=Q_j-K_{ij}\}.
\end{equation}
All complements and boundaries below are relative to $[0,T)\times(0,\infty)$.
\begin{lemma}\label{lem:dest}
At any switching point of mode $i$, some $j\ne i$ satisfies $Q_i=Q_j-K_{ij}$ and lies in $\C_j$. A Borel selection of such a destination can be made.
\end{lemma}
\begin{proof}
We follow active edges. A cycle would imply that the sum of its costs is zero, which contradicts the positivity of cycle costs. Thus the finite chain terminates in a continuation mode. The triangle inequalities and the obstacle inequalities imply equality for the consolidated route from the initial mode to that terminal mode. We select the first qualifying index in a fixed ordering.
\end{proof}

\begin{theorem}\label{thm:verification}
Wait until the current value first meets its switching obstacle, then select a continuing destination as in Lemma~\ref{lem:dest}, implementing a route with two steps when necessary. Repeat until $T$ and liquidate. This policy is admissible and optimal for \eqref{eq:objective}.
\end{theorem}
\begin{proof}
The localized It\^o--Krylov formula applies by Theorem~\ref{thm:value}. Along every admissible policy, the discounted value plus the accumulated reward is a supermartingale. For the stated policy, its differential residual vanishes between trades and each jump has equality in the obstacle. This yields equality up to the $n$th trade and an exit time from a compact set of states.

The running rewards, values, and state supremum have integrable bounds uniform in the stopping index. Therefore the expected sum of discounted normalized costs up to this index is uniformly bounded. Each positive normalized cost is at least $\min(\kappa_+,\kappa_-)>0$, and each close with zero cost must follow either the initial position or a change with positive cost. It follows that the expected number of primitive transactions is bounded. No infinite accumulation occurs, and the localization can be removed. The zero terminal value in normalized coordinates leads to equality with $Q_i$. Undoing \eqref{eq:normalization} proves optimality for $V_i$.
\end{proof}

\subsection{Strict switching gains}
In this subsection, we determine the regions in which switching contacts can occur. The starting point is the inequality $\Pcal Q_i-f_i\ge0$ arising from the QVI. At a contact from regime $i$ to regime $j$ where $j$ continues, $Q_j-K_{ij}$ touches $Q_i$ from below. Applying the viscosity supersolution inequality and using $\Pcal Q_j=f_j$ in $\C_j$, we obtain
\[
0\le \Pcal(Q_j-K_{ij})-f_i
=f_j-f_i-\rho K_{ij}.
\]
Thus we expect that $\Sset_{ij}\cap\C_j$ lies in the region where
\begin{equation}\label{eq:G}
 G_{ij}(x)=f_j(x)-f_i(x)-\rho K_{ij}
\end{equation}
is nonnegative. In Proposition~\ref{prop:strict}, we prove that $G_{ij}\ge0$ on $\Sset_{ij}\cap\C_j$ and that this inequality is in fact strict. Since each $G_{ij}$ is affine, the sign of $G'_{ij}$ determines whether the corresponding contacts lie to the left or to the right of the zero $\zeta_{ij}$ of $G_{ij}$, which gives explicit bounds on their locations.

Recall that $f_i(x)=iF(x)-\lambda|i|+\rho\eta_i$,
where $F(x)=\mu L-cx$.
By the definition
$\Sset_{ij}=\{(t,x):Q_i(t,x)=Q_j(t,x)-K_{ij}\}$,
where $K_{ij}=C_{ij}-\eta_i+\eta_j$,
and the additive structure
$K_{1,-1}=K_{10}+K_{0,-1}$ and
$K_{-1,1}=K_{-1,0}+K_{01}$,
the inequalities $Q_i\ge Q_j-K_{ij}$ imply that
$\Sset_{1,-1}=\Sset_{10}\cap\Sset_{0,-1}$ and
$\Sset_{-1,1}=\Sset_{-1,0}\cap\Sset_{01}$.
Thus it suffices to consider the four adjacent transitions.
Their switching gains and zeros are given in the following table.
\begin{center}
\begin{tabular}{llll}
\toprule
Transition & Action & $G_{ij}(x)$ & Zero $\zeta_{ij}$\\
\midrule
$0\to1$ & Open long & $F(x)-\lambda-\rho p_+$ & $(\mu L-\lambda-\rho p_+)/c$\\
$0\to-1$ & Open short & $-F(x)-\lambda-\rho p_-$ & $(\mu L+\lambda+\rho p_-)/c$\\
$1\to0$ & Close long & $-F(x)+\lambda-\rho q_+$ & $(\mu L-\lambda+\rho q_+)/c$\\
$-1\to0$ & Close short & $F(x)+\lambda-\rho q_-$ & $(\mu L+\lambda-\rho q_-)/c$\\
\bottomrule
\end{tabular}
\end{center}
The switching gains associated with direct reversals are
\[
G_{1,-1}=G_{10}+G_{0,-1}
=-2F(x)-\rho(q_++p_-),
\]
\[
G_{-1,1}=G_{-1,0}+G_{01}
=2F(x)-\rho(q_-+p_+).
\]

\begin{proposition}\label{prop:strict}
For each $i\ne j$, we have $G_{ij}(x)\ge0$ at every $(t,x)\in\Sset_{ij}\cap\C_j$, and the inequality is in fact strict. Consequently, the four primitive contact sets satisfy
\begin{align}
 \Sset_{01}&\subset\{x<\zeta_{01}\},&
 \Sset_{0,-1}&\subset\{x>\zeta_{0,-1}\},\label{eq:entryloc}\\
 \Sset_{10}&\subset\{x>\min(\zeta_{10},\zeta_{0,-1})\},&
 \Sset_{-1,0}&\subset\{x<\max(\zeta_{-1,0},\zeta_{01})\}.
 \label{eq:exitloc}
\end{align}
In particular, long entry is impossible at every horizon if $\mu L\le\lambda+\rho p_+$. On exit contacts where $0$ continues, the sharper bounds $x>\zeta_{10}$ and $x<\zeta_{-1,0}$ hold, respectively.
\end{proposition}
\begin{proof}
We first show that $G_{ij}\ge0$ on $\Sset_{ij}\cap\C_j$. Fix $(t_0,x_0)\in\Sset_{ij}\cap\C_j$ and set $u=Q_i-Q_j+K_{ij}$.
We measure elapsed time from $t_0$, so that $X_0=x_0$.
Let $\vartheta_0$ be the first exit time from a small space-time neighborhood of $(t_0,x_0)$ contained in $\C_j$. For any bounded stopping time $\vartheta\le\vartheta_0$, waiting in regime $i$ until $\vartheta$ and then switching to regime $j$, we obtain
\begin{equation}\label{eq:strictwait}
 u(t_0,x_0)\ge-\E\int_0^\vartheta e^{-\rho s}G_{ij}(X_s)\dd s.
\end{equation}
Since $u(t_0,x_0)=0$, choosing $\vartheta=h\wedge\vartheta_0$, dividing by $h$, and letting $h\downarrow0$, we deduce that $G_{ij}(x_0)\ge0$.

We next prove the strict inequality $G_{ij}>0$. Suppose to the contrary that $G_{ij}(x_0)=0$. Since $G'_{ij}$ is a nonzero constant, let $\xi=\operatorname{sgn}G'_{ij}$. For a fixed $M>0$ to be chosen below, take $\delta>0$ sufficiently small such that $2\delta<x_0$ and $[t_0,t_0+M\delta^2]\times[x_0-2\delta,x_0+2\delta]\subset\C_j$, and define the stopping time
\[
\theta=\inf\{s\ge0:\xi(X_s-x_0)\notin(-2\delta,\delta)\}\wedge M\delta^2.
\]
We now prove that the expected integral in \eqref{eq:strictwait} is negative for sufficiently small $\delta$, which contradicts $u(t_0,x_0)=0$. For this purpose, define the rescaled process
\[
Z_s^\delta=\frac{\xi(X_{\delta^2s}-x_0)}{\delta},
\]
and let $\vartheta_\delta$ be its first exit time from $(-2,1)$. Then $\theta=\delta^2(\vartheta_\delta\wedge M)$. Since $G_{ij}(x_0)=0$, we have
\[
\begin{aligned}
&\frac{1}{\delta^3}\E\int_0^\theta
e^{-\rho s}G_{ij}(X_s)\dd s\\
&\qquad=|G'_{ij}|\E\int_0^{\vartheta_\delta\wedge M}
e^{-\rho\delta^2s}Z_s^\delta\dd s.
\end{aligned}
\]
Recall that $X$ satisfies
\[
dX_s=\mu(L-X_s)\dd s+\sigma(X_s)\dd W_s.
\]
By Brownian scaling, $W_s^\delta=\delta^{-1}W_{\delta^2s}$ is again a standard Brownian motion, and
\[
dZ_s^\delta
=\xi\delta\mu(L-X_{\delta^2s})\dd s
+\xi\sigma(X_{\delta^2s})\dd W_s^\delta.
\]
As $\delta\downarrow0$, the drift coefficient vanishes and the diffusion coefficient converges to $\xi\sigma(x_0)$. Therefore $Z^\delta$ converges in distribution to a Brownian diffusion $Z$ starting from zero, with generator $A(x_0)\partial_{zz}$.
Let $\vartheta$ be the first exit time of $Z$ from $(-2,1)$. By Dynkin's formula, the function $p(z)=\E_z\int_0^\vartheta Z_s\dd s$ satisfies
\[
A(x_0)p''(z)=-z,\qquad p(-2)=p(1)=0.
\]
Solving this equation, we obtain
\[
\E_0\int_0^\vartheta Z_s\dd s
=p(0)=-\frac{1}{3A(x_0)}<0.
\]
Thus we can fix a sufficiently large finite $M$ such that
\[
\E_0\int_0^{\vartheta\wedge M}Z_s\dd s<0.
\]
For this fixed $M$, the convergence of the stopped processes yields
\[
\begin{aligned}
&\lim_{\delta\downarrow0}\frac{1}{\delta^3}
\E\int_0^\theta e^{-\rho s}G_{ij}(X_s)\dd s\\
&\qquad=|G'_{ij}|\E_0
\int_0^{\vartheta\wedge M}Z_s\dd s<0.
\end{aligned}
\]
It follows that the expected integral in \eqref{eq:strictwait} is strictly negative for sufficiently small $\delta$. Since $u(t_0,x_0)=0$, this contradicts \eqref{eq:strictwait}. Hence $G_{ij}(x_0)>0$.

We now use the strict positivity of $G_{ij}$ on $\Sset_{ij}\cap\C_j$ to obtain the stated inclusions, taking into account whether the destination regime continues. At $(t,x)\in\Sset_{01}$, we have $Q_0=Q_1-\kappa_+$. If regime $1$ does not continue, then either $Q_1=Q_0$ or $Q_1=Q_{-1}-\kappa_-$. The former contradicts $\kappa_+>0$, while the latter implies
\[
Q_0=Q_{-1}-(\kappa_++\kappa_-)<Q_{-1}-\kappa_-,
\]
which contradicts $Q_0\ge Q_{-1}-\kappa_-$. This implies that $\Sset_{01}\subset\C_1$. Similarly, $\Sset_{0,-1}\subset\C_{-1}$. The strict inequalities $G_{01}>0$ and $G_{0,-1}>0$ then imply that $x<\zeta_{01}$ and $x>\zeta_{0,-1}$, respectively, which proves \eqref{eq:entryloc}. Note that the two entry contacts cannot occur simultaneously, since
\[
G_{01}(x)+G_{0,-1}(x)
=-2\lambda-\rho(p_++p_-)<0.
\]

At $(t,x)\in\Sset_{10}$, we have $Q_1=Q_0$. If regime $0$ continues, then $G_{10}>0$ implies that $x>\zeta_{10}$. Otherwise, regime $0$ must switch to regime $-1$, since switching to regime $1$ would give $Q_0=Q_1-\kappa_+$, which contradicts $\kappa_+>0$. Thus $(t,x)\in\Sset_{0,-1}$, and \eqref{eq:entryloc} implies that $x>\zeta_{0,-1}$. Combining these cases yields
\[
\Sset_{10}\subset\{x>\min(\zeta_{10},\zeta_{0,-1})\}.
\]
Similarly, at $(t,x)\in\Sset_{-1,0}$, we have $Q_{-1}=Q_0$. If regime $0$ continues, then $G_{-1,0}>0$ implies that $x<\zeta_{-1,0}$. Otherwise, regime $0$ must switch to regime $1$, since switching to regime $-1$ would contradict $\kappa_->0$. Thus $(t,x)\in\Sset_{01}$, and we have $x<\zeta_{01}$. Consequently,
\[
\Sset_{-1,0}\subset\{x<\max(\zeta_{-1,0},\zeta_{01})\},
\]
which completes the proof of \eqref{eq:exitloc}.
Finally, if $\mu L\le\lambda+\rho p_+$, then
$\zeta_{01}\le0$, and \eqref{eq:entryloc} implies that
$\Sset_{01}=\varnothing$ for every $t<T$.
\end{proof}

\begin{remark}\label{rem:exitfees}
At a long exit contact, regime $0$ need not belong to
$\C_0$, since it may immediately switch to regime $-1$.
In this case, the relevant strict positivity condition is
$G_{0,-1}>0$, rather than $G_{10}>0$.
Similarly, a short exit contact may be followed by an
immediate switch to regime $1$, for which $G_{01}>0$
is relevant. Thus the two possible continuing destinations
yield distinct constraints on the locations of the exit
contact sets, which explains the minimum and the
maximum in \eqref{eq:exitloc}.
\end{remark}

Proposition~\ref{prop:strict} has a simple economic meaning. The agent opens a long position only where the drift of the spread adjusted for discounting exceeds the holding penalty plus the interest on the entry fee, and symmetrically for a short position. An exit contact, however, need not pass the strict gain test of the closing trade alone. When the flat position is only an intermediate step, the relevant gain is that of the completed reversal. This distinction is the origin of the junctions studied in Section~\ref{sec:freeboundary}.

\subsection{Representation by switching premia}
Let $\D_{ij}$ be the disjoint selection sets of Lemma~\ref{lem:dest}. They cover $\Sset_i$ and lie in $\Sset_{ij}\cap\C_j$. Define
\[
 a_r(\tau)=\frac{1-e^{-r\tau}}r,
 \qquad
 B_i(\tau,x)=i\{e^{-\rho\tau}m_\tau(x)-x\}
 +(\rho\eta_i-\lambda|i|)a_\rho(\tau).
\]
\begin{theorem}\label{thm:integral}
The values satisfy
\begin{equation}\label{eq:premium}
 Q_i(t,x)=B_i(T-t,x)+
 \sum_{j\ne i}\int_t^T e^{-\rho(s-t)}
 \E_{t,x}\bigl[G_{ij}(X_s)\1_{\D_{ij}(s)}(X_s)\bigr]\dd s.
\end{equation}
Together with the obstacle inequalities, $\D_{ij}\subset\Sset_{ij}\cap\C_j$, $\bigcup_{j\ne i}\D_{ij}=\Sset_i$, and nonnegative gains on the selected sets, this characterizes the value vector uniquely. The selector need not be unique on ties.
\end{theorem}
\begin{proof}
In $\C_i$, $\Pcal Q_i=f_i$. On $\D_{ij}$, the zero gap $Q_i-Q_j+K_{ij}$ has zero weak time and spatial derivatives almost everywhere on its zero set. The second spatial derivative also vanishes there almost everywhere, by the property of Sobolev functions on level sets. Since $j$ continues,
\begin{equation}\label{eq:source}
 \Pcal Q_i-f_i=\sum_{j\ne i}G_{ij}\1_{\D_{ij}}\quad\text{a.e.}
\end{equation}
The Feynman--Kac formula with the zero terminal value yields \eqref{eq:premium}. No term of local time is omitted, because the spatial second derivative has no singular part. The baseline $B_i$ is the discounted integral of $\E f_i(X_s)$, computed from \eqref{eq:mean}.

Conversely, a continuous vector with linear growth and selected sets that satisfy the stated conditions and \eqref{eq:premium} satisfy the weak equation \eqref{eq:source}. Local parabolic regularity and complementarity identify the QVI, and uniqueness applies. Note that the sign and complementarity conditions are essential to this converse.
\end{proof}

\begin{remark}
When a transition density $p(s;x,y)$ is available, the expectation in \eqref{eq:premium} becomes $\int_{\D_{ij}(s)}G_{ij}(y)p(s-t;x,y)\dd y$. The representation remains valid without a transition density in closed form. For proportional volatility and $L>0$, the state is an inhomogeneous geometric diffusion whose transition law is not lognormal.
\end{remark}

The same residual provides a representation by reflected backward stochastic differential equations. Along a state path, set $Y_s^i=Q_i(s,X_s)$, $Z_s^i=\sigma(X_s)(Q_i)_x(s,X_s)$, and $A_s^i=\int_t^s(\Pcal Q_i-f_i)(u,X_u)\dd u$. Then
\[
 Y_s^i=\int_s^T\{f_i(X_u)-\rho Y_u^i\}\dd u+A_T^i-A_s^i
       -\int_s^TZ_u^i\dd W_u,
 \qquad Y_T^i=0,
\]
with $Y^i\ge\max_{j\ne i}(Y^j-K_{ij})$ and reflection supported on contact. Moment and derivative estimates ensure square integrability. The reflected system therefore represents the same switching values.

\subsection{Four threshold sections}\label{sec:thresholdsections}
In this subsection, we describe the free boundaries that separate the continuation regions
$\C_i$ from the contact sets $\Sset_{ij}$. We first establish the spatial monotonicity of the differences
$U_0-U_{-1}$ and $U_1-U_0$ between adjacent value functions. This yields four thresholds that describe the
primitive contact sections. In Section~\ref{sec:freeboundary}, the continuity
of these thresholds shows that their graphs form
the entire free boundary.
With $\tau=T-t$ denoting the remaining time, set
$U_i(\tau,x)=V_i(T-\tau,x)-ix$ and define
\begin{equation}\label{eq:D}
 D_1=U_0-U_{-1}=Q_0-Q_{-1}+q_-,
 \qquad D_2=U_1-U_0=Q_1-Q_0-q_+,
\end{equation}
where $Q$ is evaluated at $(T-\tau,x)$.

\begin{theorem}\label{thm:thresholds}
For arbitrary $p_+,q_+,p_-,q_->0$, both $D_1(\tau,\cdot)$ and $D_2(\tau,\cdot)$ are nonincreasing, and
\begin{equation}\label{eq:Dranges}
 -p_-\le D_1\le q_-,
 \qquad -q_+\le D_2\le p_+.
\end{equation}
Thus the four primitive contact sections are described in the following table, where an empty section, or a section equal to the whole domain, is described by an extended endpoint value.
\begin{center}
\begin{tabular}{lll}
\toprule
Action & Contact condition & Spatial section\\
\midrule
Long entry & $D_2=p_+$ & $(0,a_2(\tau)]$\\
Short exit & $D_1=q_-$ & $(0,a_1(\tau)]$\\
Long exit & $D_2=-q_+$ & $[b_2(\tau),\infty)\cap(0,\infty)$\\
Short entry & $D_1=-p_-$ & $[b_1(\tau),\infty)$\\
\bottomrule
\end{tabular}
\end{center}
In particular, whenever the two endpoints for one marginal are finite and active, we have $a_j<b_j$.
\end{theorem}

\begin{proof}
The inequalities $U_i\ge U_j-C_{ij}$ for immediate switching yield \eqref{eq:Dranges}.
To prove the spatial monotonicity of $D_1$ and $D_2$,
we establish the property of decreasing differences
\begin{equation}\label{eq:decreasingdifferences}
 U_k(\tau,y)-U_i(\tau,y)
 \le U_k(\tau,x)-U_i(\tau,x),
 \qquad i<k,\quad x<y.
\end{equation}
In the order $-1<0<1$, the additive structure of the
directed switching costs implies the Monge property
\begin{equation}\label{eq:monge}
 C_{ij}+C_{k\ell}\le C_{i\ell}+C_{kj},
 \qquad i\le k,\quad j\le\ell.
\end{equation}
Since $K_{ij}=C_{ij}-\eta_i+\eta_j$,
the same inequality holds for $K$.

Since $U_i(\tau,x)=Q_i(T-\tau,x)-\eta_i$,
it suffices to establish decreasing differences for $Q_i$.
However, this property is not necessarily preserved
under the supremum over admissible switching strategies.
Thus we use the approximation \eqref{eq:grid} on time grids, where
\[
\bar Q_i^m(x)=\max_{j\in\I}\{B_j^m(x)-K_{ij}\},
\]
with $B_j^m$ defined in \eqref{eq:gridwaiting}.
We prove that $\bar Q_k^m-\bar Q_i^m$ is nonincreasing
in $x$ for every $i<k$ by induction from $m=M$ to $m=0$.
Since $\bar Q_i^M=0$, the property holds at $m=M$.
Suppose that it holds at $m+1$. The monotonicity of
$f_k-f_i$ and \eqref{eq:gridwaiting} then imply that
$B_k^m-B_i^m$ is nonincreasing in $x$ for every $i<k$.
It remains to verify that this property is preserved
by the maximization over switches.

Fix $i<k$ and $x<y$, and choose maximizers
$j$ and $\ell$ for $\bar Q_i^m(x)$ and
$\bar Q_k^m(y)$, respectively.
If $j\le\ell$, the property of decreasing differences
of $B^m$ gives
$B_j^m(x)+B_\ell^m(y)
\le B_j^m(y)+B_\ell^m(x)$.
If $j>\ell$, the Monge property of $K$ gives
$K_{i\ell}+K_{kj}\le K_{ij}+K_{k\ell}$.
By retaining the destinations in the first case
and interchanging them in the second, we obtain
\[
 \bar Q_i^m(x)+\bar Q_k^m(y)
 \le \bar Q_i^m(y)+\bar Q_k^m(x).
\]
This completes the induction. By
Proposition~\ref{prop:grid}, the inequality
passes to $Q_i$ as $M\to\infty$, and
\eqref{eq:decreasingdifferences} follows.

Taking $(i,k)=(-1,0)$ and $(0,1)$, we can conclude that
$D_1$ and $D_2$ are nonincreasing in $x$.
The monotonicity of $D_1$ and $D_2$ then implies
that the four contact sections are half-lines,
with their finite endpoints included by continuity.
Finally, the positive separation $\kappa_-$ or
$\kappa_+$ between the corresponding contact levels,
together with continuity, yields $a_j<b_j$ whenever
both endpoints are finite and active.
\end{proof}

Theorem~\ref{thm:thresholds} gives the trading rule a simple form for every choice of the four fees. At each remaining horizon, the agent opens a long position when the spread falls to $a_2$, closes a short position when it falls to $a_1$, closes a long position when it rises to $b_2$, and opens a short position when it rises to $b_1$. The theorem orders the two thresholds of each marginal, but it says nothing about the order of $a_2$ and $a_1$, or of $b_2$ and $b_1$. These pairs may meet, and Section~\ref{sec:freeboundary} shows what happens at such a meeting.

\subsection{Behavior near maturity}\label{sec:horizon}
Terminal liquidation determines the behavior near maturity. After normalization, $Q_i(T,x)=0$, so exits have zero terminal gap, while long and short entries have gaps $\kappa_+$ and $\kappa_-$, respectively. Estimate \eqref{eq:bound} excludes entry on every compact interval of states sufficiently close to $T$, while early closing may still be optimal.

An exclusion that is uniform over positive states also holds for arbitrary fees. If $\mu L\le\lambda+\rho p_+$, long entry is absent at every horizon by Proposition~\ref{prop:strict}. Otherwise, put
\begin{equation}\label{eq:criticalhorizon}
 C_*=(2\mu+\rho)L+\rho\max(q_+,q_-),
 \qquad \tau_{\rm ex}=\frac{\kappa_+}{C_*}.
\end{equation}
Then long entry is absent for $0<\tau<\tau_{\rm ex}$ at every $x>0$. To see this, note that the localization of entry requires $x<\zeta_{01}<L$, and then $\E_xX_s\le L$. Removing the nonnegative costs in \eqref{eq:Qvalue}, we obtain
\[
 Q_1(T-\tau,x)
 \le\int_0^\tau e^{-\rho s}\E_x\max_i f_i(X_s)\dd s
 \le\tau C_*.
\]
Here $\max_i f_i(z)\le\mu L+cz+\rho\max(q_+,q_-)$. At a long entry contact, $Q_1=Q_0+\kappa_+\ge\kappa_+$, which is a contradiction when $\tau C_*<\kappa_+$. Thus $\tau_{\rm ex}$ gives a sufficient interval of exclusion. A sharper interval in the common fee case is given in Section~\ref{sec:commonhorizon}.

\subsection{Fee levels and the timing of payments}
The original formulation in cash flows and its normalization give complementary comparisons. We write $V^{p,q,\lambda}$ when the dependence on the fees needs to be explicit.
\begin{proposition}\label{prop:feeshift}
For fixed state dynamics, each $V_i$ is nonincreasing in every primitive fee and in $\lambda$. Now fix the two round trip fees $\kappa_\pm$ and choose $0\le\delta_\pm<p_\pm$. Define
\[
 p'_\pm=p_\pm-\delta_\pm,\qquad q'_\pm=q_\pm+\delta_\pm,
 \qquad \delta_* = \max(\delta_+,\delta_-).
\]
For an initially flat position and $\tau=T-t$,
\begin{equation}\label{eq:feeshift}
 0\le V_0^{p',q',\lambda}(t,x)-V_0^{p,q,\lambda}(t,x)
 \le \delta_*\bigl(1-e^{-\rho\tau}\bigr).
\end{equation}
\end{proposition}
\begin{proof}
Under a fixed admissible policy, raising an original fee increases its discounted transaction charges, including terminal liquidation when applicable. Raising $\lambda$ increases its inventory charge. Taking suprema proves the first assertion. Under the reallocation of fees, the normalized matrix $K$ in \eqref{eq:Kmatrix} is unchanged. The normalized running reward increases by $\rho\delta_+$ in regime $1$, by $\rho\delta_-$ in regime $-1$, and by zero in regime $0$. Thus, for every policy, the increase in its normalized reward lies between zero and
\[
 \rho\delta_*\int_0^\tau e^{-\rho s}\dd s
 =\delta_*(1-e^{-\rho\tau}).
\]
Taking suprema and using $V_0=Q_0$ proves \eqref{eq:feeshift}.
\end{proof}
Proposition~\ref{prop:feeshift} has a direct interpretation. Moving a fee from entry to exit postpones its payment and, under discounting, weakly increases the value of a flat position. The bound concerns values, and individual thresholds need not move in a common direction. Section~\ref{sec:allocation} measures this effect and evaluates policies designed under simplified fee schedules.

\section{Free boundaries, junctions, and corners}\label{sec:freeboundary}
In this section, we study the regularity of the four thresholds. We first derive the local obstacle problems satisfied by the switching gaps, then prove regularity for the entry boundaries and for the exit boundaries away from junctions, and finally analyze what happens when an exit boundary meets an entry boundary.

Throughout this section, we use the remaining time $s=T-t$ and suppress the composition $Q_i(T-s,x)$ in the notation. Set
\[
 \widehat\Pcal=\partial_s-A(x)\partial_{xx}-b(x)\partial_x+\rho,
 \qquad b(x)=\mu(L-x).
\]
All local assertions concern $0<s<T$ and $0<x<\infty$.

We use the Lamperti coordinate
\begin{equation}\label{eq:lamperti}
 y=\ell(x)=\int_{x_*}^x\frac{\sqrt2}{\sigma(r)}\dd r,
 \qquad
 \beta(y)=\left(\frac{\sqrt2 b}{\sigma}-\frac{\sigma'}{\sqrt2}\right)(\ell^{-1}(y)),
\end{equation}
where $x_*>0$ is fixed. In this coordinate, the operator is $\partial_s-\partial_{yy}-\beta(y)\partial_y+\rho$. On compact interior spatial intervals, $\ell$ and its inverse are smooth with bounded derivatives and strictly positive first derivatives. We use this change of variable only for local estimates.

\subsection{Local equations for the four thresholds}
By Theorem~\ref{thm:value} and Corollary~\ref{cor:fit}, the switching gaps belong to $W^{1,2}_{\infty,\mathrm{loc}}$, have continuous spatial derivatives, and satisfy smooth fit. If regime $j$ continues locally and $Q_j-K_{ij}$ is locally the obstacle for regime $i$, the gap
\begin{equation}\label{eq:gap}
 u=Q_i-Q_j+K_{ij}
\end{equation}
satisfies
\begin{equation}\label{eq:scalar}
 \min\{u,\widehat\Pcal u+G_{ij}(x)\}=0.
\end{equation}
By Proposition~\ref{prop:strict}, $G_{ij}$ is strictly positive at the corresponding contact point.
It follows from the proof of Proposition~\ref{prop:strict} that, at each entry boundary, the destination regime continues locally and the other entry obstacle is strictly inactive. At each exit boundary, the obstacle of the direct reversal is dominated by $Q_0$, and the entry obstacle of regime $0$ leading back to the exiting regime is strictly inactive. Thus, near each threshold, the corresponding gap satisfies $\min\{u,\widehat\Pcal u+g(s,x)\}=0$ almost everywhere, with
\[
\begin{array}{c|c|c}
\text{Threshold}&u&g(s,x)\\ \hline
a_2&p_+-D_2&G_{01}(x)\\[4pt]
b_1&p_-+D_1&G_{0,-1}(x)\\[4pt]
a_1&q_--D_1&
\begin{cases}
G_{-1,1}(x),&x\le a_2(s),\\
G_{-1,0}(x),&x>a_2(s)
\end{cases}\\[12pt]
b_2&D_2+q_+&
\begin{cases}
G_{10}(x),&x<b_1(s),\\
G_{1,-1}(x),&x\ge b_1(s).
\end{cases}
\end{array}
\]
By Theorem~\ref{thm:thresholds}, the gaps associated with $a_1,a_2$ are nondecreasing in $x$, while those associated with $b_1,b_2$ are nonincreasing. The derivatives of the sources satisfy
\[
 \begin{aligned}
 G_{01}'=G_{-1,0}'=-c,\qquad &G_{-1,1}'=-2c,\\
 G_{0,-1}'=G_{10}'=c,\qquad &G_{1,-1}'=2c,
 \end{aligned}
\]
where $c=\rho+\mu$.
We call a point $(s_0,x_0)\in(0,T)\times(0,\infty)$ a junction if either
\[
 a_1(s_0)=a_2(s_0)=x_0
 \quad\text{or}\quad
 b_1(s_0)=b_2(s_0)=x_0.
\]
That is, a junction is a point where an exit boundary meets an entry boundary.
At a short exit point $(s_0,a_1(s_0))$ with $a_1(s_0)>a_2(s_0)$, the continuity of the value functions ensures that regime $0$ continues locally. If $a_1(s_0)<a_2(s_0)$, local persistence of the long entry contact section is needed to identify $G_{-1,1}$ as the local source. At a junction, the source is discontinuous across $a_2$, since $G_{-1,1}-G_{-1,0}=G_{01}>0$ at the junction by Proposition~\ref{prop:strict}. The same distinction applies to $b_2$ relative to $b_1$.
Thus we first establish the regularity of $a_2$ and $b_1$, whose local equations have smooth sources. The persistence of their contact sections ensures locally smooth sources for the exit equations away from junctions, while their Lipschitz regularity is used to control the moving discontinuities of the sources at junctions.

\subsection{Local estimates and entry boundaries}
For the boundaries $b_1$ and $b_2$, we reflect the spatial coordinate and retain the notation $x$, $A$, $b$, and $\widehat\Pcal$ for the reflected coordinate, coefficients, and operator, respectively. We consider the local obstacle problem
\begin{equation}\label{eq:coneVI}
 \min\{u,\widehat\Pcal u+g(s,x)\}=0,
 \qquad u\in W^{1,2}_{\infty,\mathrm{loc}},\quad u_x\ge0,
\end{equation}
with continuous $u_x$ and locally bounded source $g$. We define
\[
 X(s):=\sup\{x:u(s,x)=0\},
\]
which corresponds to one of $a_1$, $a_2$, $-b_1$, and $-b_2$ in the respective spatial coordinate. We consider a free boundary point $(s_0,x_0)$ with $s_0\in(0,T)$ and $x_0=X(s_0)$ lying in the spatial domain. We establish local estimates under conditions on $g$ that cover both the smooth sources and the discontinuous sources arising at junctions. The first lemma shows that contact persists on a fixed spatial line near a free boundary point.
\begin{lemma}\label{lem:contact-persistence}
Suppose that, for every sufficiently small $r>0$, the source $g$ is smooth in a neighborhood of $\{s_0\}\times[x_0-4r,x_0-r]$, satisfying $g>0$ and $-g_x\ge c_*>0$. Then, for every sufficiently small $r>0$, some $s_-<s_0<s_+$ satisfy
\begin{equation}\label{eq:fixed-sides}
 u(s,x_0-3r)=0,\qquad s\in[s_-,s_+].
\end{equation}
\end{lemma}
\begin{proof}
For every sufficiently small $r>0$, we may choose $s_a<s_0<s_b$ such that
\[
 g(s,x)\ge g_*>0,\qquad -g_x(s,x)\ge c_*>0
\]
on $[s_a,s_b]\times[x_0-4r,x_0-r]$.
We introduce the barrier
\[
 \varphi(x)=\kappa(x-x_0+3r)^2,
 \qquad x_0-4r\le x\le x_0-2r.
\]
Since the coefficients of $\widehat\Pcal$ are bounded on this interval, we choose $\kappa>0$ sufficiently small such that $\widehat\Pcal\varphi+g\ge0$. By the continuity of $u$ and the identity $u(s_0,x)=0$ for $x\le x_0$, we may choose $s_a,s_b$ sufficiently close to $s_0$ such that
\[
 u(s,x_0-4r),\ u(s,x_0-2r)\le\kappa r^2,
 \qquad s\in[s_a,s_b].
\]
We first show that $u(s_*,x_0-2r)=0$ for some $s_*\in(s_a,s_0)$. Suppose, to the contrary, that $u(s,x_0-2r)>0$ for every $s\in(s_a,s_0)$. By spatial monotonicity,
\[
 (s_a,s_0)\times(x_0-2r,x_0-r)\subset\{u>0\}.
\]
Differentiating the equation in the noncontact region with respect to $x$ on this strip, we obtain
\begin{equation}\label{eq:pmeasure}
 \widehat\Pcal_1u_x=-g_x\ge c_*,
 \qquad
 \widehat\Pcal_1=\partial_s-A\partial_{xx}
 -(b+A')\partial_x+\rho-b'.
\end{equation}
For sufficiently small $\varepsilon>0$, the function
\[
 \zeta(s,x)=\varepsilon(s-s_a)(x-x_0+2r)(x_0-r-x)
\]
satisfies $\widehat\Pcal_1\zeta\le c_*$ and vanishes on the parabolic boundary of the strip. Since $u_x\ge0$, applying the comparison principle on the strip yields $u_x\ge\zeta$. Letting $s\uparrow s_0$ and using the continuity of $u_x$, we obtain $u_x(s_0,x)>0$ for $x\in(x_0-2r,x_0-r)$, which contradicts $u(s_0,x)=0$ on this interval. Hence $u(s_*,x_0-2r)=0$ for some $s_*\in(s_a,s_0)$.
By spatial monotonicity and nonnegativity of $u$, we have
\[
 u(s_*,x)=0\le\varphi(x),\qquad x\in[x_0-4r,x_0-2r].
\]
Together with the lateral boundary inequalities, this implies that $u\le\varphi$ on the parabolic boundary of $(s_*,s_b)\times(x_0-4r,x_0-2r)$. On $\{u>\varphi\}$, the equation in the noncontact region gives $\widehat\Pcal(u-\varphi)=-g-\widehat\Pcal\varphi\le0$. Applying the comparison principle \cite[Corollary 7.4]{Lieberman} on the set $\{u>\varphi\}$ gives $u\le\varphi$ in $(s_*,s_b)\times(x_0-4r,x_0-2r)$, and hence
\begin{equation}\label{eq:forward-persistence}
 u(s,x_0-3r)=0,\qquad s_*\le s\le s_b.
\end{equation}
Since $s_*<s_0<s_b$, this proves \eqref{eq:fixed-sides}.
\end{proof}
\begin{remark}\label{rem:interior-persistence}
The persistence property \eqref{eq:fixed-sides} implies that $\liminf_{s\to s_0}X(s)\ge X(s_0)$. Since $u(s_0,x)>0$ for every $x>X(s_0)$, the continuity of $u$ yields $\limsup_{s\to s_0}X(s)\le X(s_0)$. This implies that $X$ is continuous at $s_0$. For an interior spatial contact point, the same proof applies to intervals contained in the contact section at time $s_0$, with the barrier centered at the given point. This gives local persistence whenever the source is smooth and satisfies $g>0$ and $-g_x>0$ near that point, including contact sections with no finite spatial endpoint.
\end{remark}
The next lemma bounds the time derivative of the gap by its spatial derivative. This estimate is the source of the Lipschitz regularity of the boundaries.
\begin{lemma}\label{lem:cone}
Suppose that the hypotheses of Lemma~\ref{lem:contact-persistence} hold. In the Lamperti coordinate \eqref{eq:lamperti}, reflected when necessary so that the gap is nondecreasing, we denote the transformed source again by $g$. Suppose further that, in a neighborhood of the transformed free boundary point, some constants $k,c_*>0$ satisfy
\begin{equation}\label{eq:source-increments}
 \begin{aligned}
 g(s,y-kh)-g(s,y)&\ge c_*kh,\\
 g(s+h,y-kh)-g(s,y)&\ge c_*kh,\\
 g(s,y-kh)-g(s+h,y)&\ge c_*kh
 \end{aligned}
\end{equation}
almost everywhere for every sufficiently small $h>0$. Then, in a neighborhood of $(s_0,x_0)$,
\begin{equation}\label{eq:coneestimate}
 |u_s|\le C u_x\qquad\text{a.e.}
\end{equation}
Consequently, $X$ is locally Lipschitz. For a nonincreasing gap in the original spatial coordinate, the estimate reads $|u_s|\le C(-u_x)$.
\end{lemma}
\begin{proof}
We work in the Lamperti coordinate, reflected when necessary, and denote the transformed gap and source again by $u$ and $g$. The corresponding operator is
\[
 \mathcal P_0=\partial_s-\partial_{yy}
 -\beta(y)\partial_y+\rho,
\]
where $\beta$ denotes the corresponding smooth drift.
We denote the transformed free boundary point by $(s_0,y_0)$. By Lemma~\ref{lem:contact-persistence}, we may choose $l<y_0$ arbitrarily close to $y_0$ such that $u(s,l)=0$ for all $s$ sufficiently close to $s_0$. Since $u(s_0,y_0)=0$ and $u(s_0,y)>0$ for $y>y_0$, the mean value theorem provides a point $r_1>y_0$, arbitrarily close to $y_0$, such that $u_y(s_0,r_1)>0$. By the continuity of $u_y$, we may choose $s_-<s_0<s_+$ and $m>0$ such that $u(s,l)=0$ and $u_y(s,y)\ge m$ for $s\in[s_-,s_+]$, with the derivative bound holding for all $y$ in a neighborhood of $r_1$. We consider the cylinder $Q=(s_-,s_+)\times(l,r_1)$.
For sufficiently small $h>0$, we define $y_h=y-kh$ and
\[
 \begin{aligned}
 u^h(s,y)&=u(s+h,y),&
 q_h&=\frac{u^h-u}{h},\\
 r_h&=\frac{u(s,y)-u(s,y_h)}{h},&
 r_h^h&=\frac{u(s+h,y)-u(s+h,y_h)}{h}.
 \end{aligned}
\]
These difference quotients are considered on $Q_h=(s_-,s_+-h)\times(l,r_1)$, with their arguments in a slightly larger local neighborhood. Spatial monotonicity implies that $r_h,r_h^h\ge0$, while the local bound on $u_s$ implies that $|q_h|\le M$ for some $M>0$ independent of $h$.
For $U=u$ or $U=u^h$, direct computation gives
\begin{equation}\label{eq:shift-error}
 \mathcal P_0[U(s,y_h)]-(\mathcal P_0 U)(s,y_h)
 =[\beta(y_h)-\beta(y)]U_y(s,y_h).
\end{equation}
Since the spatial derivative of $u$ vanishes at the free boundary point and is continuous, we may choose the local neighborhood sufficiently small such that
\begin{equation}\label{eq:shift-error-bound}
 \frac{|\beta(y_h)-\beta(y)|}{h}
 |U_y(s,y_h)|\le\frac{c_*k}{2}.
\end{equation}
If $u^h(s,y_h)>0$, spatial monotonicity implies that $u^h(s,y)>0$. By the equation in the noncontact region, \eqref{eq:source-increments}, and \eqref{eq:shift-error-bound}, we obtain
\[
 \begin{aligned}
 \mathcal P_0r_h^h
 &\ge\frac{g(s+h,y_h)-g(s+h,y)}{h}
 -\frac{c_*k}{2}\\
 &\ge\frac{c_*k}{2}.
 \end{aligned}
\]
Moreover, using $\mathcal P_0u+g\ge0$ at $(s,y)$ and the equation in the noncontact region at $(s+h,y_h)$, we obtain
\[
 \begin{aligned}
 \mathcal P_0(r_h^h-q_h)
 &\ge\frac{g(s+h,y_h)-g(s,y)}{h}
 -\frac{c_*k}{2}\\
 &\ge\frac{c_*k}{2}.
 \end{aligned}
\]
Similarly, on $\{u(s,y_h)>0\}$, we have
\[
 \begin{aligned}
 \mathcal P_0r_h
 &\ge\frac{g(s,y_h)-g(s,y)}{h}-\frac{c_*k}{2}
 \ge\frac{c_*k}{2},\\
 \mathcal P_0(r_h+q_h)
 &\ge\frac{g(s,y_h)-g(s+h,y)}{h}-\frac{c_*k}{2}
 \ge\frac{c_*k}{2}.
 \end{aligned}
\]
All these inequalities are understood almost everywhere on the indicated sets.
With a constant $C_0\ge s_+-s_-$, we define
\[
 W_h=C_0r_h^h-(s-s_-)q_h,\qquad
 V_h=C_0r_h+(s-s_-)q_h.
\]
On $\{W_h<0\}$, we have $q_h>0$ and $u^h(s,y_h)>0$. To see this, note that if $u^h(s,y_h)=0$, then
\[
 hW_h=(C_0-s+s_-)u^h+(s-s_-)u\ge0,
\]
which is a contradiction. Therefore, on $\{W_h<0\}$,
\[
 \begin{aligned}
 \mathcal P_0W_h
 &=(C_0-s+s_-)\mathcal P_0r_h^h\\
 &\quad+(s-s_-)\mathcal P_0(r_h^h-q_h)-q_h\\
 &\ge C_0c_*k/2-M.
 \end{aligned}
\]
Similarly, on $\{V_h<0\}$, we have $u(s,y_h)>0$ and
\[
 \begin{aligned}
 \mathcal P_0V_h
 &=(C_0-s+s_-)\mathcal P_0r_h\\
 &\quad+(s-s_-)\mathcal P_0(r_h+q_h)+q_h\\
 &\ge C_0c_*k/2-M.
 \end{aligned}
\]
At $s=s_-$, both functions are nonnegative by spatial monotonicity. At $y=l$, the fixed contact line and spatial monotonicity give $W_h=V_h=0$. At $y=r_1$, we have $r_h,r_h^h\ge mk$ for sufficiently small $h>0$. Since $|q_h|\le M$, we may choose $C_0$ sufficiently large, independently of $h$, such that both functions are nonnegative on the parabolic boundary of $Q_h$ and satisfy the supersolution inequalities on their respective negative sets. Applying the comparison principle on the respective negative sets of $W_h$ and $V_h$, we obtain $W_h\ge0$ and $V_h\ge0$ in $Q_h$. Consequently,
\begin{equation}\label{eq:two-quotient-bound}
 -C_0r_h\le(s-s_-)q_h\le C_0r_h^h.
\end{equation}
As $h\downarrow0$, $q_h\to u_s$ almost everywhere, while $r_h,r_h^h\to ku_y$ by the continuity of $u_y$. On a smaller cylinder with $s-s_-$ bounded away from zero, we obtain $|u_s|\le C u_y$ almost everywhere. Returning to the spatial coordinate of \eqref{eq:coneVI} yields \eqref{eq:coneestimate}, since the derivative of the coordinate transformation is locally bounded above and away from zero.
Finally, \eqref{eq:coneestimate} implies that $u_s+Cu_x\ge0$ and $-u_s+Cu_x\ge0$ almost everywhere. By mollification and integration along line segments in a smaller cylinder, we obtain
\[
 u(s_2,x_2)\ge u(s_1,x_1)
 \quad\text{if }x_2-x_1\ge C|s_2-s_1|.
\]
By Lemma~\ref{lem:contact-persistence} and the continuity of $u$, we may choose fixed spatial points $x_l<x_0<x_r$ strictly inside this cylinder such that $u(s,x_l)=0$ and $u(s,x_r)>0$ for all $s$ sufficiently close to $s_0$. Hence $x_l\le X(s)<x_r$. By restricting the time interval further, we ensure that $x+C|s_2-s_1|$ remains inside the cylinder whenever $x$ is sufficiently close to $X(s_1)$. For $x>X(s_1)$ sufficiently close to $X(s_1)$, we obtain
\[
 u(s_2,x+C|s_2-s_1|)\ge u(s_1,x)>0.
\]
Letting $x\downarrow X(s_1)$, we have $X(s_2)\le X(s_1)+C|s_2-s_1|$. Interchanging $s_1$ and $s_2$, we obtain
\[
 |X(s_2)-X(s_1)|\le C|s_2-s_1|.
\]
This proves the local Lipschitz regularity of $X$.
\end{proof}
The following lemma gives linear and quadratic growth of the gap away from the free boundary.
\begin{lemma}\label{lem:nondegeneracy}
Under the hypotheses of Lemma~\ref{lem:cone}, on a sufficiently small neighborhood of $(s_0,x_0)$ and on the noncontact side,
\begin{equation}\label{eq:quadgrowth}
 \begin{aligned}
 c_0(x-X(s))&\le u_x(s,x)\le C(x-X(s)),\\
 c_1(x-X(s))^2&\le u(s,x)\le C(x-X(s))^2
 \end{aligned}
\end{equation}
for some constants $c_0,c_1,C>0$. The corresponding estimates for a nonincreasing gap hold with the distance measured towards its noncontact side and with $-u_x$ in place of $u_x$.
\end{lemma}
\begin{proof}
The upper bounds follow from smooth fit and the local bound on $u_{xx}$. The first inequality in \eqref{eq:source-increments} implies that the spatial derivative of the transformed source is bounded above by a strictly negative constant in the distributional sense. Returning to the spatial coordinate of \eqref{eq:coneVI} preserves this property, possibly with a smaller constant $c_*>0$. Differentiating the equation in the noncontact region in distributions, we obtain
\[
 \widehat\Pcal_1u_x=-\partial_xg\ge c_*
 \qquad\text{in }\{u>0\},
\]
where $\widehat\Pcal_1$ is defined in \eqref{eq:pmeasure}.
Since $g$ is locally bounded and nonincreasing in the spatial variable, its spatial distributional derivative is a locally finite measure with locally uniformly bounded total variation in time. In one space dimension, this measure belongs locally to $L^\infty(H^{-1})$. Note that $u_x$ is continuous and $u_{xx}$ is locally bounded.
By Lemma~\ref{lem:cone}, $X$ is locally Lipschitz. We choose $d_0>0$ and an interval $[s_a,s_b]$ with $s_a<s_0<s_b$ such that the strip
\[
 \{(s,x):s_a<s<s_b,\ 0<x-X(s)<d_0\}
\]
is contained in the local neighborhood. Writing the equation for $u_x$ in divergence form,
\[
 (u_x)_s-\partial_x(Au_{xx})
 -bu_{xx}+(\rho-b')u_x=-\partial_xg,
\]
and translating the strip to a fixed spatial interval, we obtain the energy regularity required for the weak comparison principle.
We introduce the barrier
\[
 \zeta(s,x)=\varepsilon(s-s_a)
 (x-X(s))(d_0-x+X(s)).
\]
Since $X$ is Lipschitz, all the terms in $\widehat\Pcal_1\zeta$ are bounded in absolute value by a constant times $\varepsilon$ almost everywhere. We choose $\varepsilon>0$ sufficiently small such that $\widehat\Pcal_1\zeta\le c_*$. Since $\zeta$ vanishes on the parabolic boundary of the strip and $u_x\ge0$, applying the weak comparison principle on the strip yields $u_x\ge\zeta$.
Restricting to a smaller time interval and to $0<x-X(s)<d_0/2$, we obtain $u_x(s,x)\ge c_0(x-X(s))$. Integrating from $X(s)$ to $x$ yields the lower quadratic bound for $u$.
\end{proof}
We are now ready to state the regularity of a free boundary with a smooth source.
\begin{theorem}\label{thm:regulargraph}
Suppose that \eqref{eq:coneVI} holds near $(s_0,x_0)$ with a smooth source $g=g(x)$ that does not depend on time and satisfies $g(x_0)>0$ and $g'(x_0)<0$. Then $X$ is locally $C^\infty$ near $s_0$.
\end{theorem}
\begin{proof}
Since $g$ is smooth and satisfies $g(x_0)>0$ and $g'(x_0)<0$, the hypotheses of Lemma~\ref{lem:contact-persistence} hold. The source remains independent of time after the Lamperti transformation, and its spatial derivative is bounded above by a strictly negative constant on a sufficiently small neighborhood. Hence \eqref{eq:source-increments} follows directly from the mean value theorem.
It follows from Lemmas~\ref{lem:contact-persistence}--\ref{lem:nondegeneracy} that $X$ is locally Lipschitz and that the estimates \eqref{eq:coneestimate} and \eqref{eq:quadgrowth} hold.
In the noncontact region, we write $w=u_s$. Interior parabolic regularity yields $\widehat\Pcal w=0$, while the estimate $|w|\le C u_x\le C(x-X(s))$ provides a continuous zero trace at the free boundary.
Since $X$ is Lipschitz in time, its graph is a parabolic $C^{1+\alpha}$ graph for every $\alpha<1$. By the local boundary estimate of \cite[Corollary~5.3]{Kuk}, with the bounded term of order zero moved to the right-hand side, we obtain $w\in C_p^{1+\alpha}$ up to the noncontact boundary for every $0<\alpha<1$. The equation in the noncontact region and the zero traces of $u,u_x,w$ imply that
\[
 \lim_{x\downarrow X(s)}u_{xx}(s,x)
 =\frac{g(X(s))}{A(X(s))}>0.
\]
This convergence is locally uniform in $s$. Integrating $w_x$ and $u_{xx}$ from the free boundary, we obtain
\[
 \frac{w(s,x)}{u_x(s,x)}
 \longrightarrow
 \frac{A(X(s))w_x(s,X(s)^+)}{g(X(s))}
 \qquad(x\downarrow X(s)),
\]
locally uniformly in time.
For sufficiently small $\epsilon>0$, the level graph $u(s,X_\epsilon(s))=\epsilon$ is $C^1$ and satisfies $X_\epsilon'=-w/u_x$ along the graph. By \eqref{eq:quadgrowth}, $X_\epsilon\to X$ uniformly on a sufficiently small time interval. The preceding convergence of the quotient implies uniform convergence of $X_\epsilon'$ and yields the velocity identity
\begin{equation}\label{eq:smooth-velocity}
 X'(s)=-\frac{A(X(s))}{g(X(s))}
 w_x(s,X(s)^+).
\end{equation}
The parabolic $C^\alpha$ regularity of $w_x$ and the Lipschitz regularity of $X$ yield $X\in C^{1,\gamma}$ for every $\gamma<1/2$.
To establish higher regularity, we introduce $\widetilde w(s,y)=w(s,X(s)+y)$ for $y>0$. The equation and boundary condition for $\widetilde w$ are
\[
 \begin{aligned}
 \widetilde w_s-A(X(s)+y)\widetilde w_{yy}
 -[b(X(s)+y)+X'(s)]\widetilde w_y
 +\rho\widetilde w&=0,\\
 \widetilde w(s,0)&=0.
 \end{aligned}
\]
Since the coefficients and $g$ are smooth functions of the spatial variable, if $X\in C^{1+\nu}$ in time for a noninteger $\nu>0$, then the coefficients of the transformed equation have parabolic H\"older regularity of every positive noninteger order strictly below $2\nu$. Applying the local boundary Schauder estimates of \citet{Lieberman}, we obtain parabolic H\"older regularity of $\widetilde w$ of every noninteger order strictly below $2+2\nu$. In particular, $s\mapsto\widetilde w_y(s,0)$ has time regularity of every noninteger order strictly below $\nu+1/2$. By \eqref{eq:smooth-velocity}, the regularity of $X$ improves by any fixed increment less than $1/2$, avoiding integer H\"older exponents. Iterating this argument yields $X\in C^\infty$ locally in time.
\end{proof}
Applying Theorem~\ref{thm:regulargraph} to the entry gaps with sources $G_{01}$ and $G_{0,-1}$, we obtain the local $C^\infty$ regularity of $a_2$ and $b_1$ at all points of their graphs in $(0,T)\times(0,\infty)$. Remark~\ref{rem:interior-persistence} also gives local persistence of the interiors of their contact sections.

\subsection{Exit boundaries and junctions}
We now apply the preceding results to the exit boundaries $a_1$ and $b_2$. The following theorem is the first main result of this section. It holds for four arbitrary positive fees.
\begin{theorem}\label{thm:actualthresholds}
Under Assumption~\ref{ass:sigma}, with arbitrary four positive constant fees, the following conclusions hold.
\begin{enumerate}[label=(\roman*)]
\item All four actual thresholds $a_1,a_2,b_1,b_2$ are locally Lipschitz at every finite interior active point.
\item The entry boundaries $a_2$ and $b_1$ are $C^\infty$ on their interior active time domains.
\item The short exit boundary $a_1$ is $C^\infty$ wherever it does not meet $a_2$, and the long exit boundary $b_2$ is $C^\infty$ wherever it does not meet $b_1$.
\end{enumerate}
\end{theorem}
\begin{proof}
The regularity of the entry boundaries has already been established in the preceding subsection.
We first consider a short exit point $(s_0,x_0)$ with $x_0=a_1(s_0)\ne a_2(s_0)$. If $a_1(s_0)>a_2(s_0)$, regime $0$ continues locally, and the gap $u=Q_{-1}-Q_0$ satisfies the scalar obstacle problem with source $G_{-1,0}$. If $a_1(s_0)<a_2(s_0)$, the point lies in the interior of the long entry contact section. By Remark~\ref{rem:interior-persistence}, this contact section persists locally, and the source of the gap is $G_{-1,1}$. In both cases, Proposition~\ref{prop:strict} ensures strict positivity of the corresponding source at the contact point. Since $G_{-1,0}'=-c$ and $G_{-1,1}'=-2c$, Theorem~\ref{thm:regulargraph} yields the smoothness of $a_1$. The same argument, after reflecting the spatial coordinate, proves the smoothness of $b_2$ away from $b_1$.
It remains to consider the junctions. Suppose that $a_1(s_0)=a_2(s_0)=x_0$. At this point,
\[
 Q_{-1}=Q_0=Q_1-\kappa_+.
\]
Since $\kappa_+,\kappa_->0$, regime $1$ continues locally and the short entry obstacle of regime $0$ is strictly inactive. Thus, locally around $(s_0,x_0)$, we have $\widehat\Pcal Q_0=f_0$ on $x>a_2(s)$ and $Q_0=Q_1-\kappa_+$ on $x\le a_2(s)$. Consequently, the short exit gap $u=Q_{-1}-Q_0$ satisfies \eqref{eq:coneVI} with
\begin{equation}\label{eq:moving-source}
 g(s,x)=\begin{cases}
 G_{-1,1}(x),&x\le a_2(s),\\
 G_{-1,0}(x),&x>a_2(s).
 \end{cases}
\end{equation}
By Proposition~\ref{prop:strict}, we have $G_{-1,1}(x_0)>0$ and $G_{01}(x_0)>0$. Since $G_{-1,1}-G_{-1,0}=G_{01}$, the explicit expressions for $G_{ij}$ give, locally around $x_0$,
\begin{equation}\label{eq:conesign}
 G_{-1,1}'=-2c,\qquad G_{-1,0}'=-c,\qquad
 G_{-1,1}>G_{-1,0},\qquad G_{-1,1}>0.
\end{equation}
Since $a_2$ is continuous and $a_2(s_0)=x_0$, for every sufficiently small $r>0$, we have $a_2(s)>x_0-r$ for all $s$ sufficiently close to $s_0$. Thus $g=G_{-1,1}$ in a neighborhood of $\{s_0\}\times[x_0-4r,x_0-r]$. By \eqref{eq:conesign}, the hypotheses of Lemma~\ref{lem:contact-persistence} hold.
We next verify \eqref{eq:source-increments}. Since $a_2$ is locally Lipschitz and $\ell$ is smooth, some constant $L_*>0$ satisfies
\[
 |\ell(a_2(s+h))-\ell(a_2(s))|\le L_*h
\]
for sufficiently small $h>0$. In the Lamperti coordinate, we denote the transformed source again by $g$. Its two branches are $G_{-1,1}(\ell^{-1}(y))$ and $G_{-1,0}(\ell^{-1}(y))$. By \eqref{eq:conesign} and the strict positivity of $(\ell^{-1})'$, the derivatives of both branches are bounded above by $-c_*<0$ on a sufficiently small neighborhood, and the left branch strictly dominates the right branch.
We choose $k>L_*$ and put $y_h=y-kh$. Then
\[
 \begin{aligned}
 y<\ell(a_2(s))
 &\ \Longrightarrow\ y_h<\ell(a_2(s+h)),\\
 y<\ell(a_2(s+h))
 &\ \Longrightarrow\ y_h<\ell(a_2(s)).
 \end{aligned}
\]
Thus, in either source difference across times in \eqref{eq:source-increments}, the shifted spatial argument $y_h$ cannot belong to the right branch while the unshifted argument $y$ belongs to the left branch. If both arguments belong to the same branch, the corresponding lower bound in \eqref{eq:source-increments} follows from its spatial derivative bound. If the shifted argument belongs to the left branch and the unshifted argument belongs to the right branch, we have
\[
 \begin{aligned}
 &G_{-1,1}(\ell^{-1}(y_h))-G_{-1,0}(\ell^{-1}(y))\\
 &\quad\ge G_{-1,0}(\ell^{-1}(y_h))-G_{-1,0}(\ell^{-1}(y))\\
 &\quad\ge c_*kh.
 \end{aligned}
\]
The same reasoning applies to the purely spatial source difference. Thus all three inequalities in \eqref{eq:source-increments} hold almost everywhere, independently of the direction of motion of $a_2$.
Applying Lemmas~\ref{lem:cone} and~\ref{lem:nondegeneracy}, we obtain \eqref{eq:coneestimate}, \eqref{eq:quadgrowth}, and the local Lipschitz regularity of $a_1$ in a neighborhood of the junction.
Finally, at a junction $b_2(s_0)=b_1(s_0)=x_0$, the long exit gap $u=Q_1-Q_0$ satisfies
\begin{equation}\label{eq:junctionVI}
 \min\{u,\widehat\Pcal u+g(s,x)\}=0,
\end{equation}
where
\begin{equation}\label{eq:junctionsource}
 g(s,x)=\begin{cases}
 G_{10}(x),&x<b_1(s),\\
 G_{1,-1}(x),&x\ge b_1(s).
 \end{cases}
\end{equation}
The corresponding identities and signs are
\begin{equation}\label{eq:sourcejump}
 G_{1,-1}-G_{10}=G_{0,-1},\qquad
 G_{0,-1}(x_0)>0,\qquad G_{1,-1}(x_0)>0.
\end{equation}
Since $G_{10}'=c$, $G_{1,-1}'=2c$, and $b_1$ is already locally Lipschitz, reflection of the spatial coordinate gives precisely the source conditions verified above for the junction between $a_1$ and $a_2$. Applying the same lemmas yields $|u_s|\le C(-u_x)$, the corresponding estimates of spatial nondegeneracy, and the local Lipschitz regularity of $b_2$. This completes the proof.
\end{proof}

Theorem~\ref{thm:actualthresholds} shows that the only possible loss of smoothness occurs at a junction, where the agent closes a position and opens the opposite one at the same time. Away from junctions, every threshold is as smooth as in the classical one boundary problem.

\subsection{Velocity transmission at a junction}
\label{sec:transmission}
The exit velocity may jump when the exit boundary crosses the entry
boundary. In this subsection, we show that integrating the source up to the exit location
gives a coordinate with a continuous derivative, and we use this coordinate
to determine both one-sided velocities.

We use the Lamperti coordinate \eqref{eq:lamperti} and now straighten the entry interface. Near either junction, let $y_e(s)$ be the
Lamperti coordinate of the smooth entry boundary, and choose an
orientation $\omega$ as in the following table.
\begin{equation}\label{eq:junctioncoordinates}
\begin{array}{c|c|c|c}
\text{junction}&y_e(s)&\omega&d(s)\\ \hline
b_2=b_1&\ell(b_1(s))&1&\ell(b_2(s))-y_e(s)\\
a_1=a_2&\ell(a_2(s))&-1&y_e(s)-\ell(a_1(s)).
\end{array}
\end{equation}
Put $z=\omega(y-y_e(s))$. In both cases, the primitive exit gap $v$ has
continuation set $\{z<d(s)\}$, satisfies $v_z\le0$, and solves
\begin{equation}\label{eq:fixedinterface}
 \min\{v,\mathcal P v+g\}=0,\qquad
 \mathcal P=\partial_s-\partial_{zz}-B(s,z)\partial_z+\rho,
 \quad B(s,z)=\omega\{\beta(y_e(s)+\omega z)+y_e'(s)\}.
\end{equation}
Here $g=g_-$ on $z<0$ and $g=g_+$ on $z>0$, where
\begin{equation}\label{eq:twosourcebranches}
\begin{array}{c|c|c}
 &g_-(s,z)&g_+(s,z)\\ \hline
b_2=b_1&G_{10}(x(s,z))&G_{1,-1}(x(s,z))\\
a_1=a_2&G_{-1,0}(x(s,z))&G_{-1,1}(x(s,z))
\end{array}
\end{equation}
and $x(s,z)=\ell^{-1}(y_e(s)+\omega z)$.
Both branches and $B$ are smooth. In these coordinates,
\[
 v_z=\omega\sqrt{A(x(s,z))}\,u_x,
 \qquad v_s=u_s+y_e'(s)\sqrt{A(x(s,z))}\,u_x.
\]
Since $A$ is locally bounded above and away from zero and $y_e'$ is locally bounded, the estimate \eqref{eq:coneestimate} of time derivatives by space derivatives and the spatial bounds \eqref{eq:quadgrowth} transfer to $v$. In particular, $|v_s|\le C(-v_z)$ on the local patch. The translation in time fixes the entry interface, and hence the source can be differentiated in time on the noncontact region.
We first verify the sign of the source on the continuation side at a junction $s_0$.
By Lemmas~\ref{lem:cone} and~\ref{lem:nondegeneracy},
spatial smooth fit, and Theorem~\ref{thm:actualthresholds},
on the continuation side near $(s_0,0)$,
\[
 \begin{gathered}
 c_0(d(s)-z)\le -v_z(s,z)\le C(d(s)-z),\\
 |v_s(s,z)|\le C(d(s)-z),\qquad
 0\le v(s,z)\le C(d(s)-z)^2.
 \end{gathered}
\]
The equation in the continuation region therefore yields
$v_{zz}=g+O(d(s)-z)$ almost everywhere.
For almost every $s$ near $s_0$, we integrate from $-r$ to
$d(s)$ and use $v_z(s,d(s))=0$.
Letting $s\to s_0$ along such times and using the continuity
of $v_z$, we obtain, for sufficiently small $r>0$,
\[
 -v_z(s_0,-r)=\int_{-r}^0 g_-(s_0,z)\dd z+O(r^2).
\]
Since $-v_z(s_0,-r)\ge c_0r$, dividing by $r$ and
letting $r\downarrow0$ shows that $g_-(s_0,0)>0$.
The jump of the source is $G_{0,-1}>0$ at $b_2=b_1$ and
$G_{01}>0$ at $a_1=a_2$. Consequently,
\begin{equation}\label{eq:positivejumptraces}
 d(s_0)=0,\qquad
 g_+(s_0,0)>g_-(s_0,0)>0.
\end{equation}
After shrinking the patch, both branches are bounded below by a positive
constant. Their values at $z=0$ mean one-sided extensions, and changing the
source on that line does not affect the equation.

The following theorem is the second main result of this section. It describes the boundary near every junction.
\begin{theorem}
\label{thm:transmission}
Under the assumptions of
Theorem~\ref{thm:actualthresholds}, with four unrestricted fees, every finite interior junction has
a neighborhood with the following properties for every
$0<\gamma<1/2$.
\begin{enumerate}[label=(\roman*)]
\item The trace on the continuation side
\begin{equation}\label{eq:Ntrace}
 N(s)=\partial_z\partial_s v(s,d(s)^-)
\end{equation}
exists and belongs to $C^\gamma$. With
\begin{equation}\label{eq:weightedlocation}
 \Phi(s,z)=\int_0^z g(s,r)\dd r,\qquad H(s)=\Phi(s,d(s)),
\end{equation}
one has $H\in C^{1,\gamma}$ and, at every time,
\begin{equation}\label{eq:weightedvelocity}
 H'(s)=-N(s)+\int_0^{d(s)}\partial_s g(s,r)\dd r.
\end{equation}
The integral uses the corresponding smooth branch on each side of zero.
\item If $d(s_0)=0$ and $N(s_0)=0$, then $d$ is differentiable at
$s_0$, $d'(s_0)=0$, and
\begin{equation}\label{eq:tangencyrate}
 |d(s_0+h)|\le C_\gamma |h|^{1+\gamma}.
\end{equation}
Thus the original entry and exit boundaries have the same velocity
at this time.
\item If $d(s_0)=0$ and $N(s_0)\ne0$, this junction is isolated
among the zeros of $d$, and $d$ changes sign there. The derivatives
from the two phases exist, with
\begin{equation}\label{eq:refraction}
 g_-(s_0,0)d'_{\{d<0\}}(s_0)
 =g_+(s_0,0)d'_{\{d>0\}}(s_0)=-N(s_0).
\end{equation}
Each phase has the expansion
$d(s_0+h)=-N(s_0)h/g_\pm(s_0,0)+O(|h|^{1+\gamma})$.
The subscripts identify the phase, not necessarily the left and right
time directions. Since the two source traces differ, such a junction
is a genuine corner of the exit boundary.
\item Every exit boundary has both one-sided derivatives at every
finite active interior time. Its points of nondifferentiability form an
at most countable set of isolated transverse junctions. If $N=0$ on
the entire junction set of a patch, then $d\in C^{1,\gamma}$ on
that patch.
\end{enumerate}
\end{theorem}
\begin{proof}
\emph{Step 1.} We construct a continuous normal trace for the time derivative.
The estimate of the time derivative already proved, the spatial $C^{1,1}$ bound, and smooth
fit give, almost everywhere in the continuation region,
\begin{equation}\label{eq:qdistance}
 |\psi|:=|v_s|\le C(-v_z)\le C(d(s)-z).
\end{equation}
Differentiating \eqref{eq:fixedinterface} on the open positive set,
we obtain, in distributions,
\begin{equation}\label{eq:qtransmissionPDE}
 (\partial_s-\partial_{zz}-B\partial_z+\rho)\psi
       = B_s v_z-g_s.
\end{equation}
The right-hand side is bounded. Since the interface is fixed at
$z=0$, differentiation in $s$ creates no measure on the interface. More explicitly, fix cylinders $K\Subset K'\Subset\{v>0\}$ and put
$\psi_h=(v(s+h,z)-v(s,z))/h$. For sufficiently small $h$, subtracting the two equations in the noncontact region, we obtain
\[
 \mathcal P\psi_h
 =\frac{B(s+h,z)-B(s,z)}{h}v_z(s+h,z)
 -\frac{g(s+h,z)-g(s,z)}h.
\]
The right-hand side is bounded uniformly in $h$ on $K'$ because the source interface is fixed and its branches are smooth in $s$. The quotients themselves are uniformly bounded by the local time Lipschitz estimate. The interior parabolic $W^{1,2}_q$ estimate \cite[Theorem~7.22]{Lieberman}, for any finite $q>1$, gives $\sup_h\|\psi_h\|_{W^{1,2}_q(K)}<\infty$. Weak compactness and $\psi_h\to v_s$ almost everywhere give \eqref{eq:qtransmissionPDE} in the strong sense on $K$. Taking $q>3$ and using parabolic Sobolev embedding, we identify a continuous representative of $\psi$, and \eqref{eq:qdistance} extends it continuously by zero to the free boundary.

The graph $d$ is Lipschitz in ordinary time. Hence its domain is
$C_p^{1+\alpha}$ for every $0<\alpha<1$ in the sense of parabolic graphs,
since a Lipschitz function of time is
$C^{(1+\alpha)/2}$ in time. We apply the boundary estimate of
\citet[Corollary 5.3]{Kuk} to \eqref{eq:qtransmissionPDE},
absorbing $\rho \psi$ into the bounded right-hand side. For the exponent
$1+\alpha<2$, that estimate permits a right-hand side bounded by
a constant times $\delta^{\alpha-1}$, where $\delta$ is the distance to the boundary,
and a bounded right-hand side satisfies this locally.
The leading coefficient is the constant one, the drift is smooth,
and $\psi$ has zero boundary data. Thus
\[
 \psi\in C_p^{1+\alpha}(\overline{\{v>0\}})
\]
on smaller patches. The estimate applies to the strong solution by local approximation, or equivalently to its representative as a parabolic solution with bounded forcing. In particular, $\psi_z$ has a
$C_p^\alpha$ extension from the continuation side. Composing with the
Lipschitz graph, we obtain
\[
 |N(s)-N(s')|\le C\bigl(|d(s)-d(s')|+|s-s'|^{1/2}\bigr)^\alpha
 \le C'|s-s'|^{\alpha/2}.
\]
Taking $\alpha=2\gamma$ proves the asserted regularity of the trace.

\emph{Step 2.} We compute the velocity away from the fixed interface.
Let $\mathcal K=\{s:d(s)=0\}$. On each component of its complement, the exit boundary is smooth by Theorem~\ref{thm:actualthresholds}. Applying the velocity identity \eqref{eq:smooth-velocity} in the coordinates \eqref{eq:junctioncoordinates}, we obtain
\begin{equation}\label{eq:phasevelocity}
 v_{zz}(s,d(s)^-)=g_\pm(s,d(s)),\qquad
 d'(s)=-\frac{N(s)}{g_\pm(s,d(s))}.
\end{equation}

\emph{Step 3.} We study the set of junctions.
Suppose that $s_0\in \mathcal K$ and $N(s_0)\ne0$. On a smaller interval, $N$
has a fixed nonzero sign and the two source branches remain positive.
Then \eqref{eq:phasevelocity} gives a derivative of
fixed strict sign off $\mathcal K$. A Lipschitz function has derivative zero
almost everywhere on any one of its level sets, and hence $d'=0$ almost
everywhere on $\mathcal K$. Absolute continuity makes $d$ monotone on this
interval. Hence its zero set is a point or an interval.

An open interval of zeros is impossible here. On such an interval,
the continuation region is the fixed half-space $z<0$, the equation there has
the smooth source $g_-$, and $v=v_z=0$ on $z=0$. Local boundary
regularity in that fixed half-space allows differentiation of the
second identity in time, which yields $N=0$. This contradicts the chosen
sign of $N$. We can conclude that $s_0$ is an isolated zero, and the fixed sign of
$d'$ on both neighboring phases implies a sign change of $d$.
Letting $s$ approach $s_0$ in \eqref{eq:phasevelocity} proves
\eqref{eq:refraction}. This also proves that $N=0$ at every
nonisolated point of $\mathcal K$. The isolated points of a subset of the
real line are countable, and hence $N=0$ almost everywhere on $\mathcal K$.

\emph{Step 4.} We study the weighted location.
The function $\Phi$ is locally Lipschitz in $(s,z)$ and strictly
increasing in $z$, with its spatial slopes bounded above and below
by positive constants. Therefore $H$ is absolutely continuous.
On the complement of $\mathcal K$, the chain rule and
\eqref{eq:phasevelocity} give \eqref{eq:weightedvelocity}.
On $\mathcal K$, $H=0$, and hence $H'=0$ almost everywhere there. The right-hand
side also vanishes almost everywhere there by Step 3. Therefore
\eqref{eq:weightedvelocity} holds almost everywhere on the whole
interval. Its right-hand side is $C^\gamma$, because $N$ has that
regularity and the integral is Lipschitz in $s$, since $d$ is
Lipschitz and each source branch is smooth. Integrating this
continuous representative proves $H\in C^{1,\gamma}$ and the
identity at every time.

At a zero with $N(s_0)=0$, one has $H(s_0)=H'(s_0)=0$.
Taylor's estimate and the lower bound on the spatial slopes of
$\Phi$ give \eqref{eq:tangencyrate}. At a zero with nonzero $N$,
the same argument gives
$H(s_0+h)=-N(s_0)h+O(|h|^{1+\gamma})$, and inverting the appropriate
smooth branch of $\Phi$ gives the two expansions in (iii).

All other points are smooth by the preceding theorem. This proves
the one-sided differentiability and the countability. Finally,
if $N=0$ on $\mathcal K$, define $d'=0$ there and use
\eqref{eq:phasevelocity} elsewhere. This is a continuous derivative.
For points in the same phase, its $C^\gamma$ bound follows from
that formula. If a zero lies between two points, subtract the value
zero there and use the $C^\gamma$ bound for $N$ and the uniform
positive lower bound for $g_\pm$. The same bound follows across
phases. We can conclude that $d\in C^{1,\gamma}$ on the patch.
\end{proof}

\begin{remark}
\label{rem:transmissionmeaning}
Let $e(s)$ and $b(s)$ denote the entry and exit boundaries at one
junction, with $x_0=e(s_0)=b(s_0)$. Then
\[
 d'_{\rm phase}(s_0)
  =\omega\ell'(x_0)\{b'_{\rm phase}(s_0)-e'(s_0)\}.
\]
Thus \eqref{eq:refraction} is a transmission law for the exit
velocity relative to the entry velocity. At a junction with nonzero trace,
the two relative velocities have the same sign, and their magnitudes
have ratio $g_+(s_0,0)/g_-(s_0,0)>1$. The larger magnitude occurs in
the phase $d<0$. At a junction with zero trace, the velocities agree.

Theorem~\ref{thm:transmission} applies to every finite interior junction.
Section~\ref{sec:occurrence} proves the occurrence of transverse junctions in an explicit
fee family. The range $\gamma<1/2$ comes from the boundary estimate with bounded
forcing. The endpoint and the optimal higher regularity at
junctions with zero trace remain open here.
\end{remark}

Theorem~\ref{thm:transmission} and Remark~\ref{rem:transmissionmeaning} can be read in terms of trading. On the side where the long exit boundary lies below the short entry boundary, the agent who closes a long position stays flat, and the relevant gain is that of the closing trade. On the other side, closing the long position triggers the opening of a short position, and the relevant gain is that of the completed reversal, which is larger. The transmission law states that the exit boundary moves faster relative to the entry boundary on the first side, in proportion to the ratio of these two gains. The case of the short exit boundary is symmetric.

\subsection{Ordered binary layers under a common fee}\label{app:layers}\label{sec:commonhorizon}
In this subsection, we assume $p_+=q_+=p_-=q_-=\eps>0$. A sorting argument gives comparisons across layers and monotonicity in the horizon. In Section~\ref{sec:balancedfees}, Theorem~\ref{thm:balanced} applies the same argument, after an exact potential transformation, to a larger subclass with balanced asymmetric fees.

We use the remaining horizon $\tau$ and $U_i=V_i-ix$. The running reward of $U_i$ is
\[
 r_i(x)=iF(x)-\lambda|i|,
\]
the cost is $\eps$ per adjacent change, and the terminal reward is $-\eps|i|$. Write
\[
 i=-1+z_1+z_2,\qquad (z_1,z_2)\in\{(0,0),(1,0),(1,1)\}.
\]
Set
\[
 d_1(x)=F(x)+\lambda,\quad d_2(x)=F(x)-\lambda,
 \qquad h_1=\eps,\quad h_2=-\eps.
\]
For ordered binary layers, the identities
\begin{align*}
 r_i(x)&=-F(x)-\lambda+z_1d_1(x)+z_2d_2(x),\\
 -\eps|i|&=-\eps+h_1z_1+h_2z_2
\end{align*}
hold. Each change of a layer costs $\eps$.

Let $W^k_z(\tau,x)$ be the switching value with two modes for the binary state $z$, running reward $zd_k(x)$, fee $\eps$ in either direction, and terminal reward $h_kz$. Let
\[
 B_-(\tau,x)=\E_x\left[\int_0^\tau e^{-\rho s}(-F(X_s)-\lambda)\dd s
                         -\eps e^{-\rho\tau}\right].
\]
\begin{proposition}\label{prop:layers}
The exact identities are
\begin{align}
 U_{-1}&=B_-+W^1_0+W^2_0,\nonumber\\
 U_0&=B_-+W^1_1+W^2_0,\label{eq:layers}\\
 U_1&=B_-+W^1_1+W^2_1.\nonumber
\end{align}
\end{proposition}
\begin{proof}
We temporarily allow the additional unordered binary state $(0,1)$. The optimization separates into two binary problems driven by the same uncontrolled state, and the independence of their noises is not required. Given any pair of adapted binary policies, we sort them pointwise into $(\max(z_1,z_2),\min(z_1,z_2))$. Sorting changes the running reward by $2\lambda\ge0$ whenever the pair is unordered and changes the terminal reward by $2\eps>0$ on an unordered terminal pair. The total number of binary changes does not increase, since the map sorting two coordinates is nonexpansive for the $\ell^1$ distance. The initial pair is already ordered. Hence the unrestricted product value is attained as a supremum over ordered policies, which correspond exactly to admissible policies with three positions and instantaneous reversals in two steps. This proves \eqref{eq:layers}.
\end{proof}

Put $D_k=W^k_1-W^k_0$. The two binary obstacle inequalities give $-\eps\le D_k\le\eps$. Write $\mathcal A=\partial_\tau-\Lop+\rho$. Then
\begin{equation}\label{eq:double}
 \max\{\min\{\mathcal A D_k-d_k,\ D_k+\eps\},\ D_k-\eps\}=0,
 \quad D_1(0,x)=\eps,\quad D_2(0,x)=-\eps.
\end{equation}
To see this, note that both modes continue in the interior and their equations subtract. At the upper obstacle, the inactive mode switches up while the active mode continues, which implies that $\mathcal A D_k-d_k\le0$. At the lower obstacle, the reverse inequality holds. The positive round trip cost excludes simultaneous opposite contacts. The weak and viscosity formulations agree by the local regularity of the values already proved for a binary system.

Scalar comparison implies that $D_1\ge D_2$, since both the initial value and the source are larger for the first problem. To see spatial monotonicity without imposing a sign on $\sigma'$, we use a time grid for either binary problem. Subtracting its two Bellman recursions, we obtain
\begin{equation}\label{eq:clipping}
 D^m_k=\operatorname{clip}_{[-\eps,\eps]}
 \left(\int_0^\Delta e^{-\rho s}P_s d_k\dd s+
                         e^{-\rho\Delta}P_\Delta D^{m+1}_k\right).
\end{equation}
The one dimensional diffusion semigroup preserves nonincreasing functions, by the order of two solutions driven by the same path. The source $d_k$ is strictly decreasing, the terminal data are constant, and clipping preserves this order. Passing to the limit in continuous time proves that each $D_k$ is nonincreasing in $x$, which recovers the common fee case of Theorem~\ref{thm:thresholds}. The comparison $D_1\ge D_2$ also implies that $a_2\le a_1$ and $b_2\le b_1$.

For the monotonicity in time, let $S_s^k$ denote the solution operator of the autonomous double obstacle problem, which preserves order. Since $D_1(h,\cdot)\le\eps$,
\[
 D_1(\tau+h,\cdot)=S_\tau^1D_1(h,\cdot)
 \le S_\tau^1(\eps)=D_1(\tau,\cdot).
\]
Similarly, $D_2(\tau+h,\cdot)\ge D_2(\tau,\cdot)$. Thus, as the remaining horizon increases, $a_1,b_1$ are nonincreasing and $a_2,b_2$ are nondecreasing. These conclusions use the autonomous scalar double obstacle problems. The same problems, with the transformed source and penalty, apply under the balance conditions of Theorem~\ref{thm:balanced}.

Finally, we give a sharper interval on which long entry is absent in the common fee case. Put $M=\mu L-\lambda$. If $M\le\rho\eps$, long entry is absent at every horizon. If $M>\rho\eps$, define
\[
 \tau_*=\frac1\rho\log\left(\frac{M+\rho\eps}{M-\rho\eps}\right).
\]
The source of the second scalar problem is at most $M$. Comparing with the spatially constant solution of the double obstacle problem, we obtain
\[
 D_2(\tau,x)\le-\eps e^{-\rho\tau}+M a_\rho(\tau)<\eps,
 \qquad 0<\tau<\tau_*.
\]
Thus long entry is absent throughout that interval for every $x>0$.

\subsection{Balanced fees and separated boundaries}
\label{sec:balancedfees}
We now show that a balance condition on the four fees excludes junctions. Under this condition, a potential transformation reduces the problem to one with a common fee. The transformed marginal values are ordered, and an argument of strict separation excludes junctions. The following theorem is the third main result of this section.

\begin{theorem}
\label{thm:balanced}
In addition to Assumption~\ref{ass:sigma}, suppose that
\begin{equation}\label{eq:balancedfees}
 \kappa_+=\kappa_-=:\kappa>0,\qquad
 \lambda_*:=\lambda+\frac\rho2(\kappa-q_+-q_-)\ge0.
\end{equation}
The four fees can still be distinct. Wherever the compared
thresholds are finite, positive, and active at an interior time,
\begin{equation}\label{eq:strictcrossorder}
 a_2<a_1,\qquad b_2<b_1.
\end{equation}
In particular, no finite interior junction occurs.
All four active interior thresholds are $C^\infty$. As the remaining
horizon increases, $a_1,b_1$ are nonincreasing and $a_2,b_2$ are
nondecreasing.
\end{theorem}
\begin{proof}
\emph{Step 1.} We transform the costs exactly by potentials.
Put $\varepsilon=\kappa/2$, $\theta_0=0$, and
\[
 \theta_1=\varepsilon-p_+=\frac{q_+-p_+}{2},\qquad
 \theta_{-1}=\varepsilon-p_-=\frac{q_--p_-}{2}.
\]
For $\widetilde U_i=U_i+\theta_i$, the switching costs are
$\widetilde C_{ij}=C_{ij}+\theta_j-\theta_i$.
Each primitive edge now costs $\varepsilon$, and a reversal costs
$2\varepsilon$. The terminal reward is $-\varepsilon|i|$.
The running reward transforms to
\begin{equation}\label{eq:balancedsource}
 \widetilde r_i=r_i+\rho\theta_i
       =iF_*(x)-\lambda_*|i|,
 \qquad F_*(x)=F(x)+\frac\rho2(q_+-q_-).
\end{equation}
These identities follow directly from the obstacle inequalities and
the equation $(\partial_s-\Lop+\rho)\widetilde U_i
=r_i+\rho\theta_i$ in the continuation region. Equivalently, discounted
constant increments of the potential telescope along every admissible
policy. Only the rewards and costs are transformed, and the state diffusion
and its level of mean reversion $L$ remain the same.

The sorting proof of Proposition~\ref{prop:layers} uses only a common
adjacent fee, ordered terminal rewards of the layers, and a nonnegative
holding penalty. It therefore applies verbatim with $F_*$ and
$\lambda_*$. The transformed marginals
\[
 E_1=\widetilde U_0-\widetilde U_{-1},\qquad
 E_2=\widetilde U_1-\widetilde U_0
\]
solve \eqref{eq:double} with sources $F_*+\lambda_*$ and
$F_*-\lambda_*$, common obstacles $\pm\varepsilon$, and initial
values $\varepsilon$ and $-\varepsilon$. The transformation preserves
each contact set. Scalar comparison implies that $E_1\ge E_2$, and hence
$a_2\le a_1$ and $b_2\le b_1$. The comparison of autonomous semigroups
in Section~\ref{app:layers} gives $\partial_s E_1\le0$ and
$\partial_s E_2\ge0$, together with the stated monotonicity in the horizon.

\emph{Step 2.} We prove strict separation.
Suppose that equality holds in $a_2\le a_1$ or in $b_2\le b_1$ at
an active finite interior time $s$. Set $W=E_1-E_2\ge0$.
Immediately to the right of a junction at the upper obstacle, or to the
left of a junction at the lower obstacle, both marginals lie strictly
between their obstacles. At this time, the common continuation
interval is $(a_1(s),b_2(s))$, and it is nonempty by the separation of
the obstacles within each marginal at either proposed junction.
On its continuation neighborhood in space and time,
\[
 (\partial_s-\Lop+\rho)W=2\lambda_*,\qquad W_s\le0.
\]
Thus, at fixed $s$,
\begin{equation}\label{eq:ellipticseparation}
 -A W_{xx}-bW_x+\rho W=2\lambda_*-W_s\ge2\lambda_*.
\end{equation}
All these derivatives are classical in the common continuation
region. If $\lambda_*>0$, the strong minimum principle immediately
implies that $W>0$ in this interval.

For completeness, consider $\lambda_*=0$. Write
$F_*(x)=A_*-cx$, where $A_*=\mu L+\rho(q_+-q_-)/2$, and set
\[
 r_L=\frac{A_*-\rho\varepsilon}{c},\qquad
 r_U=\frac{A_*+\rho\varepsilon}{c}
     =\frac{\mu L+\rho(q_++p_-)/2}{c}>0.
\]
The localization of the scalar problems by strict gains implies that $a_1<r_L$ whenever the
upper contact is present, and $b_2>r_U$ whenever the lower contact
is present. An absent contact is interpreted by its extended
endpoint. Choose a fixed nonempty interval
$I\Subset(\max\{0,r_L\},r_U)$. It lies in both continuation
sets at every positive horizon. On this cylinder, $W$ solves the
homogeneous parabolic equation, has initial value $2\varepsilon$,
and has nonnegative lateral data. It follows from the killed Feynman--Kac formula that, for
$x\in I$,
\[
 W(s,x)\ge 2\varepsilon\,
       \E_x[e^{-\rho s}\1_{\{\tau_I>s\}}]>0.
\]
Since the diffusion is uniformly elliptic on $I$, the survival
probability is positive. The elliptic strong minimum principle
applied to \eqref{eq:ellipticseparation} then implies that $W>0$ throughout
the common continuation interval at the time in question.

At either proposed junction, the two marginals equal the same
obstacle. Thus $W=0$, and spatial smooth fit implies that $W_x=0$ there.
This contradicts the one dimensional elliptic Hopf lemma
for \eqref{eq:ellipticseparation}. The contradiction can be seen
without any assumption on regularity at the time boundary. At a right endpoint
$\bar x$, on a short interval to its left, we use the barrier
$\varphi(x)=e^{k(\bar x-x)}-1$. For $k$ sufficiently large,
$-A\varphi''-b(x)\varphi'+\rho\varphi\le0$.
A small positive multiple of $\varphi$ lies below $W$ at both ends, and hence below
$W$ throughout the interval. It has a strictly negative left
derivative at $\bar x$, which contradicts $W_x(\bar x)=0$. The reflected barrier
treats a left endpoint. This proves both strict inequalities.

With these two kinds of junction excluded,
Theorem~\ref{thm:actualthresholds} makes every finite active
interior threshold smooth. The assertions on the horizon were already
obtained in Step 1.
\end{proof}

\begin{remark}
For example, $(p_+,q_+,p_-,q_-)=(0.06,0.04,0.07,0.03)$ has
four distinct fees and satisfies \eqref{eq:balancedfees} for every
$\lambda\ge0$ and $\rho>0$. The common fee case is also included,
with $\lambda_*=\lambda$. The balance conditions are sufficient for the strict comparisons
$a_2<a_1$ and $b_2<b_1$. The relative order of the two exit boundaries
$a_1$ and $b_2$ can still depend on the parameters.
\end{remark}

\begin{remark}\label{rem:asymtime}
Under the assumptions of Theorem~\ref{thm:balanced}, the potential
transformation yields $E_1\ge E_2$, strict separation of the boundaries, and
monotonicity in the horizon. For common fees, this reduces to $D_1\ge D_2$.
With unequal fees, the transformed comparison need not hold for the
original marginals $D_1,D_2$. The numerical experiments in
Section~\ref{sec:numerics} illustrate reversed orders across marginals
and nonmonotone dependence on the horizon outside the balanced subclass.
\end{remark}

In terms of trading, the balance condition requires that a long round trip and a short round trip cost the same in total, while the split between entry and exit may differ across the two sides. Under this condition, a closing trade is never followed at once by the opposite entry, and the four boundaries stay apart.

\subsection{Existence of transverse junctions}
\label{sec:occurrence}
In this subsection, we construct a family in which short entry and long exit meet
transversely. Long entry and short exit are inactive, and hence the short entry
boundary does not depend on the long closing fee. This reduction retains
the rule of terminal liquidation and permits a positive level of mean reversion and nonzero proportional volatility.

Throughout this subsection, let $\sigma(x)=\nu x$, $\nu>0$, $\lambda=0$,
and vary only $q_+=q>0$. Keep $p_+,p_-,q_-,\mu,\rho$ fixed and positive.
Let $c=\mu+\rho$ as before, and define
\begin{equation}\label{eq:occurrenceconditions}
 \frac{\nu^2}{2}m(m-1)-\mu m-\rho=0,\qquad m>1,
 \qquad k=\frac{m-1}{m},\qquad
 0\le\mu L<\rho\min\{p_+,q_-,kp_-\}.
\end{equation}
The positive root is larger than one, since the quadratic is negative
at one and tends to infinity. Write $s=T-t$ and
\begin{equation}\label{eq:explicitshortdata}
 \alpha(s)=1-e^{-cs},\quad \delta(s)=1-e^{-\rho s},\quad
 \chi(s)=p_-+q_-e^{-\rho s}+L(e^{-\rho s}-e^{-cs}),\quad
 \kappa=p_-+q_-.
\end{equation}
These three scalar functions are used only in this subsection.
The first step reduces the problem to two active boundaries and bounds them explicitly.

\begin{proposition}
\label{prop:occurrencebounds}
Under \eqref{eq:occurrenceconditions}, long entry and short exit never
occur. The short and flat values do not depend on $q$, and
\begin{equation}\label{eq:shortexplicit}
 Q_{-1}(s,x)=\alpha(s) x-L(e^{-\rho s}-e^{-cs})+q_-\delta(s).
\end{equation}
Let $e(s)=b_1(s)$ be the short entry boundary, and let $b(s;q)=b_2(s;q)$
be the long exit boundary. For $0<s\le S<T$, set
\begin{equation}\label{eq:explicitKbound}
 K_S=\frac{\kappa}{c}\{2+(2c+\nu^2)S\}.
\end{equation}
Both boundaries are positive and finite, $e$ is smooth, and
\begin{equation}\label{eq:occurrenceboundarybounds}
 \frac{\chi(s)}{\alpha(s)}\le e(s)\le\frac{K_S}{s},\qquad
 b(s;q)\le\frac1k\left(q+\frac{\mu L}{\rho}\right).
\end{equation}
In particular, $e(s)>p_-$ and $e(s)\to\infty$ as $s\downarrow0$.
\end{proposition}
\begin{proof}
The gain of long entry satisfies
$G_{01}(x)=\mu L-cx-\rho p_+<0$. Thus Proposition~\ref{prop:strict}
excludes long entry. A short closing trade with a continuing flat
destination has gain $\mu L-cx-\rho q_-<0$, and a completed
route from short to long has gain $2\mu L-2cx-\rho(q_-+p_+)<0$.
The same proposition excludes both routes, and hence short holdings are
liquidated only at maturity. Integrating their affine running reward,
we obtain \eqref{eq:shortexplicit}. Thus the flat agent can only
wait or enter short, which proves the independence of $q$.

Put $w=Q_0-Q_{-1}+\kappa$. It solves the scalar obstacle problem
\[
 \min\{w,\widehat\Pcal w+cx-\mu L-\rho p_-\}=0,
 \qquad w(0,x)=\kappa,
 \quad\widehat\Pcal=\partial_s-\Lop+\rho.
\]
The constant $\kappa$ is a supersolution, since
$\rho\kappa+cx-\mu L-\rho p_-=cx-\mu L+\rho q_->0$.
It follows that $0\le w\le\kappa$. At entry, $Q_0=Q_{-1}-\kappa\ge0$, which gives
$e(s)\ge \chi(s)/\alpha(s)>p_-$.

For the upper bound, we use the explicit supersolution
\[
 \overline w(s,x)=\kappa(1-xs/K_S)_+^2,
 \qquad \overline w(0,x)=\kappa.
\]
In its positive set, write $r=xs/K_S\in(0,1)$. Direct differentiation,
after discarding the nonnegative term from the drift $\mu L$, gives
\begin{align*}
 \widehat\Pcal\overline w+cx-\mu L-\rho p_-
 &\ge\rho q_--\mu L
  +r\left\{\frac{cK_S-2\kappa}{s}
                  -\kappa(2c+\nu^2)\right\}\ge0.
\end{align*}
On $x\ge K_S/s$, the source is positive. The first spatial derivative
of $\overline w$ vanishes at its cutoff, and hence no measure
of the wrong sign appears on the interface. Obstacle comparison implies that
$w\le\overline w$, and hence $e(s)\le K_S/s$. Theorem~\ref{thm:actualthresholds}
now makes $e$ smooth at every positive interior time.

The primitive long exit gap $u(s,x;q)=Q_1(s,x;q)-Q_0(s,x)$ solves
\begin{equation}\label{eq:onewaysource}
 \min\{u,\widehat\Pcal u+g(s,x;q)\}=0,\qquad u(0,x;q)=0,
\end{equation}
where
\[
 g(s,x;q)=cx-\mu L-\rho q
       +(cx-\mu L-\rho p_-)\1_{\{x>e(s)\}}.
\]
The added term is nonnegative on its support by the strict gain of
entry. Let $a=q+\mu L/\rho$ and $R=a/k$, and define
\[
 J_a(x)=
 \begin{cases}
 a-x+(R/m)(x/R)^m,&0<x<R,\\
 0,&x\ge R.
 \end{cases}
\]
This function is nonnegative, nonincreasing, and $C^1$ at $R$.
For the operator with $L=0$, it satisfies
$(-\Lop_0+\rho)J_a=\rho a-cx$ on $(0,R)$.
The drift from the positive level $L$ adds $-\mu L J_a'\ge0$, and hence $J_a$ is a
stationary supersolution of \eqref{eq:onewaysource}, also on $x\ge R$.
Comparison implies that $u\le J_a$, and hence $b(s;q)\le R$.
For sufficiently small positive $x$, the instantaneous running reward
$-g=\mu L+\rho q-cx$ is strictly positive and entry is inactive.
Thus waiting for a short stopped interval gives $u(s,x;q)>0$.
This proves the positivity of $b$. The comparisons can be localized, and
the localization can be removed by the moment bounds and the boundedness of the
supersolutions. No condition at the inaccessible endpoint of the state space is used.
\end{proof}

We next differentiate the exit problem with respect to its
closing fee. The positive normal derivative of this sensitivity
determines a unique junction fee at each time.

\begin{lemma}
\label{lem:feeparameter}
For the family \eqref{eq:occurrenceconditions}, $b(s;q)$ is locally
Lipschitz jointly in $(s,q)$ for $s,q>0$. There is a unique function
$j\in C^1((0,T))$ such that
\begin{equation}\label{eq:junctionfeecurve}
 b(s;j(s))=e(s).
\end{equation}
Moreover,
\begin{equation}\label{eq:jfeeasymptotic}
 j(s)\ge k\frac{\chi(s)}{\alpha(s)}-\frac{\mu L}{\rho}
 \longrightarrow\infty\quad(s\downarrow0).
\end{equation}
At a junction, in the straightened coordinates of
\eqref{eq:junctioncoordinates}, put $v=u$, $Z=\partial_q v$, and
$N=\partial_z\partial_s v(s,d(s;q)^-;q)$. Then
\begin{equation}\label{eq:jderivative}
 M(s,q):=-Z_z(s,d(s;q)^-;q)>0,\qquad
 j'(s)=\frac{N(s,j(s))}{M(s,j(s))}.
\end{equation}
Thus a junction for a fixed fee $q=j(s)$ is transverse exactly when
$j'(s)\ne0$.
\end{lemma}
\begin{proof}
\emph{Step 1.} We prove an estimate for the derivative with respect to the fee.
The entry boundary does not depend on $q$, and the source in \eqref{eq:onewaysource} is of the form $g_0(s,x)-\rho q$. The stopping representation of that equation has zero stopping and initial rewards and running reward $\rho q-g_0$. Consequently,
\begin{equation}\label{eq:feeglobalLip}
 0\le u(s,x;q+h)-u(s,x;q)\le h(1-e^{-\rho s}),\qquad h>0.
\end{equation}
The spatial $C^{1,1}$ bounds from Theorem~\ref{thm:value} are uniform on compact fee intervals. Combining these bounds with \eqref{eq:feeglobalLip} and spatial difference quotients, we obtain the joint continuity of $u_x$ in $(s,x,q)$.
Fix a finite interior exit point at a fee $q_0>0$. We use the reflected Lamperti coordinate $\xi=-\ell(x)$ and write $U(s,\xi;q)=u(s,\ell^{-1}(-\xi);q)$. Then $U_\xi\ge0$, and the transformed source has derivative at most $-c_*$ on either branch for some local $c_*>0$, with a downward jump at the reflected entry boundary. We denote the corresponding operator with constant diffusion by $\widehat\Pcal^{\rm r}$. The two branches may be taken identical when the exit point is away from the entry interface. Lemma~\ref{lem:contact-persistence} gives a fixed spatial contact line for $q_0$. As in the proof of Lemma~\ref{lem:cone}, the mean value theorem and the continuity of $U_\xi$ give a right lateral segment on which $U_\xi$ is bounded below by a positive constant.
We first make the fixed contact line uniform for nearby fees. Choose a compact rectangle $[s_a,s_b]\times[l-r_0,l+r_0]$ strictly inside the contact side for $q_0$, with $s_a<s_1<s_0<s_b$, on which the source on the contact side is smooth and strictly positive. Such a rectangle exists by Lemma~\ref{lem:contact-persistence}, spatial monotonicity, and the strict positivity of the source on the contact side at the base point. In a sufficiently small fee interval, the source remains bounded below by a positive constant on this rectangle. The nonnegative barrier
\[
 \varphi(s,\xi)=\kappa_0(\xi-l)^2+\kappa_1(s_1-s)_+
\]
satisfies $\widehat\Pcal^{\rm r}\varphi+g_0(s,\ell^{-1}(-\xi))-\rho q\ge0$ for sufficiently small positive $\kappa_0,\kappa_1$. Its lateral values are at least $\kappa_0 r_0^2$, and its initial value is at least $\kappa_1(s_1-s_a)$. Since $U(s,\xi;q_0)=0$ throughout this rectangle, \eqref{eq:feeglobalLip} implies that $U(s,\xi;q)\le\varphi(s,\xi)$ on the parabolic boundary for all $q$ sufficiently close to $q_0$. Comparison implies that $U(s,l;q)=0$ for $s_1\le s\le s_b$. Spatial monotonicity gives contact to the left of this line. The lower bound on the derivative on the right lateral side persists uniformly by the joint continuity of $U_\xi$.
Choose a smaller cylinder $(s_-,s_+)\times(l,r_1)$ with these uniform lateral properties and with $s_-<s_0<s_+$. The bound \eqref{eq:shift-error-bound} on the coefficient error holds uniformly for the nearby fees, since $U_\xi$ is uniformly small near the base free boundary point by joint continuity and the drift does not depend on the fee. The estimate of Lemma~\ref{lem:cone} then has uniform constants, since the moving entry interface and the spatial slopes of the source do not depend on $q$, and Lemma~\ref{lem:bounds} gives a uniform time Lipschitz bound on compact fee intervals. Thus the proof of Lemma~\ref{lem:nondegeneracy} also has uniform constants on a smaller patch.
For $q,q+h$ in this fee interval, set
\[
 Z_h=\frac{U(s,\xi;q+h)-U(s,\xi;q)}h,
 \qquad R_h=\frac{U(s,\xi;q+h)-U(s,\xi_h;q+h)}h,
\]
where $\xi_h=\xi-k_0h$, with $k_0>0$ fixed as the constant $k$ of Lemma~\ref{lem:cone}. By \eqref{eq:feeglobalLip}, $0\le Z_h\le1$. On $\{U(q+h)>0\}$, the equation in the noncontact region at $q+h$ and the supersolution inequality at $q$ yield
\[
 \widehat\Pcal^{\rm r}Z_h\le\rho.
\]
When both spatial arguments of $U(q+h)$ lie in its noncontact region, the bound on the slope of the source and \eqref{eq:shift-error-bound} give $\widehat\Pcal^{\rm r}R_h\ge c_*k_0/2$. We put $W_h=C_0R_h-(s-s_-)Z_h$. On $\{W_h<0\}$, the value $U(s,\xi;q+h)$ is positive. If $U(s,\xi_h;q+h)=0$, then
\[
 W_h=\frac{(C_0-(s-s_-))U(s,\xi;q+h)+(s-s_-)U(s,\xi;q)}h\ge0
\]
for $C_0\ge s_+-s_-$, which is a contradiction. Hence the equation for the spatial quotient is valid on the negative set, where
\[
 \widehat\Pcal^{\rm r}W_h
 \ge C_0c_*k_0/2-(s_+-s_-)\rho-1.
\]
At the initial side, $W_h\ge0$, and at the left contact line, $W_h=0$. At the right lateral side, $R_h\ge m_0k_0$ for some uniform $m_0>0$. Choosing $C_0$ sufficiently large, we obtain $W_h\ge0$ on the parabolic boundary and $\widehat\Pcal^{\rm r}W_h\ge0$ on its negative set. Comparison yields $W_h\ge0$ in the cylinder. On a smaller time interval, $s-s_-$ is bounded away from zero, and the spatial $C^{1,1}$ estimate implies that
\[
 0\le Z_h\le C U_\xi(s,\xi;q+h)+Ch.
\]
The error $Ch$ follows from $R_h=k_0U_\xi(s,\xi;q+h)+O(h)$, uniformly on the local patch. Passing to the limit at almost every fee and using the joint continuity of $U_\xi$, we obtain $0\le\partial_q U\le C U_\xi$. Since $U$ is Lipschitz in $q$ by \eqref{eq:feeglobalLip}, integration in $q$ and the directional inequality, justified by mollification as in Lemma~\ref{lem:cone}, give local Lipschitz dependence of its threshold on the fee. Monotonicity in the fee follows directly from \eqref{eq:feeglobalLip}. In particular, the exit graph is jointly locally Lipschitz in time and fee.
We return to the straightened coordinates of \eqref{eq:junctioncoordinates}, which do not depend on $q$, and write $p=-v_z\ge0$. The resulting estimate in the parameter is $0\le\partial_qv\le Cp$ almost everywhere, with constants uniform on local patches of parameters. In particular,
\begin{equation}\label{eq:feecone}
 0\le v(s,z;q+h)-v(s,z;q)\le C\int_q^{q+h}p(s,z;r)\dd r.
\end{equation}
All statements at the initial time and all global stopping representations below use the original state coordinate. The straightened coordinate is used for the local transmission estimates.

\emph{Step 2.} We identify the fee derivative at every parameter.
On the continuation set $\mathcal C_q=\{z<d(s;q)\}$, the forward
difference quotient $Z_h=(v(q+h)-v(q))/h$ satisfies
$\mathcal PZ_h=\rho$, since $\mathcal C_q\subset\mathcal C_{q+h}$.
It is bounded by one. It follows from \eqref{eq:feecone}, spatial smooth fit,
and the joint Lipschitz bound for $d$ that its limiting boundary trace
on $\partial\mathcal C_q$ is zero. Backward difference quotients
satisfy the same equation on every compact subset of $\mathcal C_q$
for small enough $h$, and obey $0\le Z_h^-\le Cp(s,z;q)$.
Their initial values are zero, and their bound near $s=0$ is at most
$1-e^{-\rho s}$.

Interior compactness therefore makes every subsequential limit a bounded solution of the same Dirichlet problem with zero boundary values. To identify the limit globally, we return to the original state coordinate. The forward and backward difference quotients obey the same interior equations with $\widehat\Pcal$ in place of $\mathcal P$. The local estimate in the parameter at each finite active boundary point gives the zero stopping trace, and \eqref{eq:feeglobalLip} gives the zero initial trace. The unique bounded solution in the original coordinate is
\begin{equation}\label{eq:Zrepresentation}
 \begin{aligned}
 \widehat\Pcal(\partial_q u)&=\rho\quad\text{in }\{u(\cdot,\cdot;q)>0\},\\
 \partial_q u(s,x;q)&=\rho\,\E_x\int_0^{\theta_q}e^{-\rho a}\dd a,
 \end{aligned}
\end{equation}
where $\theta_q$ is the first contact time along the diffusion with remaining horizon $s-a$, capped by $s$. The boundary values are zero. Uniqueness follows from the stopped Feynman--Kac formula, boundedness, nonexplosion, and the inaccessibility of zero. Therefore both difference quotients converge to $\partial_q u$. In the straightened coordinate, this derivative is $Z=\partial_q v$, which satisfies $\mathcal PZ=\rho$ with zero stopping trace.

Boundary estimates as in Theorem~\ref{thm:transmission} give
$Z\in C_p^{1+\alpha}$ up to the continuation boundary for every
$\alpha<1$. The positive source in \eqref{eq:Zrepresentation} and the deterministic parabolic barrier from Lemma~\ref{lem:nondegeneracy}, now applied to $Z$ with distance $d(s;q)-z$ and forcing $\rho$, give $Z(s,z;q)\ge c_0(d(s;q)-z)$ near that boundary. Its
derivative on the continuation side therefore satisfies $M=-Z_z>0$.

We also need the continuity of these normal traces in the parameter.
The bounds just used are uniform on compact patches in $(s,q)$. Interior
compactness, the zero traces, and uniqueness in
\eqref{eq:Zrepresentation} give the continuity of $Z$ as $q$ varies.
For $\psi=\partial_s v$, the equation is
$\mathcal P\psi=(\partial_s B)v_z-\partial_sg_0$, with bounded right-hand side,
zero boundary trace, and the same uniform $C_p^{1+\alpha}$ bound.
Any interior limit as $q_n\to q$ is identified as $\partial_s v(q)$
by differentiating the locally uniform convergence of $v$ in
distributions. The boundary estimates then identify the normal
traces as well. Explicitly, for $Y=Z$ or $Y=\psi$,
\[
 Y_z(s,d(s;q)^-;q)
   =-\frac{Y(s,d(s;q)-r;q)}{r}+O(r^\alpha),
\]
uniformly on smaller patches. We first pass to the limit in the parameter at
fixed $r>0$ and then let $r\downarrow0$. We deduce that $M$ and $N$ are jointly
continuous in $(s,q)$.

\emph{Step 3.} We show that the weighted coordinate is jointly $C^1$.
There cannot be a fee interval on which $d(s;q)$ is constant at a
fixed time. If its value were $d_0$ on $[q_1,q_2]$, then, for
$z<d_0$, interior differentiation and integration in $q$ would give
\[
 p(s,z;q_2)-p(s,z;q_1)
       =\int_{q_1}^{q_2}-Z_z(s,z;q)\dd q.
\]
Letting $z\uparrow d_0$ contradicts smooth fit on the left and the
strict positivity of $M$ on the right. Hence the function $d(s;\cdot)$, which is already monotone, is strictly increasing locally.

Near a junction, set
\[
 H(s,q)=\int_0^{d(s;q)}g(s,r;q)\dd r.
\]
For $h>0$, write $d_0=d(s;q)$ and $d_h=d(s;q+h)>d_0$.
The point $d_0$ lies in the continuation region for every intervening larger
fee. Integrating $\partial_qp=-Z_z$, we obtain
\[
 p(s,d_0;q+h)=hM(s,q)+o(h).
\]
The equation in the continuation region and the estimate of the time derivative give
$v_{zz}=g+O(d_h-z)$ between $d_0$ and $d_h$. Integrating in space
and using $d_h-d_0=O(h)$, we obtain
\[
 p(s,d_0;q+h)=\int_{d_0}^{d_h}g(s,r;q+h)\dd r+O(h^2).
\]
These integral identities remain valid when the spatial interval
crosses the fixed jump of the source. Since $g_q=-\rho$, they imply that
\begin{equation}\label{eq:jointHderivative}
 H_q(s,q)=M(s,q)-\rho d(s;q).
\end{equation}
Negative increments give the same derivative, if we use the boundary of the smaller
fee as the interior point for the larger fee.
It follows from Theorem~\ref{thm:transmission} that
$H_s=-N+\int_0^d\partial_sg\dd r$.
Both partial derivatives are jointly continuous by Step 2, and hence
$H$ is jointly $C^1$. At a junction, $d=0$ and
\begin{equation}\label{eq:Hnondegenerate}
 H_q=M>0,\qquad H_s=-N.
\end{equation}

\emph{Step 4.} We construct the curve of junction fees.
Choose a positive $q_\ell$ with
$q_\ell+\mu L/\rho<kp_-$. The bounds in
Proposition~\ref{prop:occurrencebounds} give
$b(s;q_\ell)<p_-<e(s)$ at every positive time.
On the other hand, holding the long position until maturity gives
\[
 Q_1(s,x;q)\ge -\alpha(s)x+L(e^{-\rho s}-e^{-cs})+q\delta(s).
\]
At $x=e(s)$, we subtract the entry value $Q_0=\alpha(s)e(s)-\chi(s)$ and obtain
\begin{equation}\label{eq:gaplowerathit}
 u(s,e(s);q)\ge q\delta(s)-2\alpha(s)e(s)+\chi(s)
                      +L(e^{-\rho s}-e^{-cs}).
\end{equation}
This is positive for all sufficiently large $q$, and hence $b(s;q)>e(s)$.
Joint continuity yields a junction fee, and monotonicity together with the
absence of plateaus makes it unique. At every such point,
\eqref{eq:Hnondegenerate} and the implicit function theorem give
$q=j(s)\in C^1$ and \eqref{eq:jderivative}. The local curves agree
by uniqueness. Finally, the bound on the long exit boundary at the junction gives
\eqref{eq:jfeeasymptotic}. Theorem~\ref{thm:transmission} identifies
$N\ne0$, or equivalently $j'\ne0$, with an actual transverse corner.
\end{proof}

We are now ready to prove that transverse junctions occur.
\begin{theorem}
\label{thm:transverseexistence}
Under \eqref{eq:occurrenceconditions}, fix $0<S<T$ and define
\begin{equation}\label{eq:explicitqthreshold}
 Q_S^*=\frac{2\alpha(S)K_S}{S\delta(S)}.
\end{equation}
For every $q>Q_S^*$, the long exit and short entry boundaries meet
at least once at a time $s\in(0,S)$, and their order changes
from $b<e$ near zero to $b>e$ at $S$.

There is an open dense set $\mathcal G_S\subset(Q_S^*,\infty)$
whose complement has Lebesgue measure zero such that, for every
$q\in\mathcal G_S$, all these junctions in $(0,S)$ are transverse.
There are finitely many of them and at least one. At each of them, the
long exit boundary has unequal finite one-sided velocities given
by \eqref{eq:refraction}. In particular, actual corners occur for
an open set of values of the closing fee $q$ in this family of
strictly positive constant fees.
\end{theorem}
\begin{proof}
It follows from \eqref{eq:gaplowerathit}, $e(S)\le K_S/S$, and $\chi(S)>0$ that
$b(S;q)>e(S)$ whenever $q\ge Q_S^*$.
Thus $j(S)<Q_S^*$. In contrast, $e(s)\to\infty$ while the
upper bound for $b(s;q)$ does not depend on $s$, and hence $b(s;q)<e(s)$
for sufficiently small positive $s$. This proves actual contact
for every fee in the stated range.

Let $\mathcal E_S$ be the set of critical values of the $C^1$
function $j$ on $(0,S)$,
\[
 \mathcal E_S=j(\{s\in(0,S):j'(s)=0\}).
\]
This set has measure zero by the elementary argument for critical
values in one dimension. For completeness, we include its proof. We restrict to a compact
time interval. For every $\varepsilon>0$, the critical set is
contained in the open set where $|j'|<\varepsilon$. Its disjoint interval
components have bounded total length. The mean value theorem bounds
the length of each image by $\varepsilon$ times the length of the component. The image of the critical set therefore has outer measure at
most that total length times $\varepsilon$, and we let
$\varepsilon\downarrow0$. A countable exhaustion treats $(0,S)$.

Take $\mathcal G_S=(Q_S^*,\infty)\setminus\mathcal E_S$.
For $q$ in this set, every solution of $j(s)=q$ satisfies $j'(s)\ne0$,
and hence $N(s,q)\ne0$ by \eqref{eq:jderivative}.
The junctions are transverse by Theorem~\ref{thm:transmission}.
Their set of times is compactly contained in $(0,S)$, because
$j(s)\to\infty$ at zero and $j(S)<Q_S^*<q$. It is discrete by
the inverse function theorem, and hence finite and nonempty.

Finally, $\mathcal E_S$ is relatively closed in $(Q_S^*,\infty)$.
To see this, note that any convergent sequence of such critical values with a
limit in this interval has corresponding critical times in a
common compact subset of $(0,S)$. A subsequence converges to a
critical time with the limiting value. We can conclude that $\mathcal G_S$ is
open, and its full measure makes it dense. The conclusion follows.
\end{proof}

The next corollary gives an explicit family with four distinct fees.
\begin{corollary}
\label{cor:explicittransverse}
Take
\begin{equation}\label{eq:explicitfamily}
 \mu=\rho=\nu=1,\qquad L=\tfrac14,\qquad\lambda=0,\qquad
 T=2,\qquad (p_+,q_+,p_-,q_-)=(1,q,2,3).
\end{equation}
For almost every $q\in(48,49)$ with respect to Lebesgue measure, there is a transverse
junction of the long exit and short entry boundaries at some $s\in(0,1)$, and thus a
corner of the actual long exit boundary. The admissible fees in
this interval contain an open dense set of full measure. All four
fees are distinct positive constants.
\end{corollary}
\begin{proof}
Here $m=(3+\sqrt{17})/2$, $k=(m-1)/m$, and
$\mu L=1/4<\min\{1,3,2k\}$, and hence
\eqref{eq:occurrenceconditions} holds. With $S=1$, $c=2$, and
$\kappa=5$, the explicit constants are
\[
 K_1=\frac{35}{2},\qquad
 Q_1^*=35\frac{1-e^{-2}}{1-e^{-1}}
       =35(1+e^{-1})<48.
\]
It remains to apply Theorem~\ref{thm:transverseexistence}.
\end{proof}

\begin{remark}\label{rem:existencescope}
The example has two active boundaries, namely short entry and long exit.
Its conclusion on transversality holds outside a null set of closing fees.
For a prescribed value such as $q=48.5$, the change of order still proves
that a junction exists, but the argument does not determine whether
that value belongs to the exceptional set.

The interval can be enlarged. In this family,
$Q_S^*=5(1+e^{-S})(2+5S)/S$, which is strictly decreasing on $(0,2)$ and
tends to $30(1+e^{-2})\approx34.06$ as $S\uparrow T=2$. Taking
$S_n\uparrow2$ and the union of the corresponding open sets
$\mathcal G_{S_n}$ shows that, for every $q$ in an open subset of
$(30(1+e^{-2}),\infty)$ whose complement has Lebesgue measure zero, a
transverse junction occurs at some remaining time in $(0,2)$.

The fees are large relative to $L=1/4$, which makes the barriers explicit.
Section~\ref{sec:stress} gives a numerical example of the geometry of a junction
for parameters outside \eqref{eq:occurrenceconditions}.
\end{remark}

Corners therefore do not require a special choice of parameters. In the family of Theorem~\ref{thm:transverseexistence}, short entry is unattractive near maturity, and the long exit boundary lies below the short entry boundary. With a longer remaining horizon and a large closing fee, the agent closes a long position only at high spreads, where closing is followed at once by short entry. Thus the two boundaries must change places, and for almost every fee they do so transversely.

\section{Numerical illustrations}\label{sec:numerics}
In this section, we illustrate the analytical results numerically. We compute the four thresholds, measure the effects of individual fees, of the timing of payments, and of market parameters, examine a junction, and check the sensitivity of the computations to the mesh and the domain. The computations describe values and policies of the model and are not empirical returns.

\subsection{Discretization and design}
The computations use the original system with three positions and with all four fees specified independently. Let $A_h$ be the nearest neighbor generator with nonnegative rates off the diagonal
\[
 \ell_k=\frac{\sigma(x_k)^2}{2(\Delta x)^2}
       +\frac{\max\{-\mu(L-x_k),0\}}{\Delta x},\qquad
 r_k=\frac{\sigma(x_k)^2}{2(\Delta x)^2}
       +\frac{\max\{\mu(L-x_k),0\}}{\Delta x}.
\]
An implicit discounted step is followed by maximization over routes,
\begin{equation}\label{eq:discreteimplementation}
 B^n=\bigl[(1+\rho\Delta t)I-\Delta t A_h\bigr]^{-1}
          (Q^{n-1}+\Delta t f),\qquad
 Q_i^n=\max_j(B_j^n-K_{ij}),\qquad Q^0=0.
\end{equation}
The first equation in \eqref{eq:discreteimplementation} provides an implicit approximation of the waiting operator in \eqref{eq:gridwaiting}. At the finite endpoints, outward rates are set to zero. The lower endpoint is a numerical closure for a diffusion started in the positive interior, and the artificial upper endpoint is checked by expanding the domain. The inverse matrix in \eqref{eq:discreteimplementation} is positive, and the maximization over routes uses the closed cost matrix, and hence the maximization includes reversals.

Unless a parameter is varied, the inputs are
\begin{equation}\label{eq:numericalbase}
 \begin{gathered}
 \mu=0.8,\quad L=3,\quad \rho=0.1,\quad\lambda=0.07,\quad T=2,\\
 (p_+,q_+,p_-,q_-)=(0.06,0.025,0.09,0.04).
 \end{gathered}
\end{equation}
The baseline volatility is $\sigma(x)=0.3x$. The second specification is
$\sigma(x)=x(0.22+0.12x/(1+x))$, and both satisfy Assumption~\ref{ass:sigma}.
The main grid has $\Delta x=0.0075$ and $\Delta t=1.25\times10^{-3}$, with $1{,}801$ nodes on $[0,13.5]$. The runs with high volatility, $\nu>0.3$, use the same mesh on $[0,27]$, and the run with horizon four uses $[0,20.25]$. Contact locations are estimated by midpoints between adjacent contact and continuation nodes, with obstacle tolerance $10^{-9}$. An absent contact region is recorded as missing. Parameters and values are expressed in model units.

The scripts \texttt{solve\_pairs.py} and \texttt{run\_extended\_study.py} reproduce the computations and tables, and \texttt{make\_figures.py} draws the figures from the stored results. The study contains 46 distinct configurations of the solver, including checks of refinement, domain, policies, and common fees. Summaries and value arrays in machine readable form accompany the source. Boundary values are reported at the precision of the grid output, and their sensitivity to refinement is assessed in Section~\ref{sec:refinement}.

\subsection{Baseline geometry and individual fees}
\begin{figure}[htbp]
\centering\includegraphics[width=\textwidth]{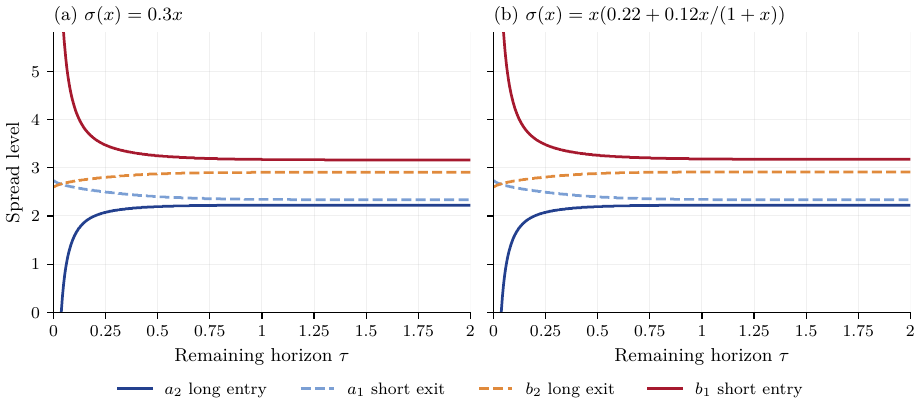}
\caption{Thresholds against the remaining horizon for (a) proportional and (b) nonlinear volatility. Solid curves are entry boundaries, and dashed curves are exit boundaries. Near maturity, the short entry boundary leaves the displayed range, and missing values of long entry denote an empty entry region.}\label{fig:boundaries}
\end{figure}

\begin{figure}[htbp]
\centering\includegraphics[width=\textwidth]{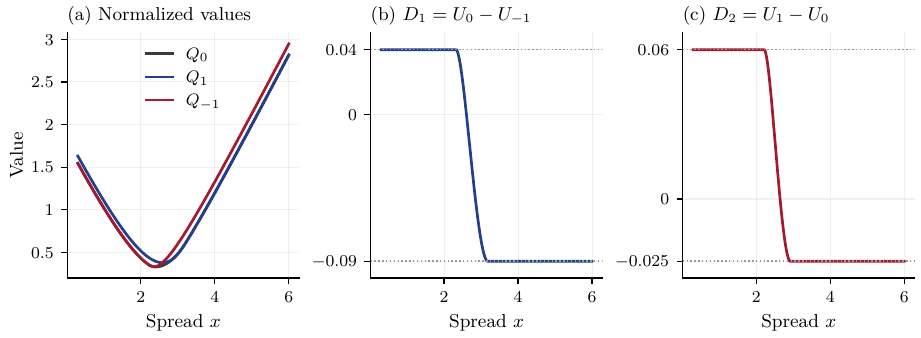}
\caption{Baseline at $\tau=2$. (a) Normalized values. (b) and (c) Adjacent marginal values with their obstacles $[-p_-,q_-]=[-0.09,0.04]$ for $D_1$ and $[-q_+,p_+]=[-0.025,0.06]$ for $D_2$.}\label{fig:values}
\end{figure}

Figures~\ref{fig:boundaries} and~\ref{fig:values} show the four thresholds and the normalized values and marginals. Table~\ref{tab:baseline} compares the two volatility specifications. At $x=L=3$, the nonlinear specification yields $V_0(0,3)=0.4945$, compared with $0.4823$ for proportional volatility. The estimates of long entry and short exit coincide at the displayed mesh, whereas the two upper thresholds are slightly higher for the nonlinear example. Both computations exhibit the structure of half-lines in Theorem~\ref{thm:thresholds}.

\begin{table}[htbp]
\centering\small
\caption{Baseline values and thresholds at the remaining horizon $\tau=2$. The thresholds are those of long entry, short exit, long exit, and short entry, respectively.}\label{tab:baseline}
\begin{tabular}{lrrrrr}
\toprule
Volatility & $V_0(0,3)$ & $a_2$ & $a_1$ & $b_2$ & $b_1$\\
\midrule
Proportional & 0.4823 & 2.224 & 2.336 & 2.906 & 3.161\\
Nonlinear & 0.4945 & 2.224 & 2.336 & 2.914 & 3.176\\
\bottomrule
\end{tabular}
\end{table}

\FloatBarrier

\begin{figure}[htbp]
\centering\includegraphics[width=\textwidth]{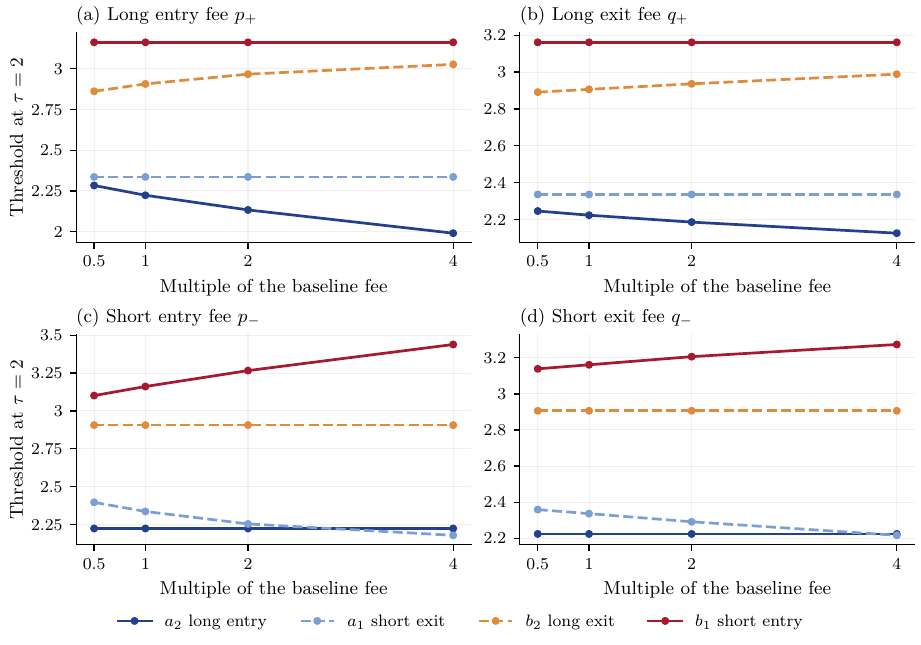}
\caption{Sensitivity to one fee at a time. The horizontal coordinate multiplies the indicated baseline fee, and the other three fees remain fixed. All levels are at $\tau=2$. Coincident curves may overlap.}\label{fig:fees}
\end{figure}

Each fee is next multiplied by $0.5$, $1$, $2$, and $4$, with all other inputs fixed. Figure~\ref{fig:fees} and Table~\ref{tab:fees} show that, in these experiments, fees on the long side mainly change the long thresholds, while fees on the short side mainly change the short thresholds. Raising an entry or exit fee discourages opening that position and can delay its subsequent exit, because the option to transact again is also affected. The value of a flat position decreases, which is consistent with Proposition~\ref{prop:feeshift}. At the baseline state, doubling the short entry fee reduces the value by about $16.5\%$, whereas doubling the long exit fee reduces it by about $1.8\%$. The relative effects depend on the initial state and the other parameters.

A change in fees can also reverse the order of two thresholds. For example, multiplying $p_-$ by four gives the estimates $a_2=2.224$ and $a_1=2.179$ at $\tau=2$. The descriptions of the individual sections by half-lines remain valid, although $a_2\le a_1$ no longer holds. Thus the order between thresholds of different marginals can change, even though each marginal retains its two ordered obstacles.

\begin{table}[htbp]
\centering\small
\caption{Doubling one fee while keeping the other three fixed. All thresholds are reported at $\tau=2$.}\label{tab:fees}
\begin{tabular}{lrrrrrr}
\toprule
Changed fee & $V_0(0,3)$ & Change (\%) & $a_2$ & $a_1$ & $b_2$ & $b_1$\\
\midrule
Baseline & 0.4823 & 0 & 2.224 & 2.336 & 2.906 & 3.161\\
$p_+:0.06\to0.12$ & 0.4622 & $-4.17$ & 2.134 & 2.336 & 2.966 & 3.161\\
$q_+:0.025\to0.05$ & 0.4736 & $-1.82$ & 2.186 & 2.336 & 2.936 & 3.161\\
$p_-:0.09\to0.18$ & 0.4025 & $-16.55$ & 2.224 & 2.254 & 2.906 & 3.266\\
$q_-:0.04\to0.08$ & 0.4493 & $-6.83$ & 2.224 & 2.291 & 2.906 & 3.206\\
\bottomrule
\end{tabular}
\end{table}

\FloatBarrier

\subsection{Market parameters}
\begin{figure}[htbp]
\centering\includegraphics[width=\textwidth]{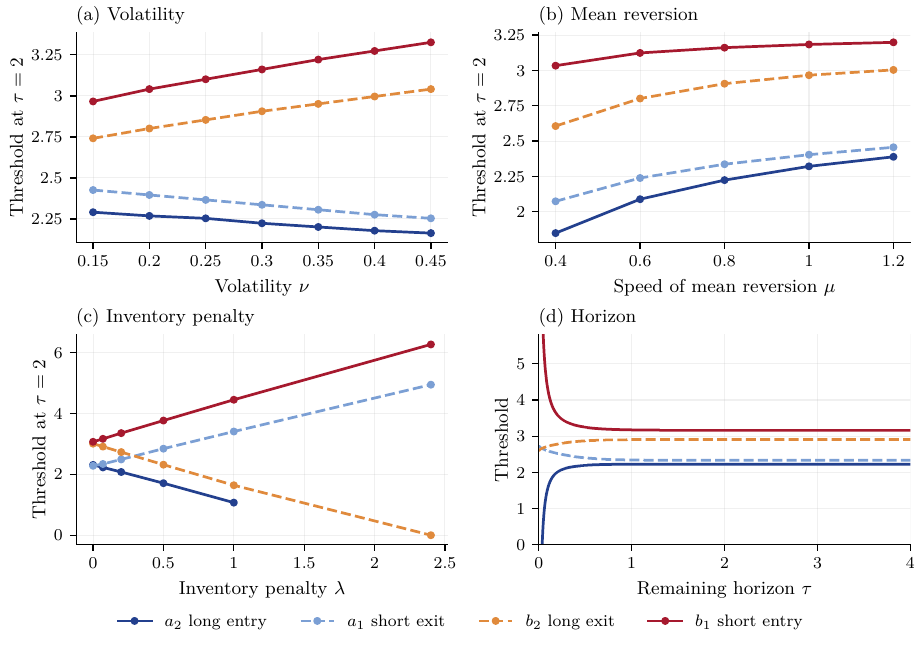}
\caption{Sensitivity of the thresholds to (a) proportional volatility, (b) the speed of mean reversion, (c) the inventory penalty, and (d) the remaining horizon. Each panel varies only its indicated input. At $\lambda=2.4$, the long entry region is empty, and the point of $a_2$ is left out rather than connected to an artificial zero.}\label{fig:market}
\end{figure}

Figure~\ref{fig:market} and Table~\ref{tab:market} vary the market parameters. Increasing proportional volatility from $\nu=0.15$ to $0.45$ raises $V_0(0,3)$ from $0.3179$ to $0.7345$ in the computed model. The lower thresholds decrease and the upper thresholds increase, since larger fluctuations increase the option value of waiting for a favorable execution level. The experiment on mean reversion also raises the value of a flat position over the displayed range, from $0.3551$ at $\mu=0.4$ to $0.6$ at $\mu=1.2$, although the four thresholds need not move in the same directions as in the experiment on volatility. These movements describe the range of parameters in the experiment.

Increasing $\lambda$ reduces the value and makes it more costly to remain invested. Long entry moves downward and short entry upward, while exits become more attractive. At $\lambda=2.4$, the numerical long entry region is empty, in agreement with the analytic condition $\mu L\le\lambda+\rho p_+$. The long exit region occupies the whole positive state domain in this experiment. The panel on the horizon extends the baseline computation to $\tau=4$ and resolves the absence of long entry close to maturity. The bound \eqref{eq:criticalhorizon} gives $\tau_{\rm ex}\approx0.0167$ for the baseline parameters, which is a sufficient interval of exclusion.

\begin{table}[htbp]
\centering\small
\caption{Selected comparisons of market parameters. Each block changes only the indicated parameter. A dash denotes an empty long entry region, and $b_2=0$ denotes immediate long exit on the positive state domain.}\label{tab:market}
\begin{tabular}{lrrrrrr}
\toprule
Parameter & Level & $V_0(0,3)$ & $a_2$ & $a_1$ & $b_2$ & $b_1$\\
\midrule
$\nu$ & 0.15 & 0.3179 & 2.291 & 2.426 & 2.741 & 2.966\\
$\nu$ & 0.3 & 0.4823 & 2.224 & 2.336 & 2.906 & 3.161\\
$\nu$ & 0.45 & 0.7345 & 2.164 & 2.254 & 3.041 & 3.326\\
$\mu$ & 0.4 & 0.3551 & 1.849 & 2.074 & 2.606 & 3.034\\
$\mu$ & 0.8 & 0.4823 & 2.224 & 2.336 & 2.906 & 3.161\\
$\mu$ & 1.2 & 0.6 & 2.389 & 2.456 & 3.004 & 3.199\\
$\lambda$ & 0 & 0.5897 & 2.306 & 2.276 & 3.004 & 3.064\\
$\lambda$ & 0.5 & 0.1364 & 1.706 & 2.839 & 2.314 & 3.761\\
$\lambda$ & 2.4 & $7.4\times10^{-4}$ & -- & 4.939 & 0 & 6.259\\
\bottomrule
\end{tabular}
\end{table}

\FloatBarrier

\subsection{Fee allocation and simplified fee schedules}\label{sec:allocation}
\begin{figure}[htbp]
\centering\includegraphics[width=\textwidth]{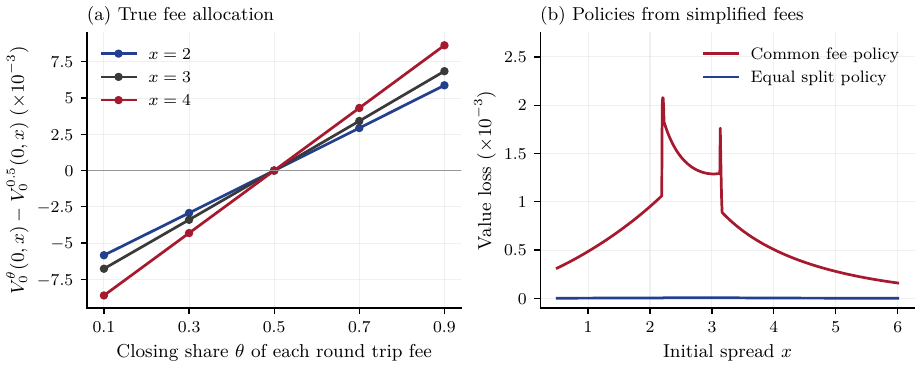}
\caption{(a) Changes in the optimized value when the true closing share of each fixed round trip fee is varied. (b) Losses from frozen policies designed under simplified fees and evaluated under the true baseline fees. Both panels use the baseline state dynamics.}\label{fig:allocation}
\end{figure}

We make two distinct comparisons. First, we change the actual fee schedule while preserving $\kappa_+=0.085$ and $\kappa_-=0.13$,
\[
 p_\pm=(1-\theta)\kappa_\pm,\qquad q_\pm=\theta\kappa_\pm,
 \qquad\theta\in\{0.1,0.3,0.5,0.7,0.9\}.
\]
Table~\ref{tab:allocation} and Figure~\ref{fig:allocation}(a) show that the value of a flat position increases as more of the charge is moved to closing. At $x=3$, the increase from $\theta=0.1$ to $0.9$ is about $0.0136$, or $2.84\%$ of the former value. Proposition~\ref{prop:feeshift} bounds this increase by $0.104(1-e^{-0.2})\approx0.0189$. Therefore the experiment distinguishes schedules with equal round trip totals through the timing of discounted payments.

\begin{table}[htbp]
\centering\small
\caption{Changing the true fee allocation at fixed round trip totals, $p_\pm=(1-\theta)\kappa_\pm$ and $q_\pm=\theta\kappa_\pm$, with $(\kappa_+,\kappa_-)=(0.085,0.13)$.}\label{tab:allocation}
\begin{tabular}{lrrrrr}
\toprule
$\theta$ & $V_0(0,2)$ & $V_0(0,3)$ & $V_0(0,4)$ & $a_2$ & $b_1$\\
\midrule
0.1 & 0.4303 & 0.4788 & 1.1929 & 2.224 & 3.169\\
0.3 & 0.4332 & 0.4822 & 1.1972 & 2.224 & 3.161\\
0.5 & 0.4361 & 0.4856 & 1.2015 & 2.231 & 3.161\\
0.7 & 0.439 & 0.489 & 1.2058 & 2.231 & 3.154\\
0.9 & 0.442 & 0.4925 & 1.2102 & 2.231 & 3.154\\
\bottomrule
\end{tabular}
\end{table}

Second, we keep the true baseline fees fixed and evaluate two alternative policies. The first is designed with a common fee equal to the arithmetic mean of the four fees, $\varepsilon=5.375\times10^{-2}$, for all four transactions. The second uses equal shares of entry and exit within each baseline round trip, namely $p_+=q_+=0.0425$ and $p_-=q_-=0.065$. Each policy is then frozen and evaluated by the original $U$ recursion with the actual baseline costs $C$, running rewards, and terminal liquidation charges. The objective is therefore held fixed when we measure the loss from misspecified fees.

Table~\ref{tab:policy} reports the resulting losses. At $x=3$, the common fee policy loses about $1.29\times10^{-3}$, or $0.267\%$, in the discrete model. The equal split policy is much closer to the optimum under the baseline inputs. Its loss is of order $10^{-6}$ on this grid, below the value differences observed under refinement. Evaluating the stored optimal policy again reproduces its Bellman value within $1.6\times10^{-13}$, and neither alternative exceeds that value. Figure~\ref{fig:allocation}(b) shows how the losses depend on the initial spread. The size of the loss is specific to this baseline fee schedule.

\begin{table}[htbp]
\centering\small
\caption{Evaluation of frozen policies under the baseline four fees. The common fee policy is designed with $\varepsilon=5.375\times10^{-2}$. The equal split policy is designed with the baseline round trip totals. Reported losses compare discrete policies on the same grid.}\label{tab:policy}
\begin{tabular}{lrrrr}
\toprule
$x$ & Optimal value & Common fee loss ($\times10^{-4}$) & Loss (\%) & Equal split loss ($\times10^{-6}$)\\
\midrule
2 & 0.4332 & 9.5024 & 0.219 & 4.1023\\
3 & 0.4823 & 12.8856 & 0.267 & 6.0636\\
4 & 1.1974 & 5.0531 & 0.042 & 3.0031\\
\bottomrule
\end{tabular}
\end{table}

\FloatBarrier

\subsection{A numerical junction}\label{sec:stress}
To examine immediate reversal, we set $q_+=30$ and retain the other baseline inputs. This large closing fee is chosen to expose the interaction of the boundaries. At $\tau=0.19$, the computed long exit boundary is $b_2=5.036$, and the short entry boundary is $b_1=3.626$. Thus, along the relevant long exit contacts, the flat position is an intermediate destination, and the completed route is a reversal from long to short.

At the grid state $x=5.4675$,
\[
 G_{1,0}(x)=-0.4093<0,
 \qquad G_{1,-1}(x)=2.0325>0.
\]
The primitive closing gain fails the test of strict positivity, because its flat destination does not continue. The gain of the completed reversal satisfies the appropriate test. The point also lies below $\zeta_{1,0}=5.9222$, which shows that a localization of closing based only on that root would discard valid computed contacts. Thus the relevant gain is that of the completed reversal in Section~\ref{sec:premium}.

\begin{figure}[htbp]
\centering\includegraphics[width=\textwidth]{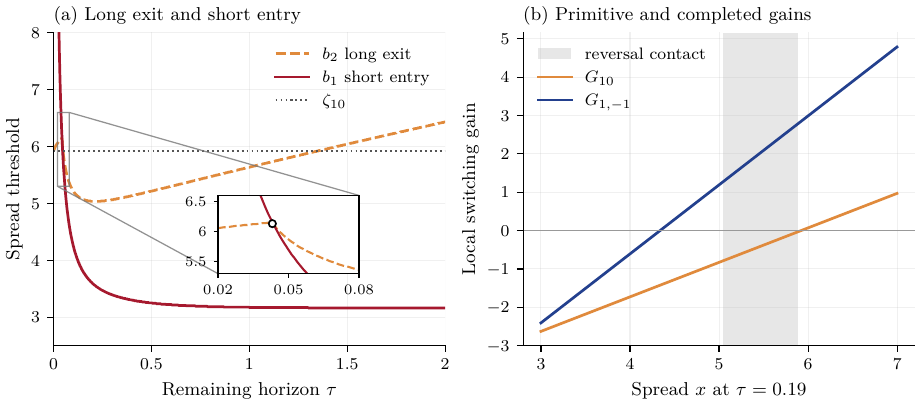}
\caption{Junction experiment with long closing fee $q_+=30$. (a) Long exit and short entry against the remaining horizon, with the root $\zeta_{10}$ of the primitive closing gain. The inset enlarges $0.02\le\tau\le0.08$ and marks the computed junction. (b) Primitive and completed gains at $\tau=0.19$. Shading marks computed reversal contacts where the primitive closing gain $G_{10}$ is negative.}\label{fig:stress}
\end{figure}

The computed long exit and short entry boundaries cross near maturity. The long exit estimate rises from $6.004$ at $\tau=0.01$ to $6.146$ at $\tau=0.0425$, while the short entry boundary descends from large spread levels. Their difference $b_2-b_1$ changes from $-0.06$ to $0.0075$ between $\tau=0.0425$ and the next grid time $0.0425+\Delta t$. On the coarser grid $(\Delta x,\Delta t)=(0.015,0.0025)$, the corresponding bracket is $(0.0425,0.045]$. The inset in Figure~\ref{fig:stress} shows the crossing and the subsequent downward turn of the exit estimate. The estimated junction lies above $\zeta_{1,0}=5.9222$, in agreement with the positive primitive gain established in \eqref{eq:positivejumptraces}.

Near the crossing, estimates of the relative velocity $b_2'-b_1'$ by finite differences have the same sign on both sides and a larger magnitude when $b_2<b_1$, as the transmission law predicts. Substituting the two grid levels that bracket the junction into that law gives a ratio $G_{1,-1}/G_{1,0}$ between about $16$ and $18$, whereas the discrete ratios of one-sided slopes are substantially smaller and depend on the differencing window. The short entry estimate moves by more than ten spatial cells per time step near the crossing, and hence these grids do not resolve the ratio of velocities. They provide evidence of the location and the turning behavior. The analytic existence result of Corollary~\ref{cor:explicittransverse} uses a different family of parameters, and short exit is also active in the present experiment.

After the crossing, the long exit estimate falls to $5.636$ at $\tau=0.06$ and reaches its minimum, about $5.036$, near $\tau=0.19$. It then rises to $6.431$ at $\tau=2$. The corresponding minimum and final value on the coarser grid are $5.0175$ and $6.4125$. This agreement supports nonmonotone dependence on the horizon for the chosen asymmetric fees, although the computation supplies no certified error bound for the boundaries.

\FloatBarrier

\subsection{Refinement and domain checks}\label{sec:refinement}
\begin{figure}[htbp]
\centering\includegraphics[width=\textwidth]{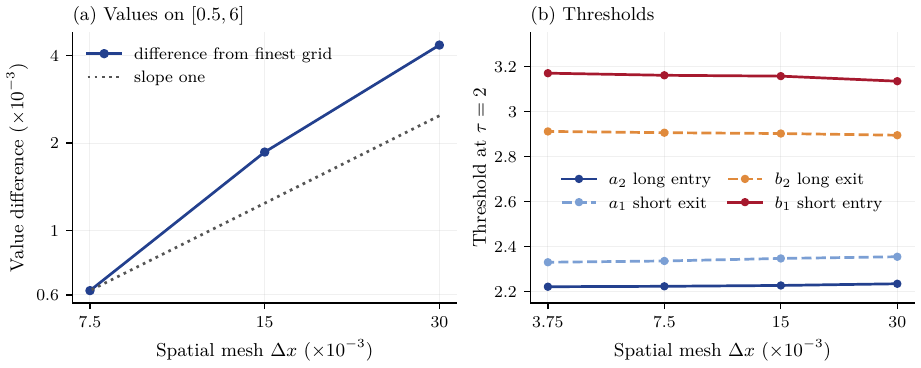}
\caption{Mesh sensitivity. (a) Differences from the finest computed values on $[0.5,6]$, with a guide of slope one. (b) The four threshold estimates at $\tau=2$.}\label{fig:grid}
\end{figure}

Table~\ref{tab:grid} and Figure~\ref{fig:grid} compare four meshes, halving both $\Delta x$ and $\Delta t$ at each refinement. Differences from the finest computed values decrease along the sequence. The boundary estimates also stabilize, but in some cases they move by more than one rounding unit of the fine grid. Proposition~\ref{prop:grid} proves convergence of the values for the time grid with the exact semigroup. An error estimate for the boundaries of the finite difference implementation would require additional analysis.

\begin{table}[htbp]
\centering\small
\caption{Joint spatial and temporal refinement on $[0,13.5]$. $E_h$ is the maximum value difference from the finest computed grid on $[0.5,6]$ over all three normalized values. It is not a certified error against the continuous solution.}\label{tab:grid}
\begin{tabular}{lrrrrrrr}
\toprule
Nodes & Steps & $\Delta x$ & $E_h$ & $a_2$ & $a_1$ & $b_2$ & $b_1$\\
\midrule
451 & 400 & 0.03 & $4.3485\times10^{-3}$ & 2.235 & 2.355 & 2.895 & 3.135\\
901 & 800 & 0.015 & $1.8616\times10^{-3}$ & 2.2275 & 2.3475 & 2.9025 & 3.1575\\
1801 & 1600 & 0.0075 & $6.209\times10^{-4}$ & 2.2238 & 2.3363 & 2.9063 & 3.1613\\
3601 & 3200 & $3.75\times10^{-3}$ & -- & 2.2219 & 2.3306 & 2.9119 & 3.1706\\
\bottomrule
\end{tabular}
\end{table}

At fixed baseline spacing, extending the domain from $[0,13.5]$ to $[0,20.25]$ changes the three normalized values by at most $1.37\times10^{-5}$ on $[0.5,6]$. At $\nu=0.45$, the upper boundary has a larger effect, and expansion from $13.5$ to $27$ changes the values by up to $5.7\times10^{-3}$ on that interval. We therefore report the results with high volatility on $[0,27]$. A further expansion to $40.5$ changes them by only $1.75\times10^{-5}$. This check matters for proportional volatility, because the diffusion coefficient grows with the state.

An independent evolution in the original $U$ coordinates verifies $Q=U+\eta$ to within $2.84\times10^{-13}$ for both baseline volatility specifications. Across all 46 configurations, the smallest obstacle residual is $-8.604\times10^{-16}$, the largest upward spatial increment of either marginal is below $1.8\times10^{-15}$, and every contact mask has the predicted shape of a half-line. A separate run with the common fee $\varepsilon=0.05$ verifies the binary decomposition of Proposition~\ref{prop:layers} within $2.41\times10^{-15}$. These checks verify the normalization, the maximization over routes, and the geometry of the contacts in the discrete system. The sensitivity to approximation is measured by the comparisons of refinement and domain.

\FloatBarrier

\Needspace{12\baselineskip}
\section{Conclusion}\label{sec:conclusion}
In this paper, we have studied the free boundaries of a finite horizon pairs trading problem with four independently specified fixed fees. For arbitrary positive fees, we have shown that the value functions have locally Lipschitz continuous spatial derivatives and satisfy smooth fit, that the contact sets are bounded by four thresholds, and that every finite interior threshold is locally Lipschitz. The entry boundaries are smooth, and the exit boundaries are smooth away from junctions. At a junction, a closing trade is followed at once by the opposite entry, and the exit equation has a source that jumps across the entry boundary. Integrating this source yields a boundary coordinate with a H\"older continuous derivative, which transmits the exit velocity across the junction. By differentiating with respect to the closing fee, we have proved that transverse junctions, and hence corners of the exit boundary, occur for almost every fee in an explicit interval. Under a balance condition that still allows four distinct fees, the boundaries remain strictly separated, smooth, and monotone in the horizon.

Our numerical experiments show how individual fees move the thresholds and how postponing the payment of a fee raises the value of a flat position at a fixed round trip cost. They also locate a junction and a change in the direction of the exit boundary, and they show that a policy designed with a single common fee can lose noticeably more value than a policy that keeps the correct round trip totals.

Several questions remain open. The ratio of the one-sided velocities is not resolved on our grids, and boundary tracking or adaptive refinement near the crossing would be needed to confirm it numerically. On the analytic side, our existence construction leaves open an example with all four boundaries active and the certification of transversality at a prescribed fee. The optimal H\"older exponent at junctions, higher regularity at tangent junctions, and quantitative error bounds for approximate boundaries also remain open. Extending the analysis to a spread with stochastic volatility, or to several spreads traded jointly, would be an interesting topic for future research.

\bibliographystyle{abbrvnat}
\bibliography{references}
\end{document}